\documentclass[11pt,reqno]{amsart}

\usepackage{mathtools,amssymb,amsthm}
\usepackage{bm}
\usepackage{empheq, esint}

\usepackage[a4paper,margin=2.5cm]{geometry}
\usepackage{xcolor}
\usepackage{graphicx}
\usepackage{subcaption}

\usepackage[english]{babel}
\usepackage{csquotes}
\usepackage[backref=page]{hyperref}
\usepackage{orcidlink}

\newtheorem{theorem}{Theorem}[section]
\newtheorem{lemma}[theorem]{Lemma}
\newtheorem{corollary}[theorem]{Corollary}

\theoremstyle{definition}

\theoremstyle{remark}
\newtheorem{remark}[theorem]{Remark}

\numberwithin{equation}{section}

\newcommand{\xqedhere}[2]{\rlap{\hbox to#1{\hfil\llap{\ensuremath{#2}}}}}
\newcommand{\orcid}[1]{\textsuperscript{\orcidlink{#1}}}

\title[Classification of bounded nonnegative solutions]{Classification of bounded nonnegative solutions to semilinear elliptic equations in a half-space}

\author[Long-Han Huang]{Long-Han Huang \orcid{0009-0003-1864-2829}}
\address{Department of Mathematical Sciences, Tsinghua University, Beijing 100084, China}
\email{\href{mailto:huanglh22@mails.tsinghua.edu.cn}{\texttt{huanglh22@mails.tsinghua.edu.cn}}}

\author[Yuxuan Zhou]{Yuxuan Zhou}
\address{Department of Mathematical Sciences, Tsinghua University, Beijing 100084, China}
\email{\href{mailto:zhou-yx22@mails.tsinghua.edu.cn}{\texttt{zhou-yx22@mails.tsinghua.edu.cn}}}

\author[Wenming Zou]{Wenming Zou \orcid{0000-0002-4178-9568}}
\address{Department of Mathematical Sciences, Tsinghua University, Beijing 100084, China}
\email{\href{mailto:zou-wm@mail.tsinghua.edu.cn}{\texttt{zou-wm@mail.tsinghua.edu.cn}}}

\date{December 23, 2026}

\begin{document}
\relpenalty=10000
\binoppenalty=10000
\emergencystretch=2em

\begin{abstract}
For locally Lipschitz~$f$, we prove that every globally bounded positive classical solution of~$-\Delta u=f(u)$ in a half-space with zero Dirichlet data is one-dimensional and satisfies $f(\sup u)=0$, thereby settling the conjecture of Berestycki, Caffarelli and Nirenberg. We also classify nonnegative classical solutions that are bounded on every strip. Each nonzero solution in this class is either positive and strictly increasing in the normal direction or one-dimensional and periodic. For globally bounded nonnegative solutions, we characterize the admissible positive suprema in terms of the primitive~$F(t)=\int_0^t f(s)\,ds$, prove uniqueness for each such supremum, and show that $\sup u<\sup v$ implies $u<v$ throughout the half-space.

For continuous~$f$ and $n\ge2$, let $u$ be a bounded continuous nonnegative distributional subsolution with zero Dirichlet data. Suppose that $u(x',x_n)\le V(x')$, where $V$ is a continuous nonnegative distributional supersolution of the corresponding equation in~$\mathbb R^{n-1}$. We prove that the problem $-U''=f(U)$ on $(0,\infty)$ with $U(0)=0$ and $0\le U\le\inf V$ admits a greatest solution~$U$. This solution is nondecreasing and satisfies $u(x',x_n)\le U(x_n)$. In every dimension, we also show that any globally bounded classical solution~$u$ with $u_{x_n}\ge0$ is one-dimensional and satisfies $f(\sup u)=0$. For this class, we characterize the admissible positive suprema by energy and integrability conditions. We then parametrize the solutions with a given admissible supremum~$M>0$ by nonnegative locally finite Borel measures on $[0,M)$ supported on $\{t\in[0,M):F(t)=F(M),\ f(t)=0\}$.
\end{abstract}

\maketitle

\medskip
\noindent\textbf{Note on this preliminary version.}
We completed this work on December~1, 2026. An early version of the manuscript, which already contained all the results presented here, was uploaded to GitHub on December~13, 2026, at 12:21.\footnote{See \url{https://github.com/HuangMath/BCN}. According to the PDF metadata, the file was created and last modified on December~7, 2026, at 06:31. All dates and times in this note are given in UTC.} Since then, we have been working through the arguments and revising the manuscript. On December~23, 2026, we became aware of the independent work of Zhenye Qian, Song Wang and Juncheng Wei \cite{QianWangWei2026}. We therefore decided to release the paper in its present form and hope to make a clearer, more readable version available soon.
\par\medskip

\setcounter{tocdepth}{1}
\tableofcontents

\section{Introduction}

Let $n\ge1$ and write $x=(x',x_n)$, omitting~$x'$ when $n=1$. We consider the Dirichlet problem
\begin{equation}\label{prob:dirichlet}
\begin{cases}
-\Delta u=f(u)&\text{in }\mathbb R^n_+,\\
u=0&\text{on }\partial\mathbb R^n_+,
\end{cases}
\end{equation}
where $\mathbb R^n_+=\{x\in\mathbb R^n:x_n>0\}$. We write $F(t)=\int_0^t f(s)\,ds$.

Throughout the paper, classical solutions are understood to belong to $C^2(\mathbb R^n_+)\cap C(\overline{\mathbb R^n_+})$. We call a function~$u$ strip-bounded if
\[
\sup_{\mathbb R^{n-1}\times(0,a)}|u|<\infty \qquad\text{for every }a>0.
\]

Problem~\eqref{prob:dirichlet} is invariant under translations parallel to the boundary. Under what conditions do its nonnegative solutions inherit this invariance and hence depend only on~$x_n$? This is the half-space analogue of the question addressed by Gidas, Ni and Nirenberg~\cite[Theorem~1]{GidasNiNirenberg1979}, who used the method of moving planes to establish radial symmetry and strict radial decrease for positive solutions in a ball.

Berestycki, Caffarelli and Nirenberg (BCN) posed a conjecture for~\eqref{prob:dirichlet} in~\cite[p.~29]{BerestyckiCaffarelliNirenberg1993}. In the formulation of~\cite[p.~73]{BerestyckiCaffarelliNirenberg1997Pisa}, it asserts that, for globally Lipschitz~$f$, every globally bounded positive solution~$u$ satisfies $f(\sup u)=0$. By their symmetry theorem~\cite[Theorem~1.4]{BerestyckiCaffarelliNirenberg1997Pisa}, the inequality $f(\sup u)\le0$ already implies that $u$ is one-dimensional and strictly increasing in the normal direction.

\subsection{Previous results}

BCN~\cite[Theorem~1]{BerestyckiCaffarelliNirenberg1993} originally proved their symmetry theorem for globally bounded positive solutions~$u$ of the more general equation $-\Delta u=\beta(x_n,u)$ in $\mathbb R^n_+$ with zero Dirichlet data. Writing $M=\sup u$, they assumed that the continuous reaction~$\beta(x_n,s)$ is nondecreasing in~$x_n$ and Lipschitz continuous in~$s\in[0,M]$, uniformly for $x_n$ in bounded intervals. They required $\beta(x_n,M)\le0$ for all $x_n\ge0$. In their later formulation~\cite[p.~72]{BerestyckiCaffarelliNirenberg1997Pisa}, the limit $f(s)=\lim_{x_n\to\infty}\beta(x_n,s)$ is assumed to be Lipschitz continuous. For the autonomous problem~\eqref{prob:dirichlet}, the condition on $\beta(x_n,M)$ reduces to $f(M)\le0$.

In dimension two, BCN~\cite[Theorem~1.5]{BerestyckiCaffarelliNirenberg1997Pisa} proved symmetry without this sign condition. In dimension three, they obtained the same conclusion under the additional assumptions $f\in C^1$ and $f(0)\ge0$.

Strict monotonicity in the normal direction is known under various assumptions when $f(0)\ge0$. Dancer~\cite[Theorem~2]{Dancer1992} obtains it for nontrivial globally bounded nonnegative solutions, assuming $f\in C^1$ and either $f(0)>0$ or $f(0)=0$ and $f'(0)\ge0$. In dimension two, Damascelli and Sciunzi~\cite[Theorem~1.1 and Remark~1.2]{DamascelliSciunzi2010} prove strict monotonicity for nontrivial nonnegative solutions with locally Lipschitz $f$ satisfying $f(0)\ge0$, without any boundedness assumption. Under the same assumptions on $f$, Farina~\cite[Theorem~3.1]{Farina2020} proves strict monotonicity for positive strip-bounded solutions in the half-space.

Beuvin, Farina and Sciunzi~\cite[Theorem~1.2]{BeuvinFarinaSciunzi2026} extend the latter result to epigraphs $\Omega$ bounded from below, with a uniformly continuous defining function and a uniform exterior cone condition. Their positive distributional solutions are bounded on finite strips and are continuous and locally $H^1$ up to the boundary. For globally Lipschitz $f$, they allow the bound $u(x)\le A_a e^{B_a|x|}$ on $\Omega\cap\{x_n<a\}$, with $A_a,B_a>0$ for each $a>0$~\cite[Theorem~1.3]{BeuvinFarinaSciunzi2026}. For $n\ge2$, Sciunzi and Vuono~\cite[Theorem~1.4]{SciunziVuono2025} prove strict monotonicity for positive half-space solutions with locally Lipschitz $f$ satisfying $\lim_{s\downarrow0}f(s)/s\in[0,\infty)$. Their boundedness assumption is directional: after a tangential rotation, $u$ is bounded on each set $\{0<x_n<a,\ |x_1|<b\}$, for $a,b>0$, with the other tangential variables unrestricted.

When $f(0)<0$, nonnegative solutions may instead be periodic in $x_n$. For locally Lipschitz $f$ in this case, Farina and Sciunzi~\cite[Theorem~1.1]{FarinaSciunzi2016} prove in the half-plane that every nonnegative solution is either positive and strictly increasing in the normal direction or one-dimensional and periodic. No strip-boundedness assumption is required. Their later treatment~\cite[Theorem~1.1]{FarinaSciunzi2017} gives a unified proof for all signs of $f(0)$. Their 2016 paper also proves one-dimensionality in the half-plane under a global gradient bound, and in any dimension when the solution vanishes on an interior horizontal plane~\cite[Theorems~1.6 and~6.2]{FarinaSciunzi2016}. Cort\'azar, Elgueta and Garc\'ia-Meli\'an~\cite{CortazarElguetaGarciaMelian2016} obtain a monotonicity or one-dimensionality result for $C^1$, globally Lipschitz reactions with $f(0)<0$, under an additional ordering assumption involving the one-dimensional solution with zero initial value and slope. For $n\ge2$ and $f\in C^{0,1}_{\mathrm{loc}}(\mathbb R)$ with $f(0)<0$, Beuvin and Farina prove strict monotonicity in $x_n$ on epigraphs bounded from below whose defining function has bounded, globally H\"older continuous gradient. Their result applies to positive solutions that are $C^1$ up to the boundary and $C^2$ in the interior, with a nonzero constant Neumann datum and bounded gradient on finite strips~\cite[Theorem~4.2]{BeuvinFarina2026Overdetermined}. In the half-space, the latter gradient bounds imply strip-boundedness by integration from the zero Dirichlet data.

For a globally bounded solution nondecreasing in $x_n$, the symmetry problem is closely related to its vertical limit. If $n\ge2$, the limit $W(x')=\lim_{x_n\to\infty}u(x',x_n)$ satisfies $-\Delta_{x'}W=f(W)$ in $\mathbb R^{n-1}$. If $W$ is constant, then $W=\sup u$ and hence $f(\sup u)=0$. However, constancy does not follow from the horizontal equation alone: for $n\ge4$, the Lane--Emden equation in $\mathbb R^{n-1}$ with critical power $s^{(n+1)/(n-3)}$ admits nonconstant bounded positive entire solutions~\cite[Section~8.4]{BerestyckiGraham2026}.

Alberti, Ambrosio and Cabr\'e~\cite[Theorem~6.2 and equations~(6.4)--(6.6)]{AlbertiAmbrosioCabre2001} prove symmetry for globally bounded positive solutions in dimension four when $f$ is $C^1$, globally Lipschitz, and satisfies either $f\ge0$ on $[0,\infty)$ or $f\ge0$ on $[0,z]$ and $f\le0$ on $[z,\infty)$ for some $z>0$. Using the superharmonicity of $u$, they derive the energy bound $\int_{B_R}|\nabla_{x'}W|^2\,dx'\le CR^2$ on every ball $B_R\subseteq\mathbb R^3$. Stability of $W$ and a Liouville theorem for quotients of its derivatives by a positive solution of the linearized equation show that $W$ is constant or a monotone function of one variable. In either case, $f(\sup W)=0$ and the BCN symmetry theorem applies. Farina~\cite[Example~5.1]{Farina2003} obtains symmetry in dimension three under the same sign conditions, with $f$ only Lipschitz continuous, using the Liouville theorem for bounded superharmonic functions in $\mathbb R^2$. For $n\ge4$, Farina~\cite[Theorem~5.2]{Farina2003} assumes that $f$ is Lipschitz, $f>0$ on $(0,z)$, $f\le0$ on $[z,\infty)$, and $f(s)\ge cs^{(n-1)/(n-3)}$ for some $c>0$ and all sufficiently small $s>0$. He proves $u\le z$ and uses a Liouville theorem of Mitidieri and Pokhozhaev for the vertical limit to rule out $\sup u<z$.

Farina and Valdinoci~\cite[Theorem~1.5 and Section~10]{FarinaValdinoci2010} prove symmetry in dimension three for globally bounded positive solutions with locally Lipschitz $f$ and $f(0)\ge0$, using a pointwise gradient estimate and a geometric analysis of level sets. In dimensions four and five, they obtain the root condition $f(\sup u)=0$ by a Liouville theorem for the stable vertical limit, and then apply the BCN theorem~\cite[Theorem~1.11 and Section~12]{FarinaValdinoci2010}. The results in dimensions four and five, as well as their extension to $2\le n\le11$ by Dupaigne and Farina~\cite[Theorem~4 and its proof, p.~558]{DupaigneFarina2022}, assume $f\in C^1(\mathbb R)$ and the sign conditions of Alberti, Ambrosio and Cabr\'e. For nonnegative reactions, Dupaigne and Farina apply their Liouville theorem in dimension $n-1\le10$ to show that the stable vertical limit~$W$ is constant. In the sign-changing case they first prove $M=\sup u\le z$. If $M=z$, then $f(M)=0$ directly. If $M<z$, they apply the Liouville theorem to~$W$ with a nonnegative reaction agreeing with $f$ on an open interval containing the range of~$W$. In either case, the root condition allows them to invoke the BCN symmetry theorem.

For $n\ge3$, Liu, Wang, Wei and Wu~\cite[Corollary~1.6 and its proof, pp.~3488 and~3495]{LiuWangWeiWu2024} prove symmetry for globally bounded positive solutions when $f\in C^1$, $f(0)\ge0$, and their hypotheses (H1)--(H3) hold on $(0,\infty)$. These hypotheses concern the finiteness of the zero set, quantitative nondegeneracy at stable zeros, and the absence of bounded nonconstant stable solutions of the scalar equation on $\mathbb R$. The dimension in (H2) is the horizontal dimension $n-1$, for which the authors specify the exponent threshold when $n-1\ge2$~\cite[p.~3487]{LiuWangWeiWu2024}. They first use Farina's monotonicity theorem~\cite[Theorem~3.1]{Farina2020} to obtain $u_{x_n}>0$. This positive solution of the linearized equation implies stability of~$u$. Their Liouville theorem then yields constancy of the stable vertical limit, and the BCN theorem gives symmetry.

There are also classification results in arbitrary dimension under other conditions on the reaction. Efendiev and Hamel~\cite[Theorem~2.2]{EfendievHamel2011} classify globally bounded nonnegative solutions for locally Lipschitz $f$ under their assumption~(1.7), which includes $f\ge0$ and a positive lower right slope at the zeros of $f$. They obtain the zero solution when $f(0)=0$ and one-dimensional strictly increasing profiles tending to positive roots of $f$. Their proof uses a whole-space Liouville theorem to establish the root condition before applying the BCN theorem.

A related question is whether global boundedness follows from the equation. Beuvin and Farina~\cite[Theorems~1.2--1.4 and Section~2]{BeuvinFarina2026} consider nonnegative solutions nondecreasing in $x_n$ and $C^2$ up to the boundary, with $f\in C^1([0,\infty))$, $f\ge0$, and $\liminf_{s\to\infty}f(s)/s>0$. They prove global boundedness for $2\le n\le9$, and also for $n=10$ if $f$ is convex or if $\limsup_{s\to\infty}f(s)/s^\theta<\infty$ for some $\theta>1$. They then use the symmetry theorem of Dupaigne and Farina. For the $p$-Laplacian, Le~\cite[Theorem~1 and Remarks~1--2]{Le2026} proves symmetry under hypotheses that include $f(M)=0$ and the absence of zeros of $f$ in $(M-\varepsilon,M)$ for some $\varepsilon>0$, where $M=\sup u$. As noted in his Remark~2, the latter condition is unnecessary in the classical BCN theorem for $p=2$.

For continuous reactions, Du~\cite[Theorems~7.1 and~7.3]{Du2006} proves symmetry for bounded positive weak solutions in a half-space for certain locally quasi-monotone reactions. His assumptions include $f>0$ on $(0,a)$ and $f<0$ on $(a,\infty)$ for some $a>0$, and a positive linear lower bound near zero; see also Du and Guo~\cite{DuGuo2004}. Local quasi-monotonicity means that on each bounded interval $I$ there is a continuous increasing function $L$ such that $f+L$ is nondecreasing on $I$. Du~compares the least and greatest bounded positive solutions, both of which are one-dimensional by translation invariance, and then uses uniqueness of the scalar profile. The profile reaches $a$ in finite time and is constant thereafter if
\[
T_a=\int_0^a\frac{ds}{\sqrt{2(F(a)-F(s))}}<\infty;
\]
otherwise it approaches $a$ without attaining it.

Once one-dimensionality is known, the scalar equation can be analyzed using its energy identity. The classification of increasing and periodic profiles for the $p$-Laplacian in Le~\cite[Theorem~2 and Section~3]{Le2026} includes the corresponding profiles for $p=2$. For scalar first-order equations, Bressan, Mazzola and Nguyen~\cite[Lemma~3.1, equations~(3.15)--(3.16)]{BressanMazzolaNguyen2023} represent the inverse travel time of strictly increasing trajectories using the reciprocal velocity and a measure supported on its zeros.

\subsection{Main results}

Our first theorem settles the BCN conjecture~\cite[p.~73]{BerestyckiCaffarelliNirenberg1997Pisa} in every dimension and classifies strip-bounded nonnegative solutions of~\eqref{prob:dirichlet}.

\begin{theorem}\label{thm:classification}
Let $f\in C_{\mathrm{loc}}^{0,1}([0,\infty))$ and let $u$ be a strip-bounded nonnegative classical solution of~\eqref{prob:dirichlet}. Then exactly one of the following holds.
\begin{enumerate}
\item[\textup{(i)}] $u\equiv0$ and $f(0)=0$.
\item[\textup{(ii)}] $u>0$ and $u_{x_n}>0$ in $\mathbb R^n_+$. In this case, if $u$ is also globally bounded, then $u$ depends only on $x_n$ and $f(\sup u)=0$.
\item[\textup{(iii)}] $u(x)=U(x_n)$, where $U\in C^2([0,\infty))$ is a nonconstant nonnegative periodic function with $U(0)=U'(0)=0$ and $f(0)<0<f(\max U)$.
\end{enumerate}
In particular, every globally bounded positive solution~$u$ of~\eqref{prob:dirichlet} satisfies $f(\sup u)=0$.
\end{theorem}

For positive strip-bounded solutions with $f(0)<0$, Theorem~\ref{thm:classification}\textup{(ii)} yields strict monotonicity in the normal direction without the additional Neumann condition imposed by Beuvin and Farina~\cite[Theorem~4.2]{BeuvinFarina2026Overdetermined}. For globally bounded positive solutions, one-dimensional symmetry follows without the sign condition $f(0)\ge0$ or the structural assumptions (H1)--(H3) of Liu, Wang, Wei and Wu~\cite[Corollary~1.6]{LiuWangWeiWu2024}.

The next theorem requires only continuity of~$f$. For $n\ge2$, suppose that a bounded nonnegative subsolution~$u$ with zero Dirichlet data lies below a horizontal supersolution~$V$, which may be unbounded. We show that there exists a nondecreasing solution~$U$ of~$-U''=f(U)$ such that $u(x',x_n)\le U(x_n)\le\inf V$ in $\mathbb R^n_+$. We also prove that, in every dimension, a globally bounded classical solution of~\eqref{prob:dirichlet} is one-dimensional if it is nondecreasing in the normal direction.

\begin{theorem}\label{thm:comparison}
Let $f\in C([0,\infty))$.
\begin{enumerate}
\item[\textup{(i)}] For $n\ge2$, let $u\in C(\overline{\mathbb R^n_+})$ and $V\in C(\mathbb R^{n-1})$ be nonnegative, with $u$ globally bounded. Assume that
\[
-\Delta u\le f(u)\quad\text{in }\mathcal D'(\mathbb R^n_+),\qquad -\Delta V\ge f(V)\quad\text{in }\mathcal D'(\mathbb R^{n-1}).
\]
Suppose further that $u=0$ on $\partial\mathbb R^n_+$ and $u(x',x_n)\le V(x')$ in $\mathbb R^n_+$. Then the boundary value problem
\[
\begin{cases}
-U''(t)=f(U(t)) & \text{for } t>0,\\
U(0)=0,\\
0\le U(t)\le \inf_{\mathbb R^{n-1}}V & \text{for } t>0
\end{cases}
\]
admits a greatest solution~$U\in C^2([0,\infty))$ in the pointwise order. Moreover, $U'(t)\ge0$ for all $t>0$ and $u(x',x_n)\le U(x_n)$ in $\mathbb R^n_+$. In particular, $\sup_{\mathbb R^n_+}u\le\inf_{\mathbb R^{n-1}}V$.

\item[\textup{(ii)}] Let $u$ be a globally bounded classical solution of~\eqref{prob:dirichlet} with $u_{x_n}\ge0$ in $\mathbb R^n_+$. Then there exists $U\in C^2([0,\infty))$ such that $u(x)=U(x_n)$ for all $x\in\mathbb R^n_+$. Moreover, $f(\sup_{\mathbb R^n_+}u)=0$.
\end{enumerate}
\end{theorem}

For locally Lipschitz~$f$, Theorem~\ref{thm:classification} reduces the classification of globally bounded nonnegative solutions to the study of the ordinary differential equation~$-U''=f(U)$. The next corollary characterizes the admissible positive suprema, establishes uniqueness for each such supremum, and shows that $\sup u<\sup v$ implies $u<v$ throughout $\mathbb R^n_+$. Here and below, periodicity is understood with respect to~$x_n$.

\begin{corollary}\label{cor:amplitude}
Let $f\in C_{\mathrm{loc}}^{0,1}([0,\infty))$. Then the following assertions hold.
\begin{enumerate}
\item[\textup{(i)}] For every $M>0$, a nonnegative classical solution~$u$ of~\eqref{prob:dirichlet} with $\sup_{\mathbb R^n_+}u=M$ exists if and only if $F(t)<F(M)$ for every $t\in(0,M)$ and
\[
\bigl(F(M)>0\ \text{and}\ f(M)=0\bigr) \quad\text{or}\quad \bigl(F(M)=0\ \text{and}\ f(0)<0\bigr)\,.
\]

\item[\textup{(ii)}] For each $M>0$, if a solution $u$ as in (i) exists, it is unique and has the form $u(x)=U(x_n)$ with $U\in C^2([0,\infty))$. Moreover, $U'(0)=\sqrt{2F(M)}$ and $f(M)\ge0$.
\begin{enumerate}
\item[\textup{(a)}] If $f(M)=0$, then $U'(x_n)>0$ for every $x_n>0$, and $U(x_n)\to M$ as $x_n\to\infty$.
\item[\textup{(b)}] If $f(M)>0$, then $U$ is periodic with least positive period~\mbox{$T=2\int_0^M\frac{dt}{\sqrt{-2F(t)}}$}. It satisfies $U(T/2)=M$ and $U(x_n)=U(T-x_n)$ for every $x_n\in[T/2,T]$. In this case, $F(M)=0$.
\end{enumerate}
Moreover, the identity
\begin{equation}\label{eq:flight}
x_n=\int_0^{U(x_n)}\frac{dt}{\sqrt{2(F(M)-F(t))}}
\end{equation}
holds for every $x_n\ge0$ in case~\textup{(a)} and for every $x_n\in[0,T/2]$ in case~\textup{(b)}.

\item[\textup{(iii)}] Let $u$ and $v$ be bounded nonnegative classical solutions of~\eqref{prob:dirichlet}. If $\sup_{\mathbb R^n_+}u\le\sup_{\mathbb R^n_+}v$, then $u\le v$ in $\mathbb R^n_+$, with $u<v$ in $\mathbb R^n_+$ whenever $u\not\equiv v$.

\item[\textup{(iv)}] There is at most one nonconstant nonnegative classical solution of~\eqref{prob:dirichlet} that is periodic in $x_n$. If it exists, it is the least element of the set of bounded nonnegative classical solutions with respect to the pointwise order.
\end{enumerate}
\end{corollary}

For continuous $f$, the energy of a bounded nondecreasing scalar profile with supremum $M>0$ still determines its speed but need not determine its travel time. The profile may spend additional time at states $s\in[0,M)$ with $F(s)=F(M)$ and $f(s)=0$. The next corollary characterizes existence at a prescribed positive supremum and parametrizes the corresponding nondecreasing solutions by measures supported on these states.

\pagebreak[3]
\begin{corollary}\label{cor:continuous-amplitude}
\displaywidowpenalty=10000
Let $f\in C([0,\infty))$. Then the following assertions hold.
\begin{enumerate}
\item[\textup{(i)}] For every $M>0$, a nonnegative classical solution~$u$ of~\eqref{prob:dirichlet} with $\sup_{\mathbb R^n_+}u=M$ and $u_{x_n}\ge0$ in $\mathbb R^n_+$ exists if and only if
\begin{align}\label{eq:continuous-amplitude}
\begin{aligned}
&f(M)=0,\qquad F(t)\le F(M)\quad\text{for every }t\in[0,M],\\
&\int_0^b\frac{dt}{\sqrt{2(F(M)-F(t))}}<\infty \quad\text{for every }b\in(0,M)\,.
\end{aligned}
\end{align}
The integrand is defined to be~$+\infty$ where $F(t)=F(M)$.

\item[\textup{(ii)}] Fix $M>0$ for which a solution $u$ with $\sup_{\mathbb R^n_+}u=M$ and $u_{x_n}\ge0$ in $\mathbb R^n_+$ exists. Then such solutions are in bijection with the nonnegative locally finite Borel measures~$\nu$ on $[0,M)$ satisfying $\operatorname{supp}\nu\subseteq Z_M$, where
\[
Z_M=\{t\in[0,M):F(t)=F(M),\ f(t)=0\}\,.
\]
The solution corresponding to~$\nu$ has the form $u(x)=U_\nu(x_n)$ with $U_\nu\in C^2([0,\infty))$ determined by
\begin{equation}\label{eq:arrival-measure}
\min\{x_n\ge0:U_\nu(x_n)=b\} =\int_0^b\frac{dt}{\sqrt{2(F(M)-F(t))}}+\nu([0,b)) \quad\text{for every }b\in(0,M)\,.
\end{equation}
Define
\[
T_\nu(M)=\int_0^M\frac{dt}{\sqrt{2(F(M)-F(t))}}+\nu([0,M)).
\]
If $T_\nu(M)<\infty$, then $U_\nu$ first attains $M$ at $x_n=T_\nu(M)$ and remains constant thereafter. If $T_\nu(M)=+\infty$, then $U_\nu(x_n)<M$ for all $x_n\ge0$ and $U_\nu(x_n)\to M$ as $x_n\to\infty$. By~\eqref{eq:arrival-measure}, the zero measure corresponds to the greatest solution in the pointwise order. Moreover, uniqueness holds in this class if and only if $Z_M=\varnothing$.
\end{enumerate}
\end{corollary}

\subsection{Sharpness and examples}

The following examples show why certain hypotheses in the preceding results are needed (see in particular Remark~\ref{rem:bounded-comparison}). Remarks~\ref{rem:uniqueness} and~\ref{rem:cantor} also illustrate the parametrization by measures in Corollary~\ref{cor:continuous-amplitude}.

\begin{remark}[Local Lipschitz continuity]\label{rem:holder}
The local Lipschitz assumption on~$f$ in Theorem~\ref{thm:classification} cannot be weakened to local H\"older continuity with any fixed exponent~$\alpha\in(0,1)$, even for bounded positive classical solutions. Given such an~$\alpha$, choose an integer $k\ge3$ with $1-2/k\ge\alpha$ and define
\[
u(x)=1-(1-x_n)_+^k+(1-|x-3e_n|^2)_+^k,
\]
where $e_n$ is the $n$th coordinate vector and $(\cdot)_+$ denotes the positive part. Let
\[
f(s)=
\begin{cases}
k(k-1)(1-s)^{1-2/k}, &0\le s\le1,\\[2pt]
2k(n+2k-2)(s-1)^{1-1/k}-4k(k-1)(s-1)^{1-2/k}, &s>1.
\end{cases}
\]
Since $1-1/k>1-2/k\ge\alpha$, we have $f\in C^{0,\alpha}_{\mathrm{loc}}([0,\infty))$. The choice $k\ge3$ ensures that $u\in C^2(\overline{\mathbb R^n_+})$. Moreover, $0<u\le2$ in $\mathbb R^n_+$ and $u=0$ on $\partial\mathbb R^n_+$.

In the strip $0<x_n<1$, we have $-\Delta u=k(k-1)(1-x_n)^{k-2}=f(u)$. In the ball $B_1(3e_n)$, write $r=|x-3e_n|$. Then $u=1+(1-r^2)^k>1$, and direct differentiation shows that $-\Delta u=f(u)$ there as well. Elsewhere, $u=1$ and $f(1)=0$. The equation holds on $\{x_n=1\}$ and $\partial B_1(3e_n)$ by continuity. Thus $u$ solves~\eqref{prob:dirichlet} and attains its maximum value~$2$ at $3e_n$. In particular, $f(\sup_{\mathbb R^n_+}u)=f(2)=2kn>0$. The normal derivative $u_{x_n}$ changes sign along the vertical diameter of the ball. For $n\ge2$, $u$ also depends on~$x'$. Farina and Sciunzi~\cite[Section~8]{FarinaSciunzi2017} constructed a related counterexample to monotonicity and one-dimensional symmetry in the half-plane for a H\"older continuous reaction.
\end{remark}

\begin{remark}[Positivity and boundedness]\label{rem:bcn-sharp}
\textup{(i)} Strict positivity is essential for the conclusion $f(\sup u)=0$ in the BCN conjecture. Indeed, for $f(s)=s-1$, the bounded nonnegative solution $u(x)=1-\cos x_n$ given in~\cite[p.~73]{BerestyckiCaffarelliNirenberg1997Pisa} vanishes on the hyperplanes $\{x_n=2j\pi\}$, $j=1,2,\ldots$, and satisfies $f(\sup_{\mathbb R^n_+}u)=1$. For $f(s)=s$ on $\mathbb R$, the bounded sign-changing solution $u(x)=\sin x_n$ likewise satisfies $f(\sup_{\mathbb R^n_+}u)=1$.

\noindent\textup{(ii)} If the global boundedness assumption in Theorem~\ref{thm:comparison}\textup{(ii)} is weakened to strip-boundedness, then $\sup u$ may be infinite, in which case $f(s)$ need not tend to zero as $s\to\infty$. For instance, when $f\equiv-1$, the positive solution $u(x)=x_n^2/2$ is strip-bounded and strictly increasing in~$x_n$, yet $\sup u=+\infty$ and $\lim_{s\to\infty}f(s)=-1$. Without strip-boundedness, one-dimensional symmetry may also fail. For $n\ge2$ and $f(s)=-s$, the positive solution $u(x)=x_ne^{x_1}$ is strictly increasing in~$x_n$ but depends on~$x_1$ and is unbounded on every strip. See~\cite[p.~72]{BerestyckiCaffarelliNirenberg1997Pisa} for the case $n=2$.
\end{remark}

\begin{remark}[Monotonicity in the normal direction]
The periodic solution $u(x)=1-\cos x_n$ in Remark~\ref{rem:bcn-sharp}\textup{(i)} shows that, even for smooth~$f$, the conclusion $f(\sup u)=0$ in Theorem~\ref{thm:comparison}\textup{(ii)} may fail without the assumption $u_{x_n}\ge0$. For continuous~$f$, strict positivity cannot replace this monotonicity assumption. Indeed, the positive solution in Remark~\ref{rem:holder} satisfies $f(\sup u)\ne0$ in every dimension and depends on~$x'$ for $n\ge2$.
\end{remark}

\begin{remark}[Nonuniqueness at a prescribed supremum]\label{rem:uniqueness}
For continuous~$f$, uniqueness in Corollary~\ref{cor:amplitude}\textup{(ii)} may fail even among solutions that are nondecreasing in~$x_n$. Consider
\[
f(s)=
\begin{cases}
3s^{1/3}(1-s^{1/3})(3s^{1/3}-2),&0\le s\le1,\\
0,&s>1.
\end{cases}
\]
The function~$f$ is continuous. Since $f(s)\sim-6s^{1/3}$ as $s\downarrow0$, it is not locally Lipschitz at zero. For each $a\ge0$, define
\[
u_a(x)=(1-e^{-(x_n-a)_+})^3.
\]
For $x_n>a$, write $z=1-e^{-(x_n-a)}$. Then $(u_a)_{x_n}=3z^2(1-z)$ and $(u_a)_{x_nx_n}=3z(1-z)(2-3z)$, so $-\Delta u_a=f(u_a)$ there. Both derivatives tend to zero as $x_n\downarrow a$. Since $u_a=0$ for $0\le x_n\le a$ and $f(0)=0$, each $u_a$ is a bounded nonnegative classical solution of~\eqref{prob:dirichlet}. These solutions are pairwise distinct, and each is nondecreasing in~$x_n$ with supremum~$1$.

Here $F(s)=-\frac92s^{4/3}(1-s^{1/3})^2$ on $[0,1]$, so $Z_1=\{0\}$. Thus, for $M=1$, the admissible measures in Corollary~\ref{cor:continuous-amplitude}\textup{(ii)} are precisely the nonnegative multiples of the Dirac mass~$\delta_0$ at zero. By~\eqref{eq:arrival-measure}, the solution corresponding to~$a\delta_0$ is~$u_a$.
\end{remark}

\begin{remark}[Global boundedness in the comparison theorem]\label{rem:bounded-comparison}
In Theorem~\ref{thm:comparison}\textup{(i)}, the assumption that $u$ is globally bounded cannot be weakened to strip-boundedness, even if $f$ is locally Lipschitz and $V$ solves the horizontal equation. For $n\ge2$, define
\begin{align*}
\begin{aligned}
V(x')&=e^{x_1^2},\qquad a(x_1)=\tfrac1{16}\log(1+x_1^2),\\
u(x)&=V(x')\bigl(1-e^{-(x_n-a(x_1))_+}\bigr)^3,\qquad f(s)=-s\bigl(2+4\log\max\{s,1/8\}\bigr)\quad(s\ge0).
\end{aligned}
\end{align*}
The function~$f$ is locally Lipschitz and satisfies $f(0)=0$. Since $V\ge1$ and $\Delta_{x'}V/V=2+4x_1^2$, we have $-\Delta_{x'}V=f(V)$. The first two derivatives of $t\mapsto(1-e^{-t_+})^3$ vanish at $t=0$, so $u\in C^2(\overline{\mathbb R^n_+})$. Since $a\ge0$, we have $u=0$ on $\partial\mathbb R^n_+$. Moreover, $0\le u\le V$ in $\mathbb R^n_+$.

To verify that $-\Delta u\le f(u)$, it suffices to consider $t=x_n-a(x_1)>0$, since $-\Delta u=f(u)=0$ for $x_n\le a(x_1)$. Write $\phi(t)=(1-e^{-t})^3$ and $r=e^{-t}$. A direct computation yields
\[
\frac{\Delta u+f(u)}{V} =(1+a'^2)\phi''-(a''+4x_1a')\phi' +4\phi\log\frac{V}{\max\{V\phi,1/8\}} .
\]
We have $|a'|\le1/16$, $a''\le1/8$, and $4x_1a'\le1/2$, so $a''+4x_1a'\le5/8$. Moreover, $\phi'=3r(1-r)^2$ and $\phi''=3r(1-r)(3r-1)$. If $r\ge1/2$, then $\phi''/\phi'=(3r-1)/(1-r)\ge1$. Since the logarithmic term is nonnegative, the right-hand side is at least $3\phi'/8>0$. If $r\le1/2$, then $V\phi\ge1/8$ and $-\log(1-r)\ge r$. After division by $3r(1-r)>0$, the right-hand side is bounded below by
\[
(1+a'^2)(3r-1)-(a''+4x_1a')(1-r)+4(1-r)^2 \ge (1-r)(3/8-a'^2)>0 .
\]
The first inequality follows from $3r-1\ge-(1-r)$, $a''+4x_1a'\le5/8$, and $4(1-r)^2\ge2(1-r)$, while $|a'|\le1/16$ ensures that $3/8-a'^2>0$. Thus $-\Delta u\le f(u)$ in $\mathbb R^n_+$.

Finally, fix $A>0$. If $0<x_n<A$ and $u(x)>0$, then $a(x_1)<A$ and hence $x_1^2<e^{16A}-1$. Since $u\le V$, it follows that $u$ is strip-bounded. Along $x_n=a(x_1)+1$, however, we have $u(x)=e^{x_1^2}(1-e^{-1})^3\to\infty$ as $|x_1|\to\infty$. Thus $\sup u=+\infty>\inf V=1$, so no scalar solution~$U$ with $U\le\inf V$ can dominate~$u$.
\end{remark}

\begin{remark}[Other hypotheses in the comparison theorem]
The following examples illustrate the role of the remaining hypotheses in Theorem~\ref{thm:comparison}\textup{(i)}.
\begin{enumerate}
\item[\textup{(i)}] For $f(s)=2s(1-s^2)$, the functions $u(x)=\tanh x_n$ and $V\equiv0$ solve their respective equations. Since $\sup u=1>\inf V=0$, the assumption $u\le V$ is essential. Even when $u\le V$, the inequality $\sup_{\mathbb R^n_+}u\le\inf_{\mathbb R^n_+}V$ may fail if $V$ is allowed to depend on~$x_n$. Indeed, for the same~$f$, take $V=u=\tanh x_n$.

\item[\textup{(ii)}] To see that the supersolution inequality is essential, take $f\equiv6n$,
\[
u(x)=(1-|x-2e_n|^2)_+^3,\qquad\text{and}\qquad V(x')=(1-|x'|^2)_+^3.
\]
Then $u=0$ on $\partial\mathbb R^n_+$ and $0\le u\le V$ in $\mathbb R^n_+$. Writing $r=|x-2e_n|$, we have
\[
-\Delta u=6n(1-r^2)^2-24r^2(1-r^2)\le6n \qquad(r<1),
\]
and $-\Delta u=0$ for $r\ge1$. For $|x'|>1$, however, $-\Delta_{x'}V=0<6n=f(V)$, so $V$ is not a supersolution. Again, $\sup u=1>\inf V=0$.

The subsolution inequality is also essential. For example, take $f\equiv0$, $V\equiv1$, and $u(x)=1-e^{-x_n}$. Then $-\Delta u=e^{-x_n}>f(u)=0$. The only bounded nonnegative solution of $-U''=0$ on $(0,\infty)$ with $U(0)=0$ is $U\equiv0$, which cannot dominate~$u$.

\item[\textup{(iii)}] If we drop the condition $u=0$ on $\partial\mathbb R^n_+$, we may take $f\equiv0$ and $u=V\equiv1$. The scalar problem still requires $U(0)=0$, so its only solution is $U\equiv0$, which cannot dominate~$u$. For $n\ge2$, the zero Dirichlet condition is also essential in Theorem~\ref{thm:comparison}\textup{(ii)} and Theorem~\ref{thm:classification}. Indeed, for $f(s)=s-2$, $u(x)=2+\cos x_1$ is a bounded positive solution with $u_{x_n}=0$. It depends on~$x_1$ and satisfies $f(\sup u)=1$. In dimension one, the solution $u(x)=2+\cos x_n$ of the same equation shows that the zero Dirichlet condition is essential in Theorem~\ref{thm:classification} and in the BCN conjecture.

\item[\textup{(iv)}] If the nonnegativity assumption on~$u$ in Theorem~\ref{thm:comparison}\textup{(i)} is dropped, the scalar problem may have no solution. For $f(s)=-1-s$ on $\mathbb R$, take $u(x)=e^{-x_n}-1$ and $V\equiv0$. Then $-\Delta u=f(u)$, $-\Delta_{x'}V=0\ge f(V)$, and $u\le V$. The bound $0\le U\le\inf V=0$ forces $U\equiv0$, which fails to satisfy $-U''=f(U)$ since $f(0)=-1$. In the theorem, the nonnegativity of~$V$ follows from $0\le u\le V$.
\end{enumerate}
\end{remark}

\begin{remark}[Continuity and integrability]
The comparison in Theorem~\ref{thm:comparison}\textup{(i)} may fail if $f$ is changed at a single value attained by~$u$. Let $f(s)=1-s$ for $s\ne1/2$ and $f(1/2)=2$. Then $u(x)=1-e^{-x_n}$ satisfies $-\Delta u=f(u)$ in the sense of distributions, since the level set $\{u=1/2\}=\{x_n=\log 2\}$ has Lebesgue measure zero. Moreover, $V\equiv1$ solves the horizontal equation. Suppose that a classical solution~$w$ of~\eqref{prob:dirichlet} satisfies $w(x',x_n)>1/2$ at some point. Since $w(x',0)=0$, there exists a first height~$t_0>0$ at which $w(x',t_0)=1/2$. For $0<t<t_0$, we have $-\Delta w(x',t)=1-w(x',t)$. Letting $t\uparrow t_0$ and using the continuity of~$\Delta w$, we obtain $-\Delta w(x',t_0)=1/2$, whereas the equation requires $-\Delta w(x',t_0)=f(1/2)=2$. In particular, no $C^2$ solution of the scalar problem in Theorem~\ref{thm:comparison}\textup{(i)} can dominate~$u$.

We still have $f(1)=0$, and changing $f$ at $1/2$ does not affect the integral defining~$F$. Since $F(s)=s-s^2/2$, we have $F(1)-F(s)=(1-s)^2/2$ on $[0,1]$. For $M=1$, the integral in~\eqref{eq:continuous-amplitude} equals $-\log(1-b)$ for $0<b<1$. Thus all the scalar conditions in Corollary~\ref{cor:continuous-amplitude}\textup{(i)} hold, although no classical solution with supremum~$1$ exists.

The conclusion $f(\sup u)=0$ in Theorem~\ref{thm:comparison}\textup{(ii)} may also fail if $f$ is discontinuous at $\sup u$, even when $u$ never attains this value. For the same function $u(x)=1-e^{-x_n}$, let $f(s)=1-s$ for $0\le s<1$ and $f(s)=1$ for $s\ge1$. Since $u(x)<1$ for every $x\in\mathbb R^n_+$, $u$ is a classical solution of~\eqref{prob:dirichlet}. However, $f(\sup u)=f(1)=1$.

Finally, the integrability condition in~\eqref{eq:continuous-amplitude} is essential even for locally Lipschitz~$f$. For $M=1$, take $F(s)=-s^2(1-s)^2$ on $[0,1]$, extend $F$ by zero to $(1,\infty)$, and let $f=F'$. Then $f$ is locally Lipschitz, $f(1)=0$, and $F(s)<F(1)$ for $0<s<1$. However,
\[
\int_0^b\frac{ds}{\sqrt{2(F(1)-F(s))}} =\int_0^b\frac{ds}{\sqrt{2}\,s(1-s)}=+\infty \qquad (0<b<1),
\]
since the integrand is asymptotic to $1/(\sqrt{2}\,s)$ as $s\downarrow0$.
\end{remark}

\begin{remark}[Ordering and periodicity under H\"older continuity]
For any $\alpha\in(0,1)$, the existence criterion and the conclusions on uniqueness, ordering and periodicity in Corollary~\ref{cor:amplitude} may fail if $f$ is only locally $\alpha$-H\"older continuous. To see this, define $G(s)=[s|s-1|(2-s)]^{1+\alpha}$ on $[0,2]$, extend $G$ by zero to $(2,\infty)$, and let $f=-G'$. Then $F=-G$. Near each $j\in\{0,1,2\}$, the restriction of $G$ to $[0,2]$ is the product of $|s-j|^{1+\alpha}$ and a smooth positive function. Hence $G'(j)=0$ for $j=0,1,2$ and $f\in C^{0,\alpha}_{\mathrm{loc}}([0,\infty))$. Moreover, $(2G)^{-1/2}$ is integrable on $[0,2]$, since near each such $j$ it is of order $|s-j|^{-(1+\alpha)/2}$.

For $M=1,2$, let $U_M$ denote the nondecreasing solution with supremum~$M$ corresponding to the zero measure in Corollary~\ref{cor:continuous-amplitude}. Both solutions attain their suprema in finite time. For $M=1$, the endpoint condition in Corollary~\ref{cor:amplitude}\textup{(i)} fails since $F(1)=f(0)=0$. For $M=2$, the condition $F(s)<F(M)$ for all $s\in(0,M)$ fails because $F(1)=F(2)$. Thus neither condition is necessary under H\"older continuity. Moreover, since $0\in Z_1\cap Z_2$, the measures $a\delta_0$ with $a\ge0$ yield distinct solutions for each of these two suprema. By~\eqref{eq:arrival-measure}, the solution corresponding to~$a\delta_0$ is $U_M((x_n-a)_+)$. In particular, for $a>0$ we have $U_2((x_n-a)_+)=0<U_1(x_n)$ whenever $0<x_n\le a$, so the ordering in Corollary~\ref{cor:amplitude}\textup{(iii)} fails.

For $M=1,2$, reflect the restriction of~$U_M$ to $[0,T_0(M)]$ about $x_n=T_0(M)$ and extend the resulting function periodically. At both endpoints of this interval, $U_M'=0$ by the energy identity and $U_M''=0$ by the equation, since $F(0)=F(M)=f(0)=f(M)=0$. This yields two nonconstant nonnegative $C^2$ periodic solutions with distinct suprema. Since the zero solution also exists, neither is the least in the pointwise order.
\end{remark}

\begin{remark}[A non-atomic waiting measure]\label{rem:cantor}
For a non-atomic measure~$\nu$ in Corollary~\ref{cor:continuous-amplitude}, the solution~$U_\nu$ can be strictly increasing on $[0,T_\nu(M))$ even though $U_\nu'$ vanishes on a set of positive measure in this interval. A related construction for first-order equations appears in~\cite[Example~1.2 and Remark~3.2]{BressanMazzolaNguyen2023}.

To construct such a solution of~$-U''=f(U)$ with positive initial slope, let $K\subseteq[1,2]$ be the Cantor set obtained by retaining the two end intervals of relative length~$1/16$ at each step. Let $p(s)=(1-s)^{2/3}$ on $[0,1]$ and $p=0$ on~$K$. On each component~$(a,b)$ of $[1,2]\setminus K$, define $p(s)=[(s-a)(b-s)/(b-a)]^{2/3}$. Let $F=(1-p^2)/2$ on $[0,2]$ and $F=1/2$ on $(2,\infty)$. Writing $d(s)=\operatorname{dist}(s,K)$, we have $p(s)^2\le d(s)^{4/3}$ and $|F'(s)|\le(2/3)d(s)^{1/3}$ on $[0,2]\setminus K$. For $s_0\in K$, the first estimate implies that $|F(s)-F(s_0)|\le |s-s_0|^{4/3}/2$ for all $s\in[0,2]$. Hence $F'(s_0)=0$, and the second estimate shows that $F'$ is continuous at~$s_0$. Thus $F\in C^1([0,\infty))$ and $F(0)=0$. With $f=F'$, we have $p(s)=\sqrt{2(F(2)-F(s))}$ on $[0,2]$ and $Z_2=K\cap[0,2)$.

The intervals retained at step~$j$ have total length $(2/16)^j$, so $K$ has Lebesgue measure zero. Each removed interval of length~$L$ contributes $L^{1/3}\int_0^1[z(1-z)]^{-2/3}\,dz$ to $\int_0^2p(s)^{-1}\,ds$. At step~$j\ge1$, we remove $2^{j-1}$ intervals of length $14\cdot16^{-j}$. The resulting series converges since $2/16^{1/3}<1$, and $\int_0^1p(s)^{-1}\,ds=3$. Let $\nu$ be the restriction to $[0,2)$ of the Cantor probability measure on~$K$ that assigns mass $2^{-j}$ to each interval retained at step~$j$. The restriction has mass one since the Cantor measure has no atoms, and its support in $[0,2)$ is contained in~$Z_2$. Thus Corollary~\ref{cor:continuous-amplitude} applies.

Since $\nu$ has no atoms, the first arrival time in~\eqref{eq:arrival-measure} extends continuously to $[0,2]$ and is strictly increasing. Its inverse~$U_\nu$ is therefore strictly increasing on $[0,T_\nu(2)]$. Since $U_\nu'=p(U_\nu)$ and $|K|=0$, the decomposition of the time measure in Section~\ref{sec:amplitude} yields
\[
\bigl|\{x_n\in(0,T_\nu(2)):U_\nu'(x_n)=0\}\bigr| =\nu(K\cap[0,2))=1.
\]
The solution~$U_0$ corresponding to the zero measure has the same initial slope, $U_0'(0)=U_\nu'(0)=1$, and reaches $2$ one unit of time earlier.
\end{remark}

\subsection{Consequences for Dirichlet problems}

For locally Lipschitz~$f$, Theorem~\ref{thm:classification}\textup{(ii)} recovers the symmetry results discussed above for globally bounded positive solutions of~\eqref{prob:dirichlet}. Suppose, for instance, that $f>0$ on $(0,z)$ and $f\le0$ on $[z,\infty)$ for some $z>0$, as in Farina~\cite[Theorem~5.2]{Farina2003}. Then every such solution~$u$ satisfies $\sup u=z$. This holds in every dimension without Farina's additional growth assumption near zero. Indeed, $M=\sup u$ satisfies $f(M)=0$, so $M\ge z$. If $M>z$, then $F(M)\le F(z)$, contradicting Corollary~\ref{cor:amplitude}\textup{(i)}.

Efendiev and Hamel~\cite[Theorem~2.2]{EfendievHamel2011} assume $f\ge0$ and $\liminf_{h\downarrow0}f(s+h)/h>0$ whenever $f(s)=0$. Hence, for every positive zero~$z$ of~$f$, we have $F(t)<F(z)$ for $0\le t<z$. Corollary~\ref{cor:amplitude} thus recovers their classification. Apart from the zero solution when $f(0)=0$, all bounded nonnegative solutions are one-dimensional and increase strictly to a positive zero of~$f$. Once boundedness is known in the setting of Beuvin and Farina~\cite[Theorems~1.2--1.4]{BeuvinFarina2026}, Theorem~\ref{thm:classification}\textup{(ii)} yields one-dimensional symmetry, $u_{x_n}>0$ and $f(\sup u)=0$ for every nonzero solution~$u$. In particular, if $f$ is locally Lipschitz and $f>0$ on $(0,\infty)$, there is no globally bounded positive solution.

Consider the case $p=2$ of Le's symmetry theorem~\cite[Theorem~1 and Remarks~1--2]{Le2026}. If $f$ is locally Lipschitz, every bounded weak solution~$u\in C(\overline{\mathbb R^n_+})$ of~\eqref{prob:dirichlet} is $C^2$ in the interior by elliptic regularity. For $u>0$, Theorem~\ref{thm:classification}\textup{(ii)} then implies that $u$ is one-dimensional, $u_{x_n}>0$ and $f(M)=0$, where $M=\sup u$. We need not assume a priori that $f(M)=0$ or that $f$ has no zeros in $(M-\varepsilon,M)$ for some $\varepsilon>0$.

Suppose that $f$ is continuous, with $f>0$ on $(0,a)$ and $f<0$ on $(a,\infty)$ for some $a>0$, as in Du~\cite[Theorems~7.1 and~7.3]{Du2006}. By Corollary~\ref{cor:continuous-amplitude}, every nonzero bounded classical solution nondecreasing in~$x_n$ has supremum~$a$. Since $F(s)<F(a)$ for $0\le s<a$, we have $Z_a=\varnothing$ and hence $\nu=0$. As in Du's result, the solution reaches $a$ at $x_n=T_a$ and remains constant thereafter if $T_a<\infty$. Otherwise, it approaches $a$ without attaining it. Thus a solution can reach its supremum in finite time even when the waiting measure is zero. For more general continuous~$f$, waiting may occur at lower levels. If $f$ is locally Lipschitz, Du's bounded positive weak solutions that vanish continuously on the boundary are classical in the interior. Thus Theorem~\ref{thm:classification}\textup{(ii)} and Corollary~\ref{cor:amplitude} recover Du's symmetry result and determine the one-dimensional solution.

\begin{remark}[The linear model]
For $f(s)=s-1$, the only strip-bounded nonnegative classical solution of~\eqref{prob:dirichlet} is $u(x)=1-\cos x_n$. Indeed, if case~\textup{(ii)} of Theorem~\ref{thm:classification} held, then $w=u_{x_n}>0$ would satisfy $-\Delta w=w$. Choose a ball $B\Subset\mathbb R^n_+$ with first Dirichlet eigenvalue $\lambda_1<1$, and let $\psi$ be a positive first eigenfunction. Since $\partial_\nu\psi<0$ on $\partial B$, Green's identity gives $(1-\lambda_1)\int_B w\psi=\int_{\partial B}w\partial_\nu\psi<0$, a contradiction. As $f(0)=-1$, only case~\textup{(iii)} remains. Solving $-U''=U-1$ with $U(0)=U'(0)=0$ yields $U(t)=1-\cos t$. This recovers the result of Farina and Soave~\cite[Theorem~1.1]{FarinaSoave2013} for strip-bounded solutions. Without any boundedness assumption, uniqueness was proved by Farina and Sciunzi~\cite[Theorem~1.2]{FarinaSciunzi2016} in dimension two and by Cort\'azar, Elgueta and Garc\'ia-Meli\'an~\cite{CortazarElguetaGarciaMelian2016} in higher dimensions. See also~\cite[Remark~3]{Le2026}.
\end{remark}

\begin{remark}[Normalized reactions in the half-space]
Let $f$ be locally Lipschitz with $f(0)=f(1)=0$. We consider three classes of reactions.
\begin{itemize}
\item Monostable: $f>0$ on $(0,1)$.
\item Ignition: $f=0$ on $[0,\theta]$ and $f>0$ on $(\theta,1)$ for some $\theta\in(0,1)$.
\item Unbalanced bistable: $f<0$ on $(0,\theta)$ and $f>0$ on $(\theta,1)$ for some $\theta\in(0,1)$, and $F(1)>0$.
\end{itemize}
In each case, $F(1)>0$, $F(t)<F(1)$ for $0<t<1$, and $F(M)\le0$ for every zero $M\in(0,1)$ of~$f$. Since $f(0)=0$, Corollary~\ref{cor:amplitude} implies that~\eqref{prob:dirichlet} has exactly one nonzero classical solution with values in $[0,1]$. This solution depends only on~$x_n$ and increases strictly to~$1$ as $x_n\to\infty$. If, in addition, $f\le0$ on $[1,\infty)$, no bounded positive solution can have supremum $M>1$, since $F(M)\le F(1)$ would contradict Corollary~\ref{cor:amplitude}\textup{(i)}.

Now suppose that $f$ is locally Lipschitz, $f>0$ on $(0,\mu)$ and $f\le0$ on $[\mu,\infty)$ for some $\mu>0$. By Corollary~\ref{cor:amplitude}, there is a unique bounded positive solution $u(x)=U(x_n)$. Here $0<U(t)<\mu$ and $U'(t)>0$ for $t>0$, and $U(t)\to\mu$ as $t\to\infty$. Since $U'(0)=\sqrt{2F(\mu)}>0$, we have $u(x',x_n)\ge U'(0)x_n/2$ for all sufficiently small $x_n>0$, uniformly in~$x'$. Moreover, $\partial_\xi u=\xi_n U'(x_n)>0$ for every unit vector~$\xi$ with $\xi_n>0$. Thus, in the half-space, the conclusions of Berestycki, Caffarelli and Nirenberg~\cite[Theorems~1.1--1.2]{BerestyckiCaffarelliNirenberg1997CPAM} hold without their assumptions on the growth of~$f$ near zero and its monotonicity in a left neighborhood of~$\mu$.

For zero Dirichlet data ($\rho=0$), our classification recovers the monostable uniqueness result of Berestycki and Graham~\cite[Theorem~1.1]{BerestyckiGraham2022} in the half-space. For the ignition and unbalanced bistable reactions defined above, uniqueness among nonzero solutions with values in $[0,1]$ does not require the additional assumption that $u\ge\theta+\delta$ on a sufficiently large ball for some $\delta>0$. Under the bistable assumptions of Berestycki, Graham and Wei~\cite[Theorem~1.1]{BerestyckiGrahamWei2025}, we obtain uniqueness, strict monotonicity in~$x_n$ and convergence to~$1$ uniformly in~$x'$. For their field-type reactions, the only positive zero~$\theta$ of~$f$ satisfies $F(\theta)<0$, so Corollary~\ref{cor:amplitude}\textup{(i)} also yields the half-space case of their nonexistence theorem~\cite[Theorem~1.3]{BerestyckiGrahamWei2025}. Their results hold more generally for uniformly Lipschitz epigraphs bounded from below.

For monostable reactions with $f<0$ on $(1,\infty)$, our classification recovers the half-space case of the symmetry and uniqueness theorem of Berestycki and Graham~\cite[Theorem~1.3]{BerestyckiGraham2026} without assuming $f\in C^{1,\gamma}$ or $f'(0)>0>f'(1)$. In particular, if $f(s)\sim As^\beta$ as $s\downarrow0$, uniqueness holds for every $A>0$ and $\beta>1$. Indeed, $f>0$ on $(0,1)$ implies $F(t)<F(1)$ for $0<t<1$. Thus no further restriction on~$\beta$ is needed in the half-space case of their Open Question~6~\cite[Section~8.4]{BerestyckiGraham2026}. Our argument does not address the question for general domains. In fact, Ji~\cite{Ji2026Epigraphs} constructs, for each $n\ge3$, a positive reaction (in the sense of that paper) and a uniformly $C^{2,\gamma}$ epigraph admitting multiple bounded positive solutions with zero Dirichlet data.
\end{remark}

\begin{remark}[A Liouville theorem for bounded solutions]
Suppose that $f\in C([0,\infty))$ is nonnegative and that $s\mapsto f(s)/s$ is nondecreasing on $(0,\infty)$. Then every globally bounded classical solution~$u$ of~\eqref{prob:dirichlet} with $u_{x_n}\ge0$ is identically zero. Indeed, if $M=\sup_{\mathbb R^n_+}u>0$, then Theorem~\ref{thm:comparison}\textup{(ii)} implies that $u(x)=U(x_n)$ and $f(M)=0$. Since $0\le f(s)/s\le f(M)/M=0$ for $0<s\le M$, we have $f=0$ on $[0,M]$ by continuity. Hence $-U''=f(U)=0$ on $(0,\infty)$, so $U$ is affine. Since $U$ is bounded and $U(0)=0$, it follows that $U\equiv0$, a contradiction. If $f$ is also locally Lipschitz, the assumption $u_{x_n}\ge0$ can be replaced by $u\ge0$, since $f\ge0$ rules out case~\textup{(iii)} of Theorem~\ref{thm:classification}.

For $n\ge2$, Li and Souplet~\cite[Theorem~1.2]{LiSouplet2026} prove that every classical solution with $u_{x_n}\ge0$ is identically zero under the additional assumptions $f\in C^1([0,\infty))$ and $f\not\equiv0$. They do not require $u$ to be bounded.

Every continuous nonnegative convex function~$f$ with $f(0)=0$ satisfies $f(s)/s\le f(t)/t$ for $0<s\le t$. Thus, for globally bounded solutions, we recover the nonexistence results of Beuvin and Farina~\cite[Theorem~1.3]{BeuvinFarina2026} in the case $f(0)=0$ and of Dupaigne, Sirakov and Souplet~\cite[Theorem~1.3 and Section~4]{DupaigneSirakovSouplet2022}, including the case $f(s)=s^p$ with $p>1$. The latter authors also assume that $f\in C^1([0,\infty))\cap C^2((0,\infty))$ and $f\not\equiv0$, but do not require solutions with $u_{x_n}\ge0$ to be bounded.
\end{remark}

\subsection{Strategy of the proofs}

In Section~\ref{sec:comparison} we show that, for $n\ge2$, every globally bounded solution that is nondecreasing in~$x_n$ has a constant vertical limit. Inspired by Caffarelli~\cite{Caffarelli1987}, we construct a supersolution by minimizing this limit over horizontal segments determined by circular distances. As in the scalar uniqueness proof of Berestycki, Caffarelli and Nirenberg~\cite{BerestyckiCaffarelliNirenberg1993}, we compare inverse heights at the same level. The reaction terms cancel as the regularization parameter tends to zero, while an exponential weight controls the contribution from the lateral boundary. To prove Theorem~\ref{thm:comparison}\textup{(i)}, we show that the greatest solution between the prescribed bounds is nondecreasing in~$x_n$. Since its vertical limit is constant, comparison with horizontal translates shows that the solution is one-dimensional. Appendix~\ref{app:power} gives another proof that the vertical limit is constant for globally bounded positive solutions when $f$ is locally Lipschitz.

In Section~\ref{sec:reflection} we use the method of moving planes to classify strip-bounded solutions for $n\ge2$. When $f(0)<0$, the main difficulty is to rule out a finite stopping height at which the reflection difference remains strictly positive while a sequence of horizontal translates of~$u$ converges to a periodic profile~$Q$. We project the reflection difference onto $Q'$ and estimate the averaged error by integrating the difference quotients of~$f$ along vertical lines. This requires only local Lipschitz continuity of~$f$ and yields propagation estimates with arbitrarily small exponential rates. The first Dirichlet eigenvalue of the linearized operator on one period $(0,P)$ is negative, so we can bound $u-Q$ in terms of its negative part. For each $A>0$, we normalize a sequence of horizontal translates of $u-Q$ by the local $L^2$ norms of their negative parts. Passing to a subsequence, we obtain a nonzero solution~$v$ of the linearized equation with $\|v\|_{L^1(B_1^{n-1}(x')\times(0,P))}\le Ce^{A|x'|}$. The limit~$v$ inherits the reflection inequality and satisfies $v(x',0)=0$ and $v_{x_n}(x',0)\ge0$. For sufficiently small~$A$, a test function with positive trace at $x_n=0$ and zero Cauchy data at $x_n=P$ rules out such a limit. If $u$ is globally bounded and increasing in~$x_n$, the constancy of its vertical limit yields $f(\sup u)=0$, as required by the BCN symmetry theorem.

We prove Theorem~\ref{thm:comparison}\textup{(ii)} in Section~\ref{sec:symmetry}. For $n\ge2$, Lemma~\ref{lem:constant-limit} shows that the vertical limit is $M=\sup u$ and that $f(M)=0$. Theorem~\ref{thm:comparison}\textup{(i)} with $V\equiv M$ yields $F(s)\le F(M)$ on $[0,M]$, and a Modica-type argument gives
\[
\frac12|Du|^2\le F(M)-F(u).
\]
We first assume that $F(s)<F(M)$ for $0<s<M$. We define the delay at level~$s$ as the difference between the first arrival time and the scalar travel time to~$s$. If $\inf_{x'}u(x',h)>0$ for some $h>0$, comparison in large balls bounds this delay by~$h$. The main difficulty arises when $F(M)=f(0)=0$, since $u$ may then vanish on an initial segment of a vertical line. Energy and stress estimates show that the first arrival heights grow sublinearly in~$|x'|$. They also show that if $u(x',t)=M/2$ for large~$t$, then $u(\cdot,t/2)\le M-\alpha$ on a fixed positive fraction of $B_{t/4}^{n-1}(x')$ for some fixed $\alpha>0$. The vertical stress identity yields differential inequalities for smoothed quadratic moments of the delay. For bounded delays, the mean value inequality applied to two such moments shows that all delays coincide. For unbounded delays, radial comparison with a perturbed potential and mean value inequalities at two horizontal scales contradict the lower bound in~\eqref{eq:late-columns}. Finally, $Du=D^2u=0$ on $\{u=s\}$ whenever $0<s<M$ and $F(s)=F(M)$. Truncation at these levels reduces the problem to intervals where $F<F(M)$.

Section~\ref{sec:amplitude} completes the classification of globally bounded solutions in the two classes considered above. For continuous~$f$, we write the time measure of a nondecreasing profile with supremum $M>0$ as the sum of $ds/\sqrt{2(F(M)-F(s))}$ and a measure supported on~$Z_M$. For locally Lipschitz~$f$, the energy identity and uniqueness for the Cauchy problem yield the existence and uniqueness criteria for a given supremum. Comparing first arrival times shows that $\sup u<\sup v$ implies $u<v$ throughout the half-space.

\section{Comparison with a horizontal supersolution}\label{sec:comparison}

Throughout this section we assume that $n\ge2$. The subsolution~$u$ in Theorem~\ref{thm:comparison}\textup{(i)} need not be nondecreasing in~$x_n$. We first prove that every globally bounded solution that is nondecreasing in~$x_n$ has a constant vertical limit. We then apply this result to the greatest solution~$w$ between~$u$ and the bounded supersolution constructed below. The resulting bound $\sup w\le\inf V$ allows us to compare~$w$ with its horizontal translates.

\subsection{Comparison of inverse heights}

On each vertical line we use the change of variables from the scalar uniqueness proof of Berestycki, Caffarelli and Nirenberg~\cite[proof of Lemma~4, p.~31]{BerestyckiCaffarelliNirenberg1993}. To allow for plateaus, we add $\delta x_n$, with $\delta>0$, to both functions before inverting them. At a common level, the two arguments of~$f$ differ by at most $\delta T$, where $T$ is the height of the cylinder. By continuity of~$f$, the resulting error tends to zero as $\delta\downarrow0$.

\begin{lemma}\label{lem:inverse-comparison}
Let $L,T>0$, and let $a$ and $b$ be nonnegative Lipschitz functions on $B_L^{n-1}\times[0,T]$, both nondecreasing in $x_n$. Assume that $a(x',0)=0$ and $a(x',T)\le b(x',T)$. Suppose further that
\begin{equation}\label{eq:drift-comparison}
-\Delta a\le f(a),\qquad -\Delta b\ge f(b)+\frac{x_n}{T^2}b_{x_n}
\end{equation}
in the sense of distributions on $B_L^{n-1}\times(0,T)$, where $f$ is continuous on a bounded interval containing the ranges of $a$ and $b$. Define the generalized inverse height
\[
h_a(x',s)=\inf\{t\in[0,T]:a(x',t)\ge s\},\qquad \inf\varnothing=T.
\]
For $0\le t<T$, the identity $\{h_a\le t\}=\{s\le a(x',t)\}$ shows that $h_a$ is Borel measurable. As we show in the proof, the integrals below are independent of the choice of inverse height at plateau values. Define
\begin{align*}
\begin{aligned}
\mathcal H(x')&=\int_0^T b_{x_n}(x',x_n)^2[x_n-h_a(x',b(x',x_n))]_+^2\,dx_n,\\
H(R)&=\int_{B_R^{n-1}}\mathcal H(x')\,dx'\qquad(0<R\le L).
\end{aligned}
\end{align*}
The following estimates hold with an absolute constant~$C$.
\begin{align}\label{eq:inverse-estimates}
\begin{aligned}
\int_{B_L^{n-1}}\xi^2\mathcal H\,dx'&\le4T^2\int_{B_L^{n-1}}|D\xi|^2\mathcal H\,dx' &&(\xi\in C_c^\infty(B_L^{n-1})),\\
H(R)&\le CT^2R^{-2}H(2R) && (2R<L),\\
H(R)&\le CT^4R^{-2}\int_{B_{2R}^{n-1}\times(0,T)}a_{x_n}^2 && (2R<L).
\end{aligned}
\end{align}
\end{lemma}

\begin{proof}
For $\delta>0$, set $v=a+\delta x_n$ and $z=b+\delta x_n$. For $g\in\{v,z\}$, define
\[
\Omega_g=\{(x',s):x'\in B_L^{n-1},\ g(x',0)<s<g(x',T)\}.
\]
For each $x'$, extend $h_g(x',\cdot)$ by $0$ below the range of $g(x',\cdot)$ and by $T$ above it. The extension is Lipschitz, since
\[
|h_g(x',s)-h_g(y',r)|\le\delta^{-1} \bigl(|s-r|+\operatorname{Lip}(g)|x'-y'|\bigr).
\]
Write $q_g=g_{x_n}(x',h_g)$ and $\beta_g=D_{x'}g(x',h_g)$. Differentiating $g(x',h_g(x',s))=s$ gives, almost everywhere in $\Omega_g$,
\[
D_{x'}h_g=-\beta_g/q_g,\qquad (h_g)_s=1/q_g.
\]
Set
\[
A(\zeta,\lambda)=\left(\frac{\zeta}{\lambda},-\frac{1+|\zeta|^2}{2\lambda^2}\right)\qquad(\lambda>0).
\]
We claim that
\[
\operatorname{div}A(Dh_z)\ge f(s-\delta h_z)+\frac{h_z}{T^2}(q_z-\delta),\qquad \operatorname{div}A(Dh_v)\le f(s-\delta h_v)
\]
in the sense of distributions on $\Omega_z$ and $\Omega_v$, respectively. Here the derivatives of the inverse heights are taken with respect to $(x',s)$, and $A(Dh_z)=(-\beta_z,-(q_z^2+|\beta_z|^2)/2)$. The map $(x',x_n)\mapsto(x',z)$ is bi-Lipschitz with Jacobian $z_{x_n}$. Thus, for every $\psi\in C_c^\infty(\Omega_z)$,
\begin{align*}
\begin{aligned}
\langle\operatorname{div}A(Dh_z),\psi\rangle &=-\int_{\Omega_z} A(Dh_z)\cdot D_{x',s}\psi\,dx'\,ds\\
&=\int_{B_L^{n-1}\times(0,T)} \left(z_{x_n}D_{x'}z,\frac{z_{x_n}^2-|D_{x'}z|^2}{2}\right) \cdot D_x[\psi(x',z)]\,dx'\,dx_n.
\end{aligned}
\end{align*}

To prove the inequality for $h_z$, mollify $b$ in the original variables $(x',x_n)$ with a nonnegative smooth kernel of unit mass supported in $B_\varepsilon$ and write $z_\varepsilon=b_\varepsilon+\delta x_n$. Fix $0\le\psi\in C_c^\infty(\Omega_z)$ and extend it by zero. Choose a compact neighborhood $K\Subset B_L^{n-1}$ of the horizontal projection of $\operatorname{supp}\psi$. Let $\omega$ be a modulus of continuity of~$f$ on a compact interval containing the ranges of $a$ and $b$ on $K\times[0,T]$. This choice is independent of $\delta$ and $\varepsilon$. Whenever $B_\varepsilon(x)\subseteq K\times(0,T)$, we have
\[
-\Delta z_\varepsilon\ge f(b_\varepsilon) +\frac{x_n}{T^2}(b_\varepsilon)_{x_n}-\omega(2\varepsilon\|Db\|_\infty)-\frac{\varepsilon}{T^2}\|b_{x_n}\|_\infty.
\]
The first error term accounts for the oscillation of $b$ on $B_\varepsilon(x)$, and the second for the variation of the drift coefficient $x_n/T^2$ on the same ball.

For sufficiently small $\varepsilon$, the support of $\psi(x',z_\varepsilon)$ lies in a fixed compact subset of the open cylinder. Indeed, $\operatorname{supp}\psi$ has positive distance from the graphs $s=z(x',0)$ and $s=z(x',T)$. Since $z$ is Lipschitz in $x_n$ and $|z_\varepsilon-z|\le\varepsilon\|Db\|_\infty$ wherever the convolution is defined, the support of $\psi(x',z_\varepsilon)$ stays a positive distance from $x_n=0$ and $x_n=T$. As $(z_\varepsilon)_{x_n}\ge\delta$, we may multiply the inequality by $(z_\varepsilon)_{x_n}\psi(x',z_\varepsilon)$ and integrate. The divergence of
\[
\left((z_\varepsilon)_{x_n}D_{x'}z_\varepsilon, \frac{(z_\varepsilon)_{x_n}^2-|D_{x'}z_\varepsilon|^2}{2}\right)
\]
is $(z_\varepsilon)_{x_n}\Delta z_\varepsilon$. Integrating by parts thus gives the expression for $\langle\operatorname{div}A(Dh_z),\psi\rangle$ in the original variables with $z_\varepsilon$ in place of $z$. As $\varepsilon\downarrow0$, $z_\varepsilon\to z$ locally uniformly and $Dz_\varepsilon\to Dz$ strongly in $L^2_{\rm loc}$. The gradients are uniformly bounded and both error terms tend to zero, so we may pass to the limit. On the right-hand side, substituting $ds=z_{x_n}\,dx_n$, $b=s-\delta h_z$ and $b_{x_n}=q_z-\delta$ yields the supersolution inequality for $h_z$. Mollifying $a$ instead of $b$ and omitting the drift term gives the subsolution inequality for $h_v$.

On $\Omega_z\cap\Omega_v$, direct substitution gives
\begin{align*}
\begin{aligned}
\mathcal D&=[A(Dh_z)-A(Dh_v)]\cdot(Dh_z-Dh_v)=\frac12(q_z^{-1}+q_v^{-1})\bigl(|\beta_z-\beta_v|^2+(q_z-q_v)^2\bigr),\\
|\beta_z-\beta_v|^2&\le 2\frac{q_zq_v}{q_z+q_v}\,\mathcal D.
\end{aligned}
\end{align*}
Fix $\xi\in C_c^\infty(B_L^{n-1})$ and $\eta>0$, and set $w_\eta=(h_z-h_v-\eta)_+$ and $\Omega=\Omega_z\cap\Omega_v$. Since $v(x',0)\le z(x',0)$ and $v(x',T)\le z(x',T)$, we have
\[
h_z>h_v\quad\Longrightarrow\quad z(x',0)<s<v(x',T).
\]
On the support of $\xi^2w_\eta$ we have $h_z-h_v\ge\eta$, so $\xi^2w_\eta$ is a nonnegative Lipschitz function compactly supported in~$\Omega$. We may therefore approximate it by nonnegative functions in $C_c^\infty(\Omega)$. Write $P=q_zq_v/(q_z+q_v)$. We subtract the inequality for $h_v$ from that for $h_z$ and test with $\xi^2w_\eta$. Using $Dw_\eta=\mathbf1_{\{w_\eta>0\}}(Dh_z-Dh_v)$ a.e., we obtain
\[
\int_{\{w_\eta>0\}}\xi^2\mathcal D +T^{-2}\int_\Omega\xi^2h_z(q_z-\delta)w_\eta\le 2\int_\Omega|\xi||D\xi|w_\eta|\beta_z-\beta_v| +\omega(\delta T)\int_\Omega\xi^2w_\eta.
\]
Here we choose $\omega$ as above, with $K$ a compact neighborhood of $\operatorname{supp}\xi$ in $B_L^{n-1}$. On $\{w_\eta>0\}$, the bound $|\beta_z-\beta_v|^2\le2P\mathcal D$ and Young's inequality yield
\[
2|\xi||D\xi|w_\eta|\beta_z-\beta_v| \le\tfrac12\xi^2\mathcal D+4|D\xi|^2P w_\eta^2.
\]
Moreover, $0\le w_\eta\le h_z\le T$, so $T^{-2}h_z(q_z-\delta)w_\eta\ge T^{-2}q_zw_\eta^2-\delta w_\eta/T$. Hence
\[
T^{-2}\int_\Omega\xi^2q_zw_\eta^2 \le4\int_\Omega|D\xi|^2P w_\eta^2 +(\delta/T+\omega(\delta T))\int_\Omega\xi^2w_\eta.
\]

With $\delta$ fixed, let $\eta\downarrow0$ and write $w_\delta=(h_z-h_v)_+$. Dominated convergence applies since $s$ ranges over a bounded interval for $x'\in\operatorname{supp}\xi$. We may choose this interval independently of $\delta$ for $0<\delta\le1$. Hence, as $\delta\downarrow0$, the bound $w_\delta\le T$ yields
\[
E_\delta:=(\delta/T+\omega(\delta T))\int_\Omega\xi^2w_\delta\longrightarrow0.
\]
We first use $P\le q_z$. Since $w_\delta=0$ outside $\Omega$, we may extend both integrals involving $q_z$ to $\Omega_z$ without extending $q_v$. Changing variables via $s=z(x',x_n)$ gives
\[
T^{-2}\int_{B_L^{n-1}}\xi^2\mathcal H_\delta\,dx' \le4\int_{B_L^{n-1}}|D\xi|^2\mathcal H_\delta\,dx'+E_\delta,
\]
where
\[
\mathcal H_\delta(x')=\int_0^T(b_{x_n}+\delta)^2 [x_n-h_v(x',b(x',x_n)+\delta x_n)]_+^2\,dx_n.
\]

Fix $x'$ and let $E_{x'}$ be the countable set of endpoint and plateau values of $a(x',\cdot)$. Suppose first that $b(x',x_n)\notin E_{x'}$. If this value lies in the range of $a(x',\cdot)$, it is attained at a unique height. Since $v$ converges uniformly to $a$, every subsequential limit of $h_v(x',b(x',x_n)+\delta x_n)$ equals that height. If the value lies outside the range, the regularized inverse is eventually equal to the corresponding endpoint $0$ or $T$.

For the exceptional values, the one-dimensional area formula gives
\[
\int_{\{x_n\in(0,T):\,b(x',x_n)\in E_{x'}\}} b_{x_n}(x',x_n)\,dx_n=0.
\]
Thus $b_{x_n}=0$ for a.e. $x_n$ such that $b(x',x_n)\in E_{x'}$, and the integrand defining $\mathcal H_\delta$ tends to zero there even if the inverse heights do not converge. For $0<\delta\le1$, the integrand is bounded a.e. by $(\|b_{x_n}\|_\infty+1)^2T^2$. Fubini's theorem and dominated convergence therefore give the first estimate in~\eqref{eq:inverse-estimates}.

For $2R<L$, choose $\xi\in C_c^\infty(B_{2R}^{n-1})$ with $\xi=1$ on $B_R^{n-1}$ and $|D\xi|\le C/R$. The second estimate then follows from the first. For the third estimate, we return to the inequality obtained as $\eta\downarrow0$ and use $P\le q_v$ and $w_\delta\le T$. Changing variables via $s=v(x',x_n)$ on the right-hand side gives
\[
T^{-2}\int_{B_L^{n-1}}\xi^2\mathcal H_\delta\,dx' \le4T^2\int_{B_{2R}^{n-1}\times(0,T)}|D\xi|^2(a_{x_n}+\delta)^2\,dx+E_\delta.
\]
Finally, we let $\delta\downarrow0$ and multiply both sides by $T^2$. The bound $|D\xi|\le C/R$ then yields the last estimate in~\eqref{eq:inverse-estimates}.
\end{proof}

\subsection{Constancy of the vertical limit}

If the vertical limit is nonconstant, we can choose a horizontal ball over which the solution reaches every level in a fixed interval by a common height~$t_0$. Using a smaller value of the limit at another point, we construct a supersolution that reaches these levels over the same ball only above $x_n=T/2$. For large~$T$, this contradicts the first estimate in~\eqref{eq:inverse-estimates}.

\begin{lemma}\label{lem:constant-limit}
Let $f\in C([0,\infty))$, and let $a$ be a globally bounded nonnegative distributional solution of~\eqref{prob:dirichlet}, continuous up to the boundary and nondecreasing in $x_n$. Then
\[
\lim_{x_n\to\infty}a(x',x_n)=M\qquad\text{for every }x'\in\mathbb R^{n-1},
\]
where $M=\sup_{\mathbb R^n_+}a$ and $f(M)=0$.
\end{lemma}

\begin{proof}
Since $a$ and $f(a)$ are bounded, interior estimates for Poisson's equation give uniform bounds on $Da$ and on the local $W^{2,p}$ norms of $a$ for $1<p<\infty$. Near $x_n=0$, solve Poisson's equation in a unit ball centered on this plane, with the odd extension of $f(a)$ as the source for $-\Delta$ and zero Dirichlet data. The solution is odd. Subtracting it from $a$ in the upper half-ball leaves a bounded harmonic function with zero trace on $x_n=0$. Odd reflection and interior estimates on a smaller ball yield the same bounds up to $x_n=0$, uniformly in the center.

The limit $W(x')=\lim_{x_n\to\infty}a(x',x_n)$ exists by boundedness and monotonicity in~$x_n$. For $h>0$, define $a_h(x',x_n)=a(x',x_n+h)$ on $\{x_n>-h\}$. The local $W^{2,p}$ bounds with $p>n$ give precompactness in $C^1$ on compact subsets of $\mathbb R^n$ as $h\to\infty$. Since $a_h(x',x_n)\to W(x')$ pointwise, the whole family converges to $W$ in $C^1_{\rm loc}$. Passing to the limit in the distributional equation yields $-\Delta_{x'}W=f(W)$. The uniform gradient bound for $a$ also implies that $W$ is globally Lipschitz.

We claim that $a(x',x_n)\le W(z)$ for every $x',z\in\mathbb R^{n-1}$ and $x_n>0$. Suppose instead that $a(x'_0,t_0)>W(z_0)$ for some $x'_0,z_0\in\mathbb R^{n-1}$ and $t_0>0$. Since $a(x'_0,t_0)\le W(x'_0)$, we have $x'_0\ne z_0$. Let $\ell=|z_0-x'_0|$ and $e=(z_0-x'_0)/\ell$. By continuity, we can choose a horizontal ball $K$ centered at $x'_0$ and $0<\alpha<\beta$ such that $W(x'+\ell e)<\alpha<\beta<a(x',t_0)$ on $K$.

Inspired by Caffarelli's variable-radius supremum~\cite[Lemma~9, pp.~146--147]{Caffarelli1987}, we construct a supersolution using circular distances. This construction produces the drift term in~\eqref{eq:drift-comparison} without changing the coefficient of $f(b)$.

Fix $T>1$, let $L=T^{3/2}$, and write $s=x'\cdot e$ and $x'_\perp=x'-se$. Define
\begin{align*}
\begin{aligned}
P_\lambda(s,x_n)&=-\lambda+\sqrt{(\lambda+s)^2+(T-x_n)^2} &&(L\le\lambda<\infty),\\
b(x',x_n)&=\min_{\lambda\in[L,\infty]}W(x'_\perp+P_\lambda(s,x_n)e) && (|x'|<L,\ 0\le x_n\le T),
\end{aligned}
\end{align*}
where $P_\infty=s$. The difference
\[
P_\lambda(s,x_n)-s=\frac{(T-x_n)^2}{\sqrt{(\lambda+s)^2+(T-x_n)^2}+\lambda+s}
\]
is nonincreasing in $\lambda$ and tends to zero as $\lambda\to\infty$. By continuity, $P_\lambda(s,x_n)$ ranges over $[s,P_L(s,x_n)]$ as $\lambda$ varies over $[L,\infty]$. Thus
\[
b(x',x_n)=\min_{0\le r\le P_L(s,x_n)-s}W(x'+re).
\]
The interval of minimization shrinks as $x_n$ increases, so $b$ is nondecreasing in $x_n$ and $b(x',T)=W(x')\ge a(x',T)$. For each $\lambda$, the map $x\mapsto x'_\perp+P_\lambda(s,x_n)e$ is $1$-Lipschitz by the orthogonal decomposition and the distance formula for $P_\lambda$. The branches and their pointwise minimum thus have Lipschitz constant at most $\|D_{x'}W\|_\infty$. In particular, $\|b_{x_n}\|_\infty\le\|D_{x'}W\|_\infty$.

We next show that $-\Delta b-T^{-1}b_{x_n}\ge f(b)$ in $\mathcal D'(B_L^{n-1}\times(0,T))$.

For fixed $\lambda\in[L,\infty]$, write $Z(x)=x'_\perp+P_\lambda(s,x_n)e$. Then
\[
DZ\,DZ^{\mathsf T}=\mathrm{Id}_{n-1},\qquad \Delta Z=-\frac{\partial_{x_n}Z}{T-x_n}.
\]
The first identity follows from the orthogonal decomposition and $|D_{s,x_n}P_\lambda|=1$. For finite $\lambda$, the second follows from $\Delta_{s,x_n}P_\lambda=(\lambda+P_\lambda)^{-1}$ and $(P_\lambda)_{x_n}=-(T-x_n)/(\lambda+P_\lambda)$. When $\lambda=\infty$, both identities hold since $Z(x)=x'$. For a mollification $W_\varepsilon$ of $W$, the chain rule yields
\[
-\Delta(W_\varepsilon\circ Z)=(-\Delta_{x'}W_\varepsilon)\circ Z +\frac{\partial_{x_n}(W_\varepsilon\circ Z)}{T-x_n}.
\]
Since $W_\varepsilon\to W$ in $C^1_{\rm loc}$ and $-\Delta_{x'}W_\varepsilon=(f(W))_\varepsilon\to f(W)$ locally uniformly, we may pass to the limit in distributions. We obtain the same identity for $W$ with $f(W\circ Z)$ in place of $(-\Delta_{x'}W_\varepsilon)\circ Z$. The right-hand side is continuous in the open cylinder.

For continuous $v$ and $g$, the inequality $-\Delta v\ge g$ holds in distributions if and only if $-\Delta\phi(x)\ge g(x)$ whenever a $C^2$ function $\phi$ touches $v$ from below at $x$. For necessity, replace $\phi$ by $\phi-|\cdot-x|^4$ to make the contact strict and mollify $v$ and $g$ in the interior. At local minimum points $x_\varepsilon\to x$ of $v_\varepsilon-\phi$, we have $-\Delta\phi(x_\varepsilon)\ge-\Delta v_\varepsilon(x_\varepsilon)\ge g_\varepsilon(x_\varepsilon)$. Letting $\varepsilon\downarrow0$ gives the desired inequality. Conversely, on any relatively compact ball choose a smooth $w_\varepsilon$ with $-\Delta w_\varepsilon=g_\varepsilon\le g$ and $g_\varepsilon\to g$ uniformly. Every $C^2$ function touching $v-w_\varepsilon$ from below has nonpositive Laplacian at the point of contact. Hence $v-w_\varepsilon$ satisfies the comparison principle with harmonic functions on smaller balls. Indeed, if comparison failed on $B_r(y)$, adding a small positive multiple of $|\cdot-y|^2-r^2$ to the harmonic function and shifting it down by a constant would yield a test function touching $v-w_\varepsilon$ from below with positive Laplacian. The mean value characterization of superharmonic functions gives $-\Delta v\ge g_\varepsilon$ in distributions. Letting $\varepsilon\downarrow0$ proves the converse.

Suppose that a $C^2$ function $\phi$ touches $b$ from below at an interior point $x$. Then $\phi$ also touches a minimizing branch from below at $x$, and their gradients agree since the branch is $C^1$. By the preceding equivalence and the equation for this branch,
\[
-\Delta\phi(x)\ge f(b(x))+\frac{\phi_{x_n}(x)}{T-x_n}.
\]
Here we use the monotonicity of $b$ in~$x_n$, which need not hold for the individual branches. Indeed,
\[
\phi(x-he_n)\le b(x-he_n)\le b(x)=\phi(x)
\]
for all sufficiently small $h>0$, so $\phi_{x_n}(x)\ge0$. Hence $-\Delta\phi(x)-T^{-1}\phi_{x_n}(x)\ge f(b(x))$.

To obtain the distributional inequality, write $b=e^{-x_n/(2T)}\widetilde b$. Multiplication by a smooth positive function preserves contact from below, and the identity
\[
e^{x_n/(2T)}(-\Delta b-T^{-1}b_{x_n}) =-\Delta\widetilde b+\frac{\widetilde b}{4T^2}
\]
shows that $-\Delta\widetilde b\ge e^{x_n/(2T)}f(b)-\widetilde b/(4T^2)$ in the viscosity sense. Since the right-hand side is continuous, this inequality also holds in distributions. Transforming back, we obtain $-\Delta b-T^{-1}b_{x_n}\ge f(b)$. Since $b_{x_n}\ge0$ a.e. and $T^{-1}\ge x_n/T^2$ in the cylinder, $b$ satisfies the second inequality in~\eqref{eq:drift-comparison}.

Let $\mathcal H$ and $H$ be as in Lemma~\ref{lem:inverse-comparison}, suppressing their dependence on $T$. Choose $\chi\in C_c^\infty(B_L^{n-1})$ with $0\le\chi\le1$, $\chi=1$ on $B_{L/2}^{n-1}$, and $|D\chi|\le C/L$. In the first estimate of~\eqref{eq:inverse-estimates}, take $\xi=\chi\eta$, where
\[
\eta(x')=\exp\bigl(-\sqrt{T^2+|x'|^2}/(8T)\bigr), \qquad |D\eta|\le\eta/(8T).
\]
Using $|D(\chi\eta)|^2\le2\eta^2|D\chi|^2+2\chi^2|D\eta|^2$ and $8T^2|D\eta|^2\le\eta^2/8$, we obtain
\[
\frac78\int_{B_L^{n-1}}\chi^2\eta^2\mathcal H\,dx' \le8T^2\int_{B_L^{n-1}}\eta^2|D\chi|^2\mathcal H\,dx'.
\]
On the support of $D\chi$, we have $|x'|\ge L/2$ and hence $\eta^2\le e^{-L/(8T)}$. For $L\ge2T$, the weight $\xi^2$ is bounded below by a positive absolute constant on $B_T^{n-1}$. It follows that
\[
H(T)\le C \frac{T^2}{L^2}e^{-L/(8T)} H(L) \le C \frac{T^2}{L^2}e^{-L/(8T)} |B_L^{n-1}| T^3\|D_{x'} W\|_\infty^2 .
\]
With $L=T^{3/2}$, this gives $H(T)\to0$ as $T\to\infty$.

We now show that $H(T)\to\infty$. Since $s=x'\cdot e$ is bounded on $K$ and $T/L\to0$, the denominator in the expression for $P_L(s,x_n)-s$ is at most $CL$, uniformly for $x'\in K$ and $0\le x_n\le T/2$. Thus $P_L-s\ge cT^2/L\to\infty$ there. For large $T$, the interval $[s,P_L(s,x_n)]$ contains $s+\ell$, and hence $b(x',x_n)\le W(x'+\ell e)<\alpha$ on $K\times[0,T/2]$. At height $T$, we have $b(x',T)=W(x')\ge a(x',t_0)>\beta$ for $x'\in K$.

For a.e. $x'\in K$, let $E_{x'}=\{t\in(0,T):\alpha<b(x',t)<\beta\}$. The one-dimensional chain rule applied to $b(x',\cdot)$ truncated to $[\alpha,\beta]$, followed by the Cauchy--Schwarz inequality, yields
\[
\int_{E_{x'}}b_{x_n}(x',t)\,dt=\beta-\alpha,\qquad \int_{E_{x'}}b_{x_n}(x',t)^2\,dt\ge\frac{(\beta-\alpha)^2}{T}.
\]
For $t\in E_{x'}$, we have $t>T/2$ and $h_a(x',b(x',t))\le t_0$. For large~$T$, $K\subseteq B_T^{n-1}$ and $T/2>t_0$. Hence
\[
H(T)\ge |K|\frac{(T/2-t_0)^2(\beta-\alpha)^2}{T}\longrightarrow\infty,
\]
contrary to $H(T)\to0$.

This proves the claimed comparison. Letting $x_n\to\infty$ yields $W(x')\le W(z)$ for all $x',z\in\mathbb R^{n-1}$. Interchanging $x'$ and $z$ shows that $W$ is constant. Since $\sup W=\sup a$, we conclude that
\begin{equation}\label{eq:vertical-limit}
a(x',x_n)\le W(z)\quad\text{for all }x',z\in\mathbb R^{n-1},\ x_n>0,\qquad W\equiv\sup_{\mathbb R^n_+}a.
\end{equation}
The equation for $W$ then gives $f(M)=0$.
\end{proof}

\subsection{Greatest solutions between ordered bounds}

The horizontal supersolution~$V$ in Theorem~\ref{thm:comparison}\textup{(i)} may be unbounded. We first work with bounded sub- and supersolutions and construct a solution that dominates every continuous distributional subsolution lying between them and vanishing on $x_n=0$. This allows us to compare the solution with its translates even when a translate falls below the lower bound.

\begin{proof}[Proof of Theorem~\ref{thm:comparison}\textup{(i)}]
Our argument is related to the construction of a monotone majorant by Berestycki, Caffarelli and Nirenberg~\cite[Proposition~1.1 and Section~6]{BerestyckiCaffarelliNirenberg1997CPAM}. Let $g\in C([0,\infty))$ and let $\ell$ and $S$ be bounded continuous functions on $\overline{\mathbb R^n_+}$ with $0\le\ell\le S$ and $\ell=0$ on $x_n=0$. Assume that $-\Delta\ell\le g(\ell)$ and $-\Delta S\ge g(S)$ in $\mathcal D'(\mathbb R^n_+)$.

For $R>0$, set $D_R=B_R\cap\mathbb R^n_+$. Given $w\in C(\overline D_R)$, define $\mathcal T_R(w)$ by solving
\[
-\Delta\mathcal T_R(w)=g(\max\{\ell,\min\{w,S\}\})\quad\text{in }D_R
\]
with boundary data $\ell$. The right-hand side depends continuously on $w$ and is bounded independently of $w$. For zero Dirichlet data, the solution operator maps bounded subsets of $L^\infty(D_R)$ into relatively compact subsets of $C(\overline D_R)$. Indeed, odd reflection of the right-hand side across $x_n=0$ reduces the estimates to those on $B_R$. Since $\ell=0$ on $x_n=0$, its odd extension from the upper hemisphere to $\partial B_R$ is continuous. Its harmonic extension to $B_R$ is odd and continuous up to the boundary. Thus $\mathcal T_R$ is continuous and compact, and its image lies in a fixed closed ball in $C(\overline D_R)$. By Schauder's fixed-point theorem, $\mathcal T_R$ has a fixed point~$w$.

On $\{w>S\}$, we have $-\Delta(w-S)=g(S)+\Delta S\le0$ in distributions. Since $w=\ell\le S$ on $\partial D_R$, we have $w-S\le0$ on the boundary of $\{w>S\}$. The maximum principle therefore gives $w\le S$. Similarly, $-\Delta(\ell-w)\le g(\ell)-g(\ell)=0$ on $\{\ell>w\}$ and $\ell-w\le0$ on its boundary. Hence $\ell\le w\le S$, and $w$ solves $-\Delta w=g(w)$ in $D_R$. As $R\to\infty$, the bounds $\ell\le w\le S$ and local estimates for Poisson's equation with bounded right-hand side, valid up to $x_n=0$, yield a subsequence converging locally uniformly on $\overline{\mathbb R^n_+}$. By continuity of $g$, the limit solves the equation in distributions, lies between $\ell$ and $S$, and has zero trace.

Let $\mathcal S$ denote the set of continuous distributional solutions of $-\Delta v=g(v)$ in $\mathbb R^n_+$ with $\ell\le v\le S$ and $v=0$ on $x_n=0$. The preceding construction shows that $\mathcal S$ is nonempty. The same estimates and the continuity of $g$ imply that $\mathcal S$ is compact in the topology of locally uniform convergence on $\overline{\mathbb R^n_+}$. Fix a strictly positive integrable weight $\rho$ on $\mathbb R^n_+$. Since $\ell\le v\le S$ for $v\in\mathcal S$, dominated convergence implies that $v\mapsto\int_{\mathbb R^n_+}\rho v$ is continuous on $\mathcal S$. Choose $w_*\in\mathcal S$ maximizing this integral.

If $v$ is a continuous distributional subsolution with $\ell\le v\le S$ and $v=0$ on $x_n=0$, then $\max\{w_*,v\}$ is also a subsolution. Indeed, a test function touching the maximum from above also touches $w_*$ or $v$ from above at the same point. Here we use the equivalence of the distributional and viscosity formulations established in the proof of Lemma~\ref{lem:constant-limit}, with the inequalities reversed. Replacing $\ell$ by $\max\{w_*,v\}$ in the preceding construction, we obtain $\widetilde w\in\mathcal S$ with $\widetilde w\ge\max\{w_*,v\}$. If $v>w_*$ at some point, then $v>w_*$ on an open set by continuity, so $\int\rho\widetilde w>\int\rho w_*$, contrary to the choice of $w_*$. Thus $w_*$ dominates every such subsolution. In particular, $w_*$ is the greatest element of $\mathcal S$.

To truncate~$V$ without changing the reaction on the ranges of~$u$ and of any admissible scalar solution, let $A=\max\{\sup u,\inf V\}$ and choose $K>A$. Take a nonnegative $\theta\in C([0,\infty))$ with $\theta=0$ on $[0,A]$ and $\theta(K)=1$, and set $g=f-[f(K)]_+\theta$. Then $g\le f$, $g(K)\le0$ and $g=f$ on $[0,A]$. Define $S=\min\{V,K\}$. Since $u\le V$ and $\sup u<K$, we have $u\le S$. Moreover, $g(u)=f(u)$, so $u$ remains a subsolution. Since $g\le f$ and $g(K)\le0$, both $V$ and the constant $K$ are supersolutions for $g$. A test function touching $S$ from below also touches one of them from below at the same point, so $S$ is a supersolution for $g$. Let $w$ be the greatest solution between $u$ and $S$, with the domination property proved above.

To prove that $w$ is nondecreasing in~$x_n$, fix $h>0$ and define
\[
q_h(x',x_n)=
\begin{cases}
w(x',x_n),&0\le x_n\le h,\\
\max\{w(x',x_n),w(x',x_n-h)\},&x_n>h.
\end{cases}
\]
Since $w\ge0$ and $w(x',0)=0$, $q_h$ is continuous across $x_n=h$. For $0<x_n<h$ it coincides with $w$, and for $x_n>h$ it is the maximum of two solutions. At $x_n=h$, any test function touching $q_h$ from above also touches $w$ from above, since $q_h\ge w$ with equality there. Thus $q_h$ is a continuous subsolution with zero trace. Since $S$ is independent of $x_n$, we have $u\le q_h\le S$, so $q_h\le w$ by the domination property. Hence $w(x',x_n)\ge w(x',x_n-h)$ whenever $x_n>h>0$, and $w$ is nondecreasing in~$x_n$.

By~\eqref{eq:vertical-limit} in the proof of Lemma~\ref{lem:constant-limit}, applied to $w$ with reaction~$g$, $\lim_{x_n\to\infty}w(x',x_n)=\sup w$ for every $x'$. Letting $x_n\to\infty$ in $w(x',x_n)\le\min\{V(x'),K\}$ and then taking the infimum over $x'$ yields $\sup w\le\inf V\le A$. Since $g=f$ on $[0,A]$, it follows that $-\Delta w=f(w)$.

We next compare $w$ with its horizontal translates, as in Le~\cite[proof of Lemma~11]{Le2026}. Le uses a constant upper bound at which the reaction vanishes. Here $\sup w\le\inf V\le S(x')$ for every $x'$, so all horizontal translates of $w$ lie below $S$. For each $\xi\in\mathbb R^{n-1}$, the function $\max\{w(x',x_n),w(x'+\xi,x_n)\}$ is therefore a subsolution for $g$ with zero trace and lies between $u$ and $S$. The domination property yields $w(x',x_n)\ge w(x'+\xi,x_n)$. Applying this inequality at $x'+\xi$ with $-\xi$ in place of $\xi$ gives the reverse inequality. Thus $w(x',x_n)=U(x_n)$.

We have $U(0)=0$ and $u(x',x_n)\le U(x_n)\le\inf V$. Since $-U''=f(U)$ in distributions and $f(U)$ is continuous up to $0$, integrating twice yields $U\in C^2([0,\infty))$. Moreover, $U'\ge0$ by the monotonicity of $w$. If $P$ is any solution of the stated scalar problem, then $0\le P\le\inf V$ and $g=f$ on its range. The function $x\mapsto P(x_n)$ solves the equation with reaction $g$, and $\max\{w,P(x_n)\}$ is a subsolution between $u$ and $S$ with zero trace. Thus $P\le U$ without any monotonicity assumption on $P$. This proves that $U$ is the greatest solution in the pointwise order. The bounds $u(x',x_n)\le U(x_n)\le\inf V$ imply $\sup_{\mathbb R^n_+}u\le\inf_{\mathbb R^{n-1}}V$.

The supersolution inequality for $V$ also implies $f(\inf V)\le0$, even if $V$ does not attain its infimum. For each $j\ge1$, choose $x'_j$ with $V(x'_j)<\inf V+1/j$. Since $V\ge0$, the function $x'\mapsto V(x')+|x'-x'_j|^2/j$ is coercive on $\mathbb R^{n-1}$ and attains its minimum at some $z_j$. At this point, $\inf V\le V(z_j)\le V(x'_j)<\inf V+1/j$, and the function
\[
V(z_j)+|z_j-x'_j|^2/j-|x'-x'_j|^2/j
\]
touches $V$ from below at $z_j$. Thus $f(V(z_j))\le2(n-1)/j$, so $f(\inf V)\le0$ by continuity.
\end{proof}

\section{Normal reflection and the classification}\label{sec:reflection}

For $n\ge2$, we use the method of moving planes to distinguish the increasing and periodic cases in Theorem~\ref{thm:classification}. When $f(0)<0$, we must rule out a finite stopping height at which the reflection difference remains strictly positive while a sequence of horizontal translates of~$u$ converges to a periodic profile. We begin with the case $n=1$, where we use reflection and uniqueness for the scalar Cauchy problem.

\subsection{The critical reflection height}

\begin{proof}[Proof of Theorem~\ref{thm:classification}]
\renewcommand{\qedsymbol}{}

If $u\equiv0$, then $f(0)=0$. We may therefore assume that $u\not\equiv0$.

Suppose first that $n=1$. Since $-u''=f(u)$ and $u$ is continuous at $0$, we have $u\in C^2([0,\infty))$. If $u'(\lambda)=0$ for some $\lambda>0$, then by reflection and uniqueness for the Cauchy problem, $u(2\lambda-t)=u(t)$ for $0\le t\le2\lambda$. In particular, $u(2\lambda)=u(0)=0$. Since $u\ge0$, we have $u'(2\lambda)=0$ and hence $u'(0)=-u'(2\lambda)=0$. Thus $u(\cdot+2\lambda)$ and $u$ have the same Cauchy data at $0$, so $u$ is $2\lambda$-periodic. If $u'$ never vanishes on $(0,\infty)$, then $u'>0$ there since $u(0)=0$ and $u\ge0$. At the end of the proof we verify that $f(0)<0<f(\max u)$ in the periodic case and $f(\sup u)=0$ in the bounded increasing case.

Assume now that $n\ge2$. If $f(0)\ge0$, we write $-\Delta u-cu=f(0)$, where $c=(f(u)-f(0))/u$ for $u>0$ and $c=0$ otherwise. Since $f$ is locally Lipschitz and $u$ is strip-bounded, $c$ is bounded on each fixed strip. It follows from $-\Delta u+c^-u=f(0)+c^+u\ge0$ and the strong maximum principle that $u>0$ in $\mathbb R^n_+$.

For $\lambda>0$, let $\Sigma_\lambda=\mathbb R^{n-1}\times(0,\lambda)$ and define
\[
w_\lambda(x',x_n)=u(x',2\lambda-x_n)-u(x',x_n).
\]
Then $-\Delta w_\lambda=c_\lambda w_\lambda$ in $\Sigma_\lambda$, where $c_\lambda$ is the corresponding difference quotient of $f$, taken to be zero when the two values of $u$ coincide. Moreover, $w_\lambda(x',0)=u(x',2\lambda)\ge0$ and $w_\lambda(x',\lambda)=0$.

In the moving plane argument we use the maximum principle in narrow strips, as in~\cite[Theorem~2.1]{BerestyckiCaffarelliNirenberg1997Pisa} and~\cite[Section~2]{Farina2020}. We give a direct proof using a barrier. After a vertical translation, we may assume that the strip is $\{0<x_n<h\}$. Let $z$ be a bounded solution of $-\Delta z=cz$ in this strip, with $c\le K$ and $z\ge0$ on the boundary. If $Kh^2<\pi^2$, choose $\epsilon>0$ such that $k=\pi/(h+2\epsilon)$ satisfies $k^2>K$. Then $\varphi(x_n)=\sin(k(x_n+\epsilon))$ has a positive minimum on $[0,h]$. For $q=z/\varphi$, we have
\[
\mathcal Lq:=-\Delta q-2\frac{\varphi'}{\varphi}q_{x_n}+(k^2-c)q=0.
\]
Suppose that $q(x^0)<0$ at some point $x^0$ and let $q_\tau=q+\tau\sqrt{1+|x'|^2}$. For all sufficiently small $\tau>0$, we have $q_\tau(x^0)\le q(x^0)/2<0$. Since $q$ is bounded, $q_\tau\to+\infty$ as $|x'|\to\infty$, uniformly in $x_n$. Thus $q_\tau$ attains a negative minimum in the interior, as $q_\tau\ge0$ on the boundary. Since $\Delta_{x'}\sqrt{1+|x'|^2}\le n-1$ and $k^2>K\ge c$, we have $\mathcal Lq_\tau\ge-\tau(n-1)$. On the other hand, at a minimum point we have $\mathcal Lq_\tau\le(k^2-K)q_\tau\le(k^2-K)q(x^0)/2$. Letting $\tau\downarrow0$ yields a contradiction. Thus $z\ge0$ in the strip.

Fix $A>0$ and let $K_A$ be a Lipschitz constant of $f$ on $[0,M_A]$, where $M_A=\sup_{\{0<x_n<A\}}u$. For $2\lambda<A$, we have $|c_\lambda|\le K_A$, so the preceding maximum principle yields $w_\lambda\ge0$ in $\Sigma_\lambda$ if $K_A\lambda^2<\pi^2$.

Define the critical reflection height by
\[
\lambda_*=\sup\{\lambda>0:w_\mu\ge0\text{ in }\Sigma_\mu\text{ for every }0<\mu\le\lambda\}.
\]
It follows that $\lambda_*>0$. If $\lambda_*<\infty$, then $w_{\lambda_*}\ge0$ in $\Sigma_{\lambda_*}$ by continuity.

Suppose first that $w_\lambda$ has an interior zero for some finite $\lambda$ with $0<\lambda\le\lambda_*$. Since $w_\lambda\ge0$, the strong maximum principle implies that $w_\lambda\equiv0$ in $\Sigma_\lambda$. In particular, $u(x',2\lambda)=u(x',0)=0$. By the nonnegativity of $u$, we also have $Du(x',2\lambda)=0$.

For each $\xi\in\mathbb R^{n-1}$, let $d_\xi(x',x_n)=u(x'+\xi,x_n)-u(x',x_n)$. Then $-\Delta d_\xi=c_\xi d_\xi$ in $\mathbb R^n_+$ with $c_\xi\in L^\infty_{\rm loc}(\mathbb R^n_+)$. Extend $d_\xi$ from $\{0<x_n<2\lambda\}$ by zero across $x_n=2\lambda$. Since both $d_\xi$ and $Dd_\xi$ vanish on this plane, the extension belongs to $W^{2,2}_{\rm loc}(\mathbb R^n_+)$ and satisfies the same equation in distributions. By Aronszajn's unique continuation theorem~\cite[pp.~235--236]{Aronszajn1957}, the extension vanishes in a neighborhood of the plane. Applying unique continuation to $d_\xi$ itself, we deduce that $d_\xi\equiv0$ in $\mathbb R^n_+$. This argument, used by Farina and Sciunzi~\cite[proof of Theorem~6.2]{FarinaSciunzi2016}, also applies in any strip containing the plane $x_n=2\lambda$. Thus $u$ depends only on $x_n$ and, by reflection, has the same Cauchy data at $0$ and $2\lambda$. As in the case $n=1$, uniqueness for the Cauchy problem implies that $u$ is $2\lambda$-periodic. If $f(0)\ge0$, this is impossible since $u>0$ in $\mathbb R^n_+$.

We may therefore assume that $w_\lambda>0$ in $\Sigma_\lambda$ for every finite $\lambda$ with $0<\lambda\le\lambda_*$. By Hopf's lemma, $-2u_{x_n}(x',\lambda)=\partial_{x_n}w_\lambda(x',\lambda)<0$. Thus, if $\lambda_*=\infty$, we have $u>0$ and $u_{x_n}>0$ in $\mathbb R^n_+$.

Suppose now that $\lambda_*<\infty$. By the definition of $\lambda_*$, there exists a sequence $\lambda_j\downarrow\lambda_*$ with $\lambda_j>\lambda_*$ such that $w_{\lambda_j}<0$ at some point of $\Sigma_{\lambda_j}$. We claim that these points can be chosen uniformly away from $\partial\Sigma_{\lambda_j}$. Indeed, let $A_*=2\lambda_*+2$ and $K=K_{A_*}$. For all large $j$, we have $2\lambda_j<A_*$ and hence $|c_{\lambda_j}|\le K$. Choose $0<\delta<\lambda_*/2$ such that $K(2\delta)^2<\pi^2$ and take $j$ large enough that $\lambda_j-\lambda_*<\delta$. If $w_{\lambda_j}\ge0$ for $\delta\le x_n\le\lambda_*-\delta$, then $w_{\lambda_j}$ would be nonnegative on the boundary of each of the two remaining strips. Since their widths are $\delta$ and $\delta+\lambda_j-\lambda_*<2\delta$, the maximum principle in narrow strips would imply that $w_{\lambda_j}\ge0$ throughout $\Sigma_{\lambda_j}$, a contradiction. Thus, by continuity, we can choose $(x'_j,t_j)$ with $\delta<t_j<\lambda_*-\delta$ and $w_{\lambda_j}(x'_j,t_j)<0$. For related half-space classification arguments, see Cort\'azar, Elgueta and Garc\'ia-Meli\'an~\cite{CortazarElguetaGarciaMelian2016}.

Passing to a subsequence, we may assume that $t_j\to t_0\in[\delta,\lambda_*-\delta]$. The translates $u_j(x',x_n)=u(x'_j+x',x_n)$ are uniformly bounded on $\mathcal S_{A_*}=\mathbb R^{n-1}\times(0,A_*)$. The local $W^{2,p}$ estimates with $p>n$ and the local Lipschitz continuity of~$f$ allow us to apply Schauder estimates up to $x_n=0$. Thus, after passing to a further subsequence, $u_j\to u_\infty$ in $C^2$ on compact subsets of $\mathbb R^{n-1}\times[0,A_*)$, where $u_\infty$ is a nonnegative solution.

Since $w_{\lambda_*}\ge0$ in $\Sigma_{\lambda_*}$, the reflection difference $w_\infty$ of $u_\infty$ at height $\lambda_*$ is also nonnegative. On the other hand, passing to the limit in $u_j(0,2\lambda_j-t_j)-u_j(0,t_j)<0$, we obtain $w_\infty(0,t_0)\le0$. Hence $w_\infty(0,t_0)=0$. Since $w_\infty$ satisfies a linear equation with bounded potential, the strong maximum principle implies that $w_\infty\equiv0$ in $\Sigma_{\lambda_*}$. In particular, $u_\infty(x',2\lambda_*)=0$.

If $f(0)\ge0$, the strong maximum principle implies that $u_\infty\equiv0$, since $u_\infty$ has an interior zero. Hence $f(0)=0$. Following Farina~\cite[Proposition~3.3, equations~(3.8)--(3.14)]{Farina2020}, we normalize $u_j$ by setting $t_c=\lambda_*/2$ and $v_j=u_j/u_j(0,t_c)$. Since $u_j>0$, we have $v_j>0$, $v_j(0,t_c)=1$ and $-\Delta v_j=(f(u_j)/u_j)v_j$. As $f(0)=0$, the coefficients $f(u_j)/u_j$ are uniformly bounded on $\mathcal S_{A_*}$. By Harnack's inequality along chains of balls, the functions $v_j$ are uniformly bounded above and away from zero on compact subsets of the open strip. For $0<t<t_c$, the reflection inequality at height $(t+t_c)/2$ gives $v_j(x',t)\le v_j(x',t_c)$, so the upper bounds extend to $x_n=0$. By local estimates for Poisson's equation, a subsequence converges in $C^1_{\rm loc}$ up to $x_n=0$ to a function $v$ with $v(x',0)=0$ and $v(0,t_c)=1$. The interior lower bounds imply that $v>0$ in $\mathcal S_{A_*}$.

On the fixed strip $\Sigma_{\lambda_*}$, define $r_j(x',t)=v_j(x',2\lambda_*-t)-v_j(x',t)$. Then $r_j\ge0$ and $r_j$ satisfies the same linear equation as the corresponding reflection difference of $u_j$. Passing to a weak-* limit of the uniformly bounded coefficients and using the locally uniform convergence of $r_j$, we deduce that $r(x',t)=v(x',2\lambda_*-t)-v(x',t)$ satisfies a linear equation with bounded potential. On the other hand, letting $j\to\infty$ in $v_j(0,2\lambda_j-t_j)-v_j(0,t_j)<0$, we obtain $r(0,t_0)\le0$. Since $r\ge0$, we have $r(0,t_0)=0$. By the strong maximum principle, $r\equiv0$, so $v(x',2\lambda_*)=v(x',0)=0$. This contradicts $v>0$ in $\mathcal S_{A_*}$. Thus $\lambda_*=\infty$ if $f(0)\ge0$.

It remains to consider the case where $f(0)<0$, $\lambda_*<\infty$ and $w_{\lambda_*}>0$ in $\Sigma_{\lambda_*}$. Let $P=2\lambda_*$, $l=P/2$ and $\kappa=-f(0)>0$. Since $u_\infty\ge0$ and $u_\infty(x',P)=0$, we have $Du_\infty(x',P)=0$. By the same unique continuation argument as for $d_\xi$, $u_\infty$ is invariant under horizontal translations in $\mathcal S_{A_*}$. Thus $u_\infty(x',x_n)=Q(x_n)$. By reflection, $Q(P-t)=Q(t)$ for $0\le t\le P$, and hence
\[
Q(0)=Q(P)=Q'(0)=Q'(P)=0,\qquad Q''(0)=Q''(P)=\kappa>0.
\]
Thus the $P$-periodic extension of $Q$ from $[0,P]$ is a nonconstant nonnegative $C^2$ solution of $-Q''=f(Q)$. By uniqueness for the Cauchy problem, it agrees with $u_\infty$ in $\mathcal S_{A_*}$. The reflection inequalities for $0<\lambda<l$ imply that $Q'\ge0$ on $(0,l)$. If $Q'$ vanished at some $t\in(0,l)$, then $Q'$ would have a local minimum there, so $Q''(t)=0$ and $f(Q(t))=0$. Uniqueness at the equilibrium $(Q(t),0)$ would then force $Q$ to be constant, a contradiction. Thus $Q'>0$ on $(0,l)$. By reflection, $Q'(l)=0$ and $Q'(P-t)=-Q'(t)$. The estimates below require only a bound for $u$ on the fixed strip $\mathcal S_{A_*}$, where $A_*>P$.

\end{proof}

\subsection{Estimates at a finite stopping plane}

\begin{proof}[Proof continued]
\renewcommand{\qedsymbol}{}

We show that if $\lambda_*<\infty$ and $w_{\lambda_*}>0$ in $\Sigma_{\lambda_*}$, then for every $A>0$ the equation linearized about~$Q$ admits a nonzero solution satisfying the growth estimate in~\eqref{eq:slow-limit}. We first project the reflection difference onto $Q'$ on $(0,l)$. Write $w=w_{\lambda_*}$, $e=u-Q$, $B(x')=u(x',P)$ and $\phi=Q'$. By the symmetry of $Q$ and the antisymmetry of $\phi$ about $l$, together with the positivity of $\phi$ and $w$ for $0<t<l$, we have
\[
H(x')=\int_0^l\phi(t)w(x',t)\,dt =-\int_0^P\phi(t)e(x',t)\,dt>0.
\]
Let $K$ be a Lipschitz constant of $f$ on $[0,1+\max\{\sup_{\mathcal S_{A_*}}u,\max Q\}]$. Define $q(t)=f'(Q(t))$ if $f$ is differentiable at $Q(t)$ and $q(t)=0$ otherwise. Since $Q'$ does not vanish on either $(0,l)$ or $(l,P)$, the inverse of each monotone branch of $Q$ is locally Lipschitz in the interior of its range. Hence $f$ is differentiable at $Q(t)$ for a.e. $t\in(0,P)$. By the chain rule, $\phi=Q'\in W^{2,\infty}(0,P)$ and $-\phi''=q\phi$ a.e. Moreover, $|q|\le K$ and $q(P-t)=q(t)$.

Both zeros of $\phi$ on $[0,l]$ are simple. Indeed, $\phi'(0)=\kappa>0$. If $\phi'(l)=0$, then $Q'(l)=f(Q(l))=0$, so uniqueness for the Cauchy problem would imply that $Q$ is constant. Since $\phi>0$ on $(0,l)$, we have
\[
\phi'(l)<0,\qquad c_1\min(t,l-t)\le\phi(t)\le c_2\min(t,l-t) \quad(0\le t\le l).
\]

Let $c$ denote the difference quotient in $-\Delta w=cw$. Multiplying this equation by $\phi$ and integrating by parts in $t$, we obtain
\begin{equation}\label{eq:reflection-projection}
-\Delta_{x'}H=\kappa B+E,\qquad E=\int_0^l(c-q)\phi w\,dt,\qquad |E|\le2KH.
\end{equation}
Indeed, since $w(\cdot,0)=B$ and $w(\cdot,l)=0$, the boundary term is $[\phi w_t-\phi'w]_0^l=\kappa B$.

Choose an even nonnegative smooth kernel $\eta$ of unit mass, supported in $B_1^{n-1}$ and positive on $B_{1/2}^{n-1}$, and let $h=\eta*H$. Both $H$ and $h$ are bounded, and $h$ is smooth and positive. Since the translates $u_j$ converge locally uniformly to $Q$, we have $h(x'_j)\to0$ and hence $\inf h=0$.

Conversely, suppose that $h(z_j)\to0$. By the local estimates used above, a subsequence of $u(z_j+\cdot,\cdot)$ converges in $C^1$ on compact subsets of $\mathbb R^{n-1}\times[0,A_*)$ to a solution $u_\infty$. The reflection difference of $u_\infty$ is nonnegative, and its projection onto $\phi$ has zero integral against $\eta$. Since $\eta>0$ on $B_{1/2}^{n-1}$ and $\phi>0$ on $(0,l)$, the reflection difference vanishes at an interior point and hence vanishes identically by the strong maximum principle. Thus $u_\infty$ and its gradient vanish on $t=P$. Applying unique continuation to the differences between $u_\infty$ and its horizontal translates, we see that $u_\infty$ depends only on $t$. By uniqueness for the Cauchy problem at $t=P$, $u_\infty=Q$. Since every subsequential limit is $Q$, it follows that
\[
u(z_j+\cdot,\cdot)\longrightarrow Q \quad\text{in }C^1\text{ on compact subsets of } \mathbb R^{n-1}\times[0,P].
\]

For $m>0$, the positive resolvent kernel $G_m$ of $-\Delta_{x'}+m$ has the heat kernel representation
\[
G_m(x')=\int_0^\infty(4\pi\tau)^{-(n-1)/2} \exp\bigl(-|x'|^2/(4\tau)-m\tau\bigr)\,d\tau.
\]
Restricting the integral for $G_1$ to $[\max(1,|x'|),\max(1,|x'|)+1]$ and estimating the integrand from below, we obtain $G_1(x')\ge c_0e^{-a_0|x'|}$ for some constants $c_0,a_0>0$ depending only on $n$. By scaling, $G_m(x')=m^{(n-3)/2}G_1(\sqrt m\,x')$, so $G_m(x')\ge c_0m^{(n-3)/2}e^{-a_0\sqrt m\,|x'|}$.

It follows from~\eqref{eq:reflection-projection} that $(-\Delta_{x'}+2K+1)H\ge H$. By comparison for bounded functions, $H\ge G_{2K+1}*H$. Let $a=a_0\sqrt{2K+1}$. For $R>0$, $\xi\in B_1^{n-1}(x')$ and $y'\in B_R^{n-1}(x'+z)$, we have $|\xi-y'|\le1+R+|z|$, so $G_{2K+1}(\xi-y')\ge c_R e^{-a|z|}$. Restricting the convolution in $H(\xi)\ge(G_{2K+1}*H)(\xi)$ to $B_R^{n-1}(x'+z)$ and averaging against $\eta(x'-\xi)$, we obtain
\[
\int_{B_R^{n-1}(x'+z)}H(y')\,dy'\le C_R e^{a|z|}h(x').
\]
Since $\eta$ is bounded and supported in $B_1^{n-1}$, taking $R=1$ yields $h(x'+z)\le Ce^{a|z|}h(x')$.

We next show that
\begin{equation}\label{eq:direct-reflection-error}
(\eta*|E|)(z)=o(h(z))\qquad\text{as }h(z)\to0.
\end{equation}
Fix $r>0$ and choose a nonnegative smooth cutoff $\xi$ supported in $B_{r+1}(z)$ and equal to one on $B_r(z)$, with derivative bounds independent of $z$. Testing~\eqref{eq:reflection-projection} with $\xi$ and using $|E|\le2KH$ and $\int_{B_{r+1}(z)}H\le C_rh(z)$, we obtain
\[
\kappa\int_{B_r(z)}B \le\int(|\Delta\xi|+2K\xi)H\le C_rh(z).
\]
To estimate $w$ up to $t=0$ and $t=l$, choose $\chi\in C_c^\infty(B_{r+1})$ with $0\le\chi\le1$ and $\chi=1$ on $B_r$. Let $W_z(t)=\int\chi(y-z)w(y,t)\,dy$. It follows from $-\Delta w=cw$ and the integral estimates for $B$ and $H$ that
\[
W_z(0)\le C_rh(z),\quad W_z(l)=0,\quad -W_z''=\int(c\chi+\Delta\chi)w,\quad \int_0^l\phi|W_z''|\le C_rh(z).
\]
The Dirichlet Green function for $-d^2/dt^2$ on $(0,l)$ satisfies
\[
G(t,s)=\frac{\min(t,s)(l-\max(t,s))}{l} \le\min(s,l-s)\le C\phi(s).
\]
In Green's representation formula for $W_z$, the boundary term is $(1-t/l)W_z(0)$. Thus, by the preceding estimates,
\[
\sup_{0\le t\le l}\int_{B_r(z)}w(y,t)\,dy\le C_rh(z).
\]
The constants in these estimates are independent of $z$.

Fix $0<\rho<l/2$ and let $I_\rho=[\rho,l-\rho]$. We claim that
\[
\sup_{B_1(z)\times I_\rho}w\le C_\rho h(z).
\]
Indeed, since $-\Delta w=cw$ and $c\le K$, the function $w(y,t)\cosh(\sqrt K s)$ is subharmonic in $(y,t,s)$. For $(y,t)\in B_1(z)\times I_\rho$, we apply the mean value inequality on the ball centered at $(y,t,0)$ with radius $\min(1/2,\rho/2)$. Each such ball projects into $B_2(z)\times(\rho/2,l-\rho/2)$. By the integral estimate for $w$ with $r=2$, the integral of $w(y,t)\cosh(\sqrt K s)$ over this ball is bounded by $C_\rho h(z)$.

Let $(z_j)$ be any sequence such that $h(z_j)\to0$. Write $u_j(y,t)=u(z_j+y,t)$ and $c_j(y,t)=c(z_j+y,t)$. For $0\le\theta\le1$, define
\[
U_{j,\theta}(y,t)=(1-\theta)u_j(y,t)+\theta u_j(y,P-t).
\]
By the $C^1$ convergence of $u_j$ to $Q$ and the identity $Q'(P-t)=-Q'(t)$, we have
\[
\partial_tU_{j,\theta} =(1-\theta)(u_j)_t(y,t)-\theta(u_j)_t(y,P-t) \longrightarrow\phi(t)
\]
uniformly on $\overline{B_1}\times I_\rho\times[0,1]$. Let $m_\rho=\min_{I_\rho}\phi>0$. Then $\partial_tU_{j,\theta}\ge m_\rho/2$ for all sufficiently large $j$.

Choose a compact interval $J\Subset(0,\infty)$ whose interior contains $Q(I_\rho)$ and, for all large $j$, the values of $U_{j,\theta}$ on $\overline{B_1}\times I_\rho$ for every $\theta\in[0,1]$. Let $p$ be the bounded Borel function on $J$ equal to $f'$ wherever it exists and zero elsewhere. Since $f$ is absolutely continuous on $J$ and $w>0$,
\[
c_j(y,t)=\int_0^1p(U_{j,\theta}(y,t))\,d\theta.
\]
For any $g\in C(J)$, we add and subtract $g(U_{j,\theta})$ and $g(Q)$ in the difference $p(U_{j,\theta})-p(Q)$. In the terms involving $p-g$, we make the changes of variables $s=U_{j,\theta}(y,t)$ and $s=Q(t)$. Since the derivatives of the inverse functions are bounded by $2/m_\rho$ and $1/m_\rho$, respectively, we obtain
\[
\sup_{y\in B_1,\,\theta\in[0,1]} \int_{I_\rho}|p(U_{j,\theta})-p(Q)|\,dt \le\frac{3}{m_\rho}\|p-g\|_{L^1(J)} +|I_\rho|\omega_g(\epsilon_j),
\]
where $\epsilon_j=\sup_{B_1\times I_\rho\times[0,1]}|U_{j,\theta}-Q|\to0$ and $\omega_g$ is a modulus of continuity of $g$. Since both inverse functions are Lipschitz, the preimages of null sets in $J$ have measure zero in $I_\rho$. Letting $j\to\infty$ and using the density of $C(J)$ in $L^1(J)$, we see that the left-hand side tends to zero. Since $p$ is Borel measurable, we may integrate in $\theta$. Recalling that $q=p\circ Q$ a.e., we obtain
\[
\sup_{y\in B_1}\int_{I_\rho}|c_j(y,t)-q(t)|\,dt\longrightarrow0.
\]
Since $|E|\le\int_0^l|c-q|\phi w\,dt$ and $\eta$ is bounded and supported in $B_1^{n-1}$, the preceding convergence and the pointwise estimate for $w$ on $I_\rho$ show that the contribution of $I_\rho$ to $(\eta*|E|)(z_j)$ is $o_\rho(h(z_j))$. On the two remaining intervals, we use $|c-q|\le2K$, $\phi(t)\le C\min(t,l-t)$ and the integral estimate for $w$ on $0\le t\le l$. Their contribution is bounded by
\[
C h(z_j)\int_{(0,\rho)\cup(l-\rho,l)}\min(t,l-t)\,dt \le C\rho^2h(z_j),
\]
where $C$ is independent of $\rho$ and $j$. Dividing by $h(z_j)$ and taking the upper limit as $j\to\infty$, we obtain $\limsup_{j\to\infty}(\eta*|E|)(z_j)/h(z_j)\le C\rho^2$. Since $(z_j)$ was arbitrary, letting $\rho\downarrow0$ proves~\eqref{eq:direct-reflection-error}.

The function $e=u-Q$ satisfies $-\Delta e=c_e e$, where $c_e=[f(Q+e)-f(Q)]/e$ if $e\ne0$ and $c_e=q(t)$ otherwise. If $h(z_j)\to0$, then $e(z_j+\cdot,\cdot)\to0$ locally uniformly. Since one endpoint of the difference quotient is fixed at $Q(t)$, we have $c_e(z_j+y,t)\to q(t)$ for every $y$ whenever $f$ is differentiable at $Q(t)$. This holds for a.e. $t\in(0,P)$, and $|c_e|\le K$.

Since $\phi$ is a sign-changing Dirichlet eigenfunction with eigenvalue zero, the first Dirichlet eigenvalue $\mu_*$ of $-\partial_{x_nx_n}-q$ on $(0,P)$ is negative. We use the negativity of $\mu_*$ to estimate the positive part of $e$ in terms of its negative part. For a related classification result, see Cort\'azar, Elgueta and Garc\'ia-Meli\'an~\cite{CortazarElguetaGarciaMelian2016}.

For $0<\varepsilon<1$, define the bounded measurable potential
\[
q_\varepsilon(x_n)=\min\left\{q(x_n), \inf_{\substack{0<|a|<\varepsilon\\Q(x_n)+a\ge0}} \frac{f(Q(x_n)+a)-f(Q(x_n))}{a}\right\}.
\]
Since the difference quotient is continuous for $a\ne0$, we may restrict the infimum to admissible rational values of $a$. Hence $q_\varepsilon$ is measurable. We have $|q_\varepsilon|\le K$ and $q_\varepsilon\to q$ a.e. as $\varepsilon\downarrow0$, since $f$ is differentiable at $Q(x_n)$ for a.e. $x_n$. Let $\mu_\varepsilon$ be the first Dirichlet eigenvalue of $-\partial_{x_nx_n}-q_\varepsilon$ on $(0,P)$ and $\zeta_*$ an $L^2$-normalized eigenfunction corresponding to $\mu_*$. Using $\zeta_*$ in the Rayleigh quotient and applying dominated convergence, we obtain
\[
\mu_\varepsilon\le\mu_*+\int_0^P(q-q_\varepsilon)\zeta_*^2\,dx_n=\mu_*+o(1).
\]
Fix $\varepsilon>0$ so small that $\mu_\varepsilon<0$. Choose $L>4$ such that the first Dirichlet eigenvalue $\lambda_L$ of $-\Delta_{x'}$ on $B_L^{n-1}$ satisfies $\lambda_L<-\mu_\varepsilon$. Let $\zeta$ and $\psi_L$ be positive eigenfunctions corresponding to $\mu_\varepsilon$ and $\lambda_L$, respectively. Then $\psi(x',x_n)=\psi_L(x')\zeta(x_n)$ vanishes on the boundary of $\Omega=B_L^{n-1}\times(0,P)$ and satisfies $-\Delta\psi-q_\varepsilon\psi=\lambda\psi$ in $\Omega$, where $\lambda=\lambda_L+\mu_\varepsilon<0$.

Write $e_z(x',x_n)=e(z+x',x_n)$, let $R=L+3$ and define $N(z)=\|e_z^-\|_{L^2(B_R^{n-1}\times(0,P))}$, where $e_z^-=(-e_z)_+$. Then $N$ is bounded and continuous. The convergence of the translates of $u$ to $Q$ implies that $\|e_z\|_{L^\infty(\Omega)}<\varepsilon$ for $h(z)$ sufficiently small. Hence, by the definition of $q_\varepsilon$, $c_z(x',x_n):=c_e(z+x',x_n)\ge q_\varepsilon(x_n)$ in $\Omega$, even where $e_z=0$. Let $m_z=c_z-q_\varepsilon-\lambda\ge-\lambda>0$. By Green's identity, $\int_\Omega m_ze_z\psi=\int_{\partial\Omega}e_z\partial_\nu\psi$. Since $\psi>0$ in $\Omega$ and $\psi=0$ on $\partial\Omega$, we have $\partial_\nu\psi\le0$ on each smooth part of the boundary. Separating the positive and negative parts of $e_z$ yields
\[
\int_\Omega m_z e_z^+\psi+\int_{\partial\Omega} e_z^+|\partial_\nu\psi| =\int_\Omega m_z e_z^-\psi+\int_{\partial\Omega}e_z^-|\partial_\nu\psi|.
\]
Green's identity is justified by integrating by parts separately in $x'$ and $x_n$, since the intersections of the smooth boundary pieces have surface measure zero.

Since $e_z(x',0)=0$ and $e_z(x',P)=B(z+x')\ge0$, the negative part $e_z^-$ vanishes on $B_R^{n-1}\times\{0,P\}$. The positive-part inequality applied to $-e_z$ yields $-\Delta e_z^-\le K e_z^-$ in distributions. Choose $\chi_0\in C_c^\infty(B_R^{n-1})$ equal to one on $B_{R-1}^{n-1}$. Since $\chi_0^2e_z^-$ has zero trace on the boundary of $B_R^{n-1}\times(0,P)$, we may use it as a test function to obtain
\[
\int\chi_0^2|De_z^-|^2\le2K\int\chi_0^2(e_z^-)^2+4\int|D\chi_0|^2(e_z^-)^2.
\]
Hence $\|e_z^-\|_{H^1(B_{R-1}^{n-1}\times(0,P))}\le CN(z)$. Since $R-1>L$, the trace inequality on $\Omega$ and the bounds on $m_z$, $\psi$ and $\partial_\nu\psi$ imply that both terms involving $e_z^-$ in Green's identity are bounded by $CN(z)$.

The positivity of $\zeta$ and uniqueness for the Cauchy problem imply $\zeta'(0)>0>\zeta'(P)$. Since $\psi_L$ has a positive minimum on $\overline{B_3^{n-1}}$, we have $\psi\ge c\min(x_n,P-x_n)$ on $B_3^{n-1}\times(0,P)$ and $-\partial_\nu\psi\ge c$ on $B_3^{n-1}\times\{P\}$. Using $m_z\ge-\lambda>0$, $e_z(x',P)=B(z+x')$ and the bound for $e_z^-$ in Green's identity, we obtain
\[
\int_{B_3^{n-1}\times(0,P)}\min(x_n,P-x_n)|e_z| +\int_{B_3^{n-1}}B(z+x')\,dx'\le C N(z).
\]
Since $H(x')=-\int_0^P\phi(t)e(x',t)\,dt$, $|\phi(t)|\le C\min(t,P-t)$ and $\eta$ is supported in $B_1^{n-1}$, it follows that $h(z)\le CN(z)$.

To obtain an unweighted estimate, let $\tau(x_n)=x_n(P-x_n)/2$ and choose $\chi\in C_c^\infty(B_3^{n-1})$ with $0\le\chi\le1$ and $\chi=1$ on $B_2^{n-1}$. By density, we may test $-\Delta e_z^+\le K e_z^+$ with $\chi\tau\in H_0^1(B_3^{n-1}\times(0,P))$. In the integration by parts, the boundary terms at $x_n=0$ and on the lateral boundary vanish since $e_z^+(x',0)=0$ and $\chi$ has compact support. At $x_n=P$, we have $e_z^+=B(z+x')$ and $\tau'(P)=-P/2$, so the boundary term on the left is $-(P/2)\int\chi B(z+x')\,dx'$. Using $-\tau''=1$, we deduce that $\int\chi e_z^+\le\int e_z^+\tau(K\chi+\Delta_{x'}\chi)+(P/2)\int\chi B(z+x')\,dx'$. Since $\tau\le C\min(x_n,P-x_n)$, the preceding weighted estimate bounds the right-hand side by $CN(z)$. Combining this with the estimate for $e_z^-$, we obtain
\begin{equation}\label{eq:negative-controls}
\int_{B_2^{n-1}\times(0,P)}|e_z|\le C N(z)\qquad\text{when }h(z)\text{ is small}.
\end{equation}

By~\eqref{eq:direct-reflection-error}, for every $\delta>0$ there exists $\sigma>0$ such that $\eta*|E|\le\delta h$ on $\{h\le\sigma\}$. Convolving the equation for $H$ with $\eta$ and using $B\ge0$, we obtain
\[
(-\Delta_{x'}+\delta)h =\kappa\eta*B+\eta*E+\delta h\ge0 \quad\text{on }\{h\le\sigma\}.
\]
Let $S_\sigma=\min(h,\sigma/2)$. We claim that $(-\Delta_{x'}+\delta)S_\sigma\ge0$ in $\mathcal D'(\mathbb R^{n-1})$. To justify the truncation, we approximate $s\mapsto\min(s,\sigma/2)$ by smooth nondecreasing concave functions $\beta_\epsilon$ on $[0,\infty)$ with $\beta_\epsilon(0)=0$, $0\le\beta_\epsilon'\le1$, $\beta_\epsilon'=1$ below $\sigma/2-\epsilon$ and $\beta_\epsilon'=0$ above $\sigma/2+\epsilon$. For $0<\epsilon<\sigma/4$, $\beta_\epsilon'(h)$ vanishes wherever $h\ge\sigma$. Hence
\[
(-\Delta_{x'}+\delta)\beta_\epsilon(h) =\beta_\epsilon'(h)(-\Delta_{x'}+\delta)h -\beta_\epsilon''(h)|D_{x'}h|^2 +\delta[\beta_\epsilon(h)-h\beta_\epsilon'(h)]\ge0.
\]
Here $\beta_\epsilon(h)-h\beta_\epsilon'(h)\ge0$ by concavity and $\beta_\epsilon(0)=0$. Since $\beta_\epsilon(h)\to S_\sigma$ uniformly, the claim follows. As $S_\sigma$ is bounded and $(-\Delta_{x'}+2\delta)S_\sigma\ge\delta S_\sigma$, comparison with the resolvent yields
\[
S_\sigma\ge\delta G_{2\delta}*S_\sigma.
\]
To justify this comparison, note that $(-\Delta_{x'}+2\delta)(S_\sigma-\delta G_{2\delta}*S_\sigma)\ge0$ in distributions. We first mollify this inequality. For $m>0$, adding $\tau((n-1)/m+\sqrt{1+|x'|^2})$ to a smooth bounded supersolution of $(-\Delta_{x'}+m)v=0$ preserves the supersolution inequality for every $\tau>0$. The resulting function tends to $+\infty$ as $|x'|\to\infty$ and cannot attain a negative minimum. We take $m=2\delta$, let $\tau\downarrow0$ and then remove the mollification to obtain the desired comparison.

Fix $A>0$ and choose a sequence $(x'_j)$ such that $h_j:=h(x'_j)\to0$. Discarding finitely many terms, we may assume that $N(x'_j)\ge ch_j>0$. Since the continuous function $N(x')e^{-A|x'-x'_j|}$ tends to zero as $|x'|\to\infty$, it attains a positive maximum at some $z_j$. Let $\varepsilon_j=N(z_j)$ and $r_j=|z_j-x'_j|$. By the choice of $z_j$, the triangle inequality and the boundedness of $N$, we have
\[
N(z_j+x')\le\varepsilon_j e^{A|x'|},\qquad \varepsilon_je^{-Ar_j}\ge ch_j,\qquad r_j\le A^{-1}(\log(1/h_j)+C).
\]
We claim that $h(z_j)\to0$. Choose $\delta>0$ such that $\gamma=a_0\sqrt{2\delta}<A$ and fix the corresponding $S_\sigma$. If $h(z_j)\ge b>0$ along a subsequence, the uniform bound on $Dh$ implies that $h\ge b/2$ on $B_r(z_j)$ for some $r>0$ independent of $j$. Hence $S_\sigma\ge\min(b/2,\sigma/2)>0$ there. Restricting the convolution at $x'_j$ to $B_r(z_j)$ and using the lower bound for $G_{2\delta}$, we obtain
\[
h_j\ge S_\sigma(x'_j)\ge c_{b,\delta}e^{-\gamma r_j} \ge c_{b,\delta,A}h_j^{\gamma/A},
\]
which contradicts $h_j\to0$ since $\gamma/A<1$. Thus $h(z_j)\to0$, so $e_{z_j}\to0$ uniformly on $B_R^{n-1}\times[0,P]$ and hence $\varepsilon_j\to0$. Here $\delta$ is fixed, and the constants need not be uniform as $\delta\downarrow0$.

Let $v_j=e(z_j+\cdot,\cdot)/\varepsilon_j$. Since $h(z_j+x')\le Ce^{a|x'|}h(z_j)$, we have $h(z_j+x')\to0$ locally uniformly in $x'$. Applying the $H^1$ estimate for $e_z^-$ at $z=z_j+x'$ and using $N(z_j+x')/\varepsilon_j\le e^{A|x'|}$, we obtain a uniform $H^1$ bound for $v_j^-$ on $B_{R-1}^{n-1}(x')\times(0,P)$ for $x'$ in bounded sets. A finite covering argument yields the same bound on $B_R^{n-1}\times(0,P)$. By the Rellich--Kondrachov theorem, a subsequence of $v_j^-$ converges strongly in $L^2$ on this cylinder.

By~\eqref{eq:negative-controls} and a finite covering by translates of $B_2^{n-1}$, we obtain uniform $L^1$ bounds for $v_j$ on bounded cylinders of height $P$. Since $-\Delta|v_j|\le K|v_j|$, the local subsolution estimate gives uniform $L^\infty$ bounds on compact subsets of the open strip. As $v_j$ vanishes on $x_n=0$, we may apply the same estimate up to this plane by extending $v_j$ oddly and the potential evenly. By local estimates for Poisson's equation, a further subsequence converges to $v$ in $C^1$ on compact subsets of $\mathbb R^{n-1}\times[0,P)$.

By local uniform convergence, the strong $L^2$ limit of $v_j^-$ on $B_R^{n-1}\times(0,P)$ coincides with $v^-$ a.e. Hence $\|v^-\|_{L^2(B_R^{n-1}\times(0,P))}=\lim_j\|v_j^-\|_{L^2(B_R^{n-1}\times(0,P))}=1$, so $v\not\equiv0$.

Since $h(z_j)\to0$, we have $c_e(z_j+x',x_n)\to q(x_n)$ a.e. and $|c_e|\le K$. Letting $j\to\infty$ in $-\Delta v_j=c_e(z_j+x',x_n)v_j$ yields the linearized equation in distributions. Since $u\ge0$ and $Q(0)=Q'(0)=0$, we have $v_j=0$ and $(v_j)_{x_n}\ge0$ on $x_n=0$. By symmetry of $Q$, each $v_j$ satisfies the same reflection inequality as $u$. These properties pass to the limit by local $C^1$ convergence. Thus, for each $A>0$, we obtain a nonzero solution $v$ in the open strip satisfying
\begin{align}\label{eq:slow-limit}
\begin{aligned}
&-\Delta v=q(x_n)v,\qquad v(x',0)=0,\qquad \alpha(x'):=v_{x_n}(x',0)\ge0,\\
&v(x',P-x_n)\ge v(x',x_n)\quad(0<x_n<l),\qquad \int_{B_1^{n-1}(x')\times(0,P)}|v|\le Ce^{A|x'|}.
\end{aligned}
\end{align}
For each fixed $x'$, we apply~\eqref{eq:negative-controls} at $z_j+x'$ and use $N(z_j+x')/\varepsilon_j\le e^{A|x'|}$. Fatou's lemma then yields the growth estimate over the full interval $(0,P)$. No boundary condition at $x_n=P$ is asserted. Near this plane, the argument below uses only the integral estimate in~\eqref{eq:slow-limit}.

\end{proof}

\subsection{Exclusion of slowly growing perturbations}

\begin{proof}[Conclusion of the proof]

We use Green's identity to show that the reflection inequality in~\eqref{eq:slow-limit} and $\alpha\ge0$ imply $\alpha\equiv0$. To this end, we construct a test function $\Psi$ satisfying $(\Delta+q)\Psi=\phi K_r$, with positive trace at $x_n=0$ and zero Cauchy data at $x_n=P$. Here $K_r$ is a positive kernel on $\mathbb R^{n-1}$. Choose $r>0$ so large that $\theta=4(n-1)P^2/r^2<1$ and
\[
e^{\sqrt{\|q\|_\infty}P}\|\phi\|_{L^\infty(0,P)}\|\phi\|_{L^1(0,P)} \frac{\theta}{1-\theta}<\tfrac12\|\phi\|_{L^2(0,P)}^2.
\]
For $A=(2r)^{-1}$, let $v$ be the nonzero limit in~\eqref{eq:slow-limit}. Define $K_r(x')=c_r\prod_{i=1}^{n-1}(\cosh(x_i/r))^{-1}$, where $c_r$ is chosen so that $\int_{\mathbb R^{n-1}}K_r\,dx'=1$. Then
\[
|D_{x'}^\beta\Delta_{x'}^j K_r| \le 2^{|\beta|}[4(n-1)]^j(2j+|\beta|)!r^{-2j-|\beta|}K_r \qquad(j\ge0,\ |\beta|\le2).
\]
Indeed, the $k$th derivative of $(\cosh s)^{-1}$ is $(\cosh s)^{-1}P_k(\tanh s)$, where $P_0=1$ and
\[
P_{k+1}(z)=(1-z^2)P_k'(z)-zP_k(z).
\]
Let $L_k$ denote the sum of the absolute values of the coefficients of $P_k$. Since $\deg P_k\le k$, we have $L_{k+1}\le(2k+1)L_k\le2(k+1)L_k$ and hence $L_k\le2^k k!$. In each term of the expansion of $D_{x'}^\beta\Delta_{x'}^j$, the orders of differentiation sum to $2j+|\beta|$, so the product of their factorials is at most $(2j+|\beta|)!$. Since the multinomial coefficients sum to $(n-1)^j$, the desired estimate follows.

Since $K_r(x')\le 2^{n-1}c_re^{-|x'|/r}$ and $A<1/r$, summing the integral estimate in~\eqref{eq:slow-limit} over a covering of $\mathbb R^{n-1}$ by unit balls centered on a fixed lattice yields $K_r|v|\in L^1(\mathbb R^{n-1}\times(0,P))$. By odd reflection across $x_n=0$ and local elliptic estimates, we have $|\alpha(x')|\le Ce^{A|x'|}$. Hence $K_r\alpha\in L^1(\mathbb R^{n-1})$.

For $g\in L^\infty(0,P)$, let $w=\mathcal T g\in W^{2,\infty}(0,P)$ be the solution of $w''+qw=g$ a.e. in $(0,P)$ with $w(P)=w'(P)=0$. Equivalently,
\[
w(x_n)=\int_{x_n}^P(s-x_n)[g(s)-q(s)w(s)]\,ds .
\]
Successive substitution yields a series of integral operators applied to $g$. Repeated integration against the factor $s-x_n$ shows that the kernel of the term with $k$ factors of $q$ is bounded in absolute value by $\|q\|_\infty^k(s-x_n)^{2k+1}/(2k+1)!$. For bounded $g$, the series converges uniformly on $[0,P]$ to a solution of the integral equation, and the kernel of $\mathcal T$ is bounded in absolute value by $(s-x_n)e^{\sqrt{\|q\|_\infty}(s-x_n)}$. The integral equation yields the stated regularity and terminal conditions. Uniqueness follows by iterating the homogeneous equation.

We estimate the kernels of the iterates of $\mathcal T$ by induction. In the composition $\mathcal T^{j+1}=\mathcal T^j\mathcal T$, the exponential factors multiply to $e^{\sqrt{\|q\|_\infty}(s-x_n)}$, and for $j\ge1$ we have
\[
\int_{x_n}^s \frac{(\xi-x_n)^{2j-1}}{(2j-1)!}(s-\xi)\,d\xi =\frac{(s-x_n)^{2j+1}}{(2j+1)!}.
\]
Thus the kernel of $\mathcal T^j$ is bounded in absolute value by $e^{\sqrt{\|q\|_\infty}(s-x_n)}(s-x_n)^{2j-1}/(2j-1)!$ for every $j\ge1$. In particular,
\[
|(\mathcal T^j\phi)(x_n)|\le e^{\sqrt{\|q\|_\infty}P}\|\phi\|_\infty \frac{(P-x_n)^{2j}}{(2j)!}\qquad(j\ge0),
\]
where $\mathcal T^0\phi=\phi$. Since $(\mathcal T^{j+1}\phi)''=\mathcal T^j\phi-q\mathcal T^{j+1}\phi$, we have $|(\mathcal T^{j+1}\phi)''|\le C(P-x_n)^{2j}/(2j)!$ a.e., with $C=e^{\sqrt{\|q\|_\infty}P}\|\phi\|_\infty(1+\|q\|_\infty P^2/2)$. Integrating from $P$ and using the zero terminal data, we obtain
\[
|\partial_{x_n}^k(\mathcal T^{j+1}\phi)(x_n)| \le C\frac{(P-x_n)^{2j+2-k}}{(2j+2-k)!}\qquad(k=0,1,2).
\]

We now define the test function
\[
\Psi(x',x_n)=\sum_{j=0}^{\infty}(-1)^j(\mathcal T^{j+1}\phi)(x_n) \Delta_{x'}^j K_r(x').
\]
Combining the derivative estimates for $K_r$ and $\mathcal T^{j+1}\phi$, we see that for $k+|\beta|\le2$, the derivative $\partial_{x_n}^kD_{x'}^\beta$ of the $j$th summand is bounded in absolute value by $C(P-x_n)^{2-k}\theta^j K_r(x')$, with $C$ independent of $j$ and $x$. Here we have used $(2j+|\beta|)!/(2j+2-k)!\le1$ and $(P-x_n)^{2j}\le P^{2j}$. Since $\theta<1$ and $K_r$ is bounded, the series converges absolutely in $W^{2,\infty}(\mathbb R^{n-1}\times(0,P))$. Moreover, $\Psi=\partial_{x_n}\Psi=0$ at $x_n=P$, since each term has zero Cauchy data there. For the partial sum $\Psi_J$ over $0\le j<J$, cancellation of consecutive terms yields
\[
(\Delta+q)\Psi_J=\phi K_r+(-1)^{J-1}(\mathcal T^J\phi)\Delta_{x'}^J K_r.
\]
The remainder is bounded in absolute value by $e^{\sqrt{\|q\|_\infty}P}\|\phi\|_\infty\theta^J K_r$. Letting $J\to\infty$, we obtain $(\Delta+q)\Psi=\phi K_r$ in distributions.

To compute $\Psi(x',0)$, we apply Green's identity to $\phi$ and $\mathcal T^{j+1}\phi$ on $(0,P)$. Using $\phi''+q\phi=0$, $\phi(0)=\phi(P)=0$, $\phi'(0)=\kappa$ and the zero terminal data of $\mathcal T^{j+1}\phi$, we find
\[
\kappa(\mathcal T^{j+1}\phi)(0)=\int_0^P\phi\,\mathcal T^j\phi\,dx_n .
\]
For $j=0$, this gives the leading term $\|\phi\|_2^2K_r(x')/\kappa$ in the series for $\Psi(x',0)$. For $j\ge1$, the $j$th summand is bounded in absolute value by $e^{\sqrt{\|q\|_\infty}P}\|\phi\|_\infty\|\phi\|_1\theta^j K_r(x')/\kappa$. By the choice of $r$, the sum of these bounds is less than half the leading term. Hence $\Psi(x',0)\ge\|\phi\|_2^2 K_r(x')/(2\kappa)$.

To apply Green's identity, we introduce two cutoff functions. Writing $t=x_n$, we have $|\Psi|\le C(P-t)^2K_r$, $|\partial_t\Psi|\le C(P-t)K_r$ and $|D_{x'}\Psi|\le CK_r$ by the preceding estimates on the series. For $R\ge1$ and $0<\delta<P/4$, choose smooth functions $0\le\chi_R,\rho_\delta\le1$ such that $\chi_R=1$ on $B_R^{n-1}$, $\operatorname{supp}\chi_R\Subset B_{2R}^{n-1}$, $\rho_\delta=1$ for $t\le P-2\delta$ and $\rho_\delta=0$ for $t\ge P-\delta$. We may assume that $|D^k\chi_R|\le CR^{-k}$ and $|\rho_\delta^{(k)}|\le C\delta^{-k}$ for $k=1,2$. For $\Psi_{R,\delta}=\chi_R\rho_\delta\Psi$, we have
\[
(\Delta+q)\Psi_{R,\delta}=\chi_R\rho_\delta\phi K_r +\rho_\delta(2D\chi_R\cdot D_{x'}\Psi+\Psi\Delta_{x'}\chi_R) +\chi_R(2\rho_\delta'\partial_t\Psi+\rho_\delta''\Psi).
\]
The local $W^{2,p}$ regularity of $v$ up to $x_n=0$ and the $W^{2,\infty}$ regularity of $\Psi_{R,\delta}$ justify Green's identity on $B_{2R}^{n-1}\times(0,P-\delta/2)$. The test function and its first derivatives vanish near the lateral boundary and $x_n=P-\delta/2$. Since $v=0$ and $\partial_\nu v=-\alpha$ on $x_n=0$, we obtain
\[
\int_{\mathbb R^{n-1}\times(0,P)}v(\Delta+q)\Psi_{R,\delta}\,dx =\int_{\mathbb R^{n-1}}\alpha\chi_R\Psi(\cdot,0)\,dx'.
\]
The terms involving derivatives of $\chi_R$ contribute at most $C\int_{\{|x'|\ge R\}\times(0,P)}K_r|v|$ in absolute value. On the supports of $\rho_\delta'$ and $\rho_\delta''$, we have $P-t\le2\delta$, so $|\rho_\delta'\partial_t\Psi|+|\rho_\delta''\Psi|\le CK_r$. Thus the corresponding error is bounded by $C\int_{\mathbb R^{n-1}\times(P-2\delta,P)}K_r|v|$, where $C$ is independent of $R$ and $\delta$. Since $K_r|v|\in L^1$, both errors tend to zero as $R\to\infty$ and $\delta\downarrow0$. Moreover, $|\Psi(\cdot,0)|\le CK_r$ and $K_r|\alpha|\in L^1$. Applying the dominated convergence theorem to the remaining volume and boundary integrals, we obtain
\[
\int_{\mathbb R^{n-1}}\alpha(x')\Psi(x',0)\,dx' =\int_{\mathbb R^{n-1}\times(0,P)}v\phi K_r\,dx.
\]
Since $\phi(P-t)=-\phi(t)$ and $\phi>0$ on $(0,l)$, the reflection inequality in~\eqref{eq:slow-limit} yields
\[
\int_0^P\phi(t)v(x',t)\,dt =\int_0^l\phi(t)[v(x',t)-v(x',P-t)]\,dt\le0
\]
for a.e. $x'$. Using Fubini's theorem, $\alpha\ge0$ and the lower bound for $\Psi(x',0)$, we obtain
\[
0\le\frac{\|\phi\|_2^2}{2\kappa}\int_{\mathbb R^{n-1}}K_r\alpha\,dx' \le\int_{\mathbb R^{n-1}}\alpha\Psi(\cdot,0)\,dx'=\int_{\mathbb R^{n-1}\times(0,P)}v\phi K_r\,dx\le0.
\]
Since $K_r>0$ and $\alpha$ is continuous and nonnegative, it follows that $\alpha\equiv0$. Thus $v$ and its gradient vanish on $x_n=0$. Extending $v$ by zero across this plane, we obtain a function in $W^{2,2}_{\rm loc}$ satisfying a linear equation with bounded potential. As in the argument for $d_\xi$, unique continuation implies that $v\equiv0$ in $\mathbb R^{n-1}\times(0,P)$, contrary to the choice of $v$ as a nonzero solution of~\eqref{eq:slow-limit}.

This rules out the case $\lambda_*<\infty$ with $w_{\lambda_*}>0$ in $\Sigma_{\lambda_*}$. For $n\ge2$, if $u$ is nontrivial and nonperiodic, then $\lambda_*=\infty$ and hence $u>0$ and $u_{x_n}>0$ in $\mathbb R^n_+$.

Suppose now that $u$ is globally bounded and strictly increasing in $x_n$, and let $M=\sup_{\mathbb R^n_+}u$. For $n\ge2$, Lemma~\ref{lem:constant-limit} yields $u(x',x_n)\to M$ as $x_n\to\infty$ and $f(M)=0$. Extending $f|_{[0,M]}$ by the constant $f(M)$ on $(M,\infty)$, we obtain a globally Lipschitz function on $[0,\infty)$ without changing the equation for $u$. Since $u>0$ and $f(M)\le0$, the symmetry theorem of Berestycki, Caffarelli and Nirenberg~\cite[Theorem~1.4]{BerestyckiCaffarelliNirenberg1997Pisa} implies that $u$ depends only on~$x_n$. Alternatively, we may verify the condition $f(M)\le0$ using Appendix~\ref{app:power}. By local elliptic estimates, the vertical limit $W$ is a bounded positive $C^2$ solution of $-\Delta_{x'}W=f(W)$. Since $0<u(x',x_n)\le W(x')$ by monotonicity, Lemma~\ref{lem:power-limit} applies with $v=u$ and yields $W\equiv\sup u=M$. The equation for $W$ then gives $f(M)=0$.

For $n=1$, symmetry is automatic. If $f(M)\ne0$, then $u''=-f(u)$ eventually has a fixed sign and is bounded away from zero, contradicting $u(x_n)\to M$. In Section~\ref{sec:symmetry} we prove Theorem~\ref{thm:comparison}\textup{(ii)}, which gives one-dimensionality and $f(\sup u)=0$ in every dimension for globally bounded classical solutions with $u_{x_n}\ge0$ when $f$ is merely continuous.

Finally, suppose that $u(x)=U(x_n)$ with $U$ nonconstant and periodic. Since $U(0)=U'(0)=0$ and $U\ge0$, we have $U''(0)=-f(0)\ge0$. At a maximum point, $U'=0$ and $U''=-f(\max U)\le0$. If either $f(0)$ or $f(\max U)$ were zero, uniqueness for the Cauchy problem at the corresponding equilibrium would force $U$ to be constant. Hence $f(0)<0<f(\max U)$. The zero function is a solution if and only if $f(0)=0$. The three cases are mutually exclusive, since a nonconstant periodic solution has an interior zero whereas a solution in~\textup{(ii)} is positive. In particular, every globally bounded positive solution satisfies~\textup{(ii)}, which proves the BCN conjecture.
\end{proof}

\section{Symmetry for continuous reactions}\label{sec:symmetry}

Let $u$ be a globally bounded solution nondecreasing in~$x_n$ and let $M=\sup u$. For $n\ge2$, Lemma~\ref{lem:constant-limit} yields $u(x',t)\to M$ as $t\to\infty$ for every $x'$. To prove Theorem~\ref{thm:comparison}\textup{(ii)}, we show that the first arrival time at each intermediate level is also independent of~$x'$. We first assume $F(s)<F(M)$ for $0<s<M$ and then truncate $u$ at the levels where equality holds.

\subsection{Travel times and comparison in a ball}

\begin{proof}[Proof of Theorem~\ref{thm:comparison}\textup{(ii)}]
\renewcommand{\qedsymbol}{}
Since $u=0$ on $x_n=0$ and $u_{x_n}\ge0$, we have $u\ge0$. If $n=1$, then $u(x_n)\to M$ as $x_n\to\infty$ and $u''=-f(u)\to-f(M)$. Thus $f(M)=0$ by boundedness. Integrating up to $x_n=0$ yields $u\in C^2([0,\infty))$. This proves the case $n=1$. Assume now that $n\ge2$. By Lemma~\ref{lem:constant-limit}, $f(M)=0$ and $u(x',x_n)\uparrow M$ as $x_n\to\infty$. The convergence is locally uniform in~$x'$ by monotonicity and continuity. If $M=0$, then $u\equiv0$, so we may assume $M>0$.

Since $f(M)=0$, the constant $V\equiv M$ solves the horizontal equation. By Theorem~\ref{thm:comparison}\textup{(i)}, the greatest scalar solution~$\overline U$ between $0$ and~$M$ is nondecreasing and satisfies $\overline U(0)=0$ and $u(x',x_n)\le \overline U(x_n)\le M$. Consequently, $\overline U(x_n)\to M$ as $x_n\to\infty$. Since $\int_0^\infty \overline U'(x_n)\,dx_n=M$, we have $\overline U'\to0$ along a sequence tending to infinity. Let $G(s)=F(M)-F(s)$ for $0\le s\le M$. The scalar energy identity then yields $\tfrac12(\overline U')^2=G(\overline U)$. As $\overline U$ attains every value in $[0,M)$, we have $G\ge0$ on $[0,M]$. Write $p=\sqrt{2G}$ and
\[
 \Phi(s)=\int_0^s\frac{dr}{p(r)},\qquad 0\le s\le M,
\]
with $1/0=+\infty$ in the Lebesgue integral. For $\epsilon>0$, let $\Phi_\epsilon(s)=\int_0^s(p(r)^2+\epsilon)^{-1/2}\,dr$. Since $\overline U'=p(\overline U)$, we have $(\Phi_\epsilon(\overline U))'\le1$. Integrating up to the first height at which $\overline U=s$ and letting $\epsilon\downarrow0$, we obtain $\Phi(s)<\infty$ for $s<M$ by monotone convergence. We use $\overline U$ only to derive these estimates. The solution~$u$ may take longer to reach the same level.

\smallskip
\noindent\textbf{The gradient bound.} We claim that
\begin{equation}\label{eq:modica}
 \tfrac12|Du|^2\le G(u).
\end{equation}
We carry out Modica's calculation~\cite[Theorem~II]{Modica1985} in the sense of distributions. For related boundary estimates, see~\cite[Theorem~1.4 and Section~8]{FarinaValdinoci2010} and~\cite[Theorem~1.2 and Lemma~2.1]{RuizSicbaldiWu2025}. Let $v$ be the odd extension of $u$ across $x_n=0$. By boundary estimates for Poisson's equation, $u$ is $C^1$ up to $x_n=0$. Since $u=0$ there, the first derivatives of $v$ agree across the plane. Thus $v\in C^1\cap W^{2,q}_{\rm loc}(\mathbb R^n)$ for $1<q<\infty$ and $\Delta v\in L^\infty(\mathbb R^n)$. On either side of the plane, $D(G(|v|))=(\Delta v)Dv$. This identity holds weakly in $\mathbb R^n$ since $G(|v|)$ is locally Lipschitz. Interior estimates imply that $Dv$ is bounded and the translates of $v$ are precompact in $C^1_{\rm loc}$. The identity passes to the limit by local weak-* convergence of the Laplacians in $L^\infty$ and local uniform convergence of the gradients.

For $v$ or any such limit, the function $\mathcal P=|Dv|^2/2-G(|v|)$ satisfies
\[
 \Delta\mathcal P=|D^2v|^2-(\Delta v)^2,\qquad D\mathcal P=(D^2v-(\Delta v)\mathrm{Id})Dv .
\]
To justify the first identity, mollify $v$ or any fixed limit of its translates. For smooth $w$, we have $\Delta(|Dw|^2/2)=|D^2w|^2-(\Delta w)^2+\operatorname{div}((\Delta w)Dw)$. Local $W^{2,2}$ convergence of the mollifications gives this identity for $v$ in distributions. Since $D(G(|v|))=(\Delta v)Dv$, the divergence term cancels with $\Delta G(|v|)$. As $v\in W^{2,2q}_{\rm loc}$, local estimates for Poisson's equation yield $\mathcal P\in W^{2,q}_{\rm loc}$. By the Cauchy--Schwarz inequality, we have a.e. on $\{|Dv|>0\}$
\[
 \Delta\mathcal P-\frac{2(\Delta v)Dv}{|Dv|^2}\cdot D\mathcal P \ge \frac{|D\mathcal P|^2}{|Dv|^2}.
\]
Suppose that $m=\sup\mathcal P>0$. Passing to a limit of translates of $v$ and retaining the same notation, we may assume that $\mathcal P(0)=m$. Since $G\ge0$, we have $|Dv|^2\ge2m$ wherever $\mathcal P=m$, so the drift is locally bounded near each maximum point. The strong maximum principle for Sobolev solutions implies that $\{\mathcal P=m\}$ is open. Since it is also closed, $\mathcal P\equiv m$. Thus $|Dv|^2\ge2m$ everywhere. However, at a maximum point of $v(x)-\epsilon\sqrt{1+|x|^2}$, which exists since $v$ is bounded, we have $|Dv|\le\epsilon$. This is impossible for $0<\epsilon<\sqrt{2m}$, proving~\eqref{eq:modica}.

\smallskip
\noindent\textbf{First arrivals.} Assume for now that $G>0$ on $(0,M)$ and write $t=x_n$. By~\eqref{eq:modica}, $|D(\Phi_\epsilon(u))|\le1$. Since $\Phi_\epsilon(u)=0$ at $t=0$, we also have $\Phi_\epsilon(u)\le t$. Letting $\epsilon\downarrow0$, we see that $\Phi(u)$ is finite, $1$-Lipschitz on the closed half-space and bounded above by $t$, even where $u=M$. For $0<s<M$, let $T_s(x')$ be the first height at which $u(x',\cdot)$ attains $s$, and define the delay $d_s(x')=T_s(x')-\Phi(s)$. Since $T_s(x')\le t$ if and only if $s\le u(x',t)$, the map $(x',s)\mapsto T_s(x')$ is Borel measurable and
\[
 u(x',t)=\int_0^M\mathbf1_{\{T_s(x')\le t\}}\,ds .
\]
Since $u(x',t)\to M$ locally uniformly in $x'$, each $T_s$ is locally bounded. Along each vertical line, $D=t-\Phi(u)$ is nonnegative and nondecreasing in $t$ where $0<u<M$. Hence $d_s$ is nonnegative and nondecreasing in $s$.

For later use, suppose that $T_s(x')-\Psi(s)\le H$ for $0<s<S\le M$, with $\Psi$ continuous on $(0,S)$. If $0<u(x',t)<S$, then $t<T_s(x')$ for $u(x',t)<s<S$. Letting $s\downarrow u(x',t)$ yields $t-\Psi(u(x',t))\le H$, even on a plateau of $u(x',\cdot)$.

\smallskip
\noindent\textbf{A radial comparison.} Let $v=M-u$ and $\mathcal G(r)=G(M-r)$. Then $\Delta v=\mathcal G'(v)$ and $\mathcal G(0)=\mathcal G'(0)=0$. Fix $\rho>0$ such that $\mathcal G>0$ on $(0,\rho]$. If $F(M)>0$, we may take $\rho>M$ by extending $\mathcal G$ as a positive $C^1$ function slightly beyond $M$. For large $L$, set
\[
 k_\rho=\max_{[0,\rho]}\sqrt{2\mathcal G},\qquad \tau=\frac{4n(1+k_\rho)}{L},\qquad \delta=\max\{r\in(0,\rho):\mathcal G(r)=2\tau r\}.
\]
For large $L$, $\mathcal G(r)-2\tau r$ is positive at $\rho$ and negative for small $r>0$, since $\mathcal G(r)=o(r)$ as $r\downarrow0$. Thus $\delta$ exists and tends to zero as $L\to\infty$ by positivity of $\mathcal G$ on $(0,\rho]$. The difference is positive on $(\delta,\rho]$, so its derivative at $\delta$ is nonnegative. For $H(r)=\mathcal G(r)-\tau(r+\delta)$, we have
\[
 H(\delta)=0,\qquad H(r)\ge\tau(r-\delta)\quad(\delta\le r\le\rho), \qquad \mathcal G'(\delta)\ge2\tau .
\]
Let $\ell=\int_\delta^\rho(2H(r))^{-1/2}\,dr\le\sqrt{2\rho/\tau}<L/2$. Define $q$ on $[0,\ell]$ by $z=\int_{q(z)}^\rho(2H(r))^{-1/2}\,dr$ and put $q(z)=\delta$ for $z\ge\ell$. Then $q'=-\sqrt{2H(q)}$ and $q''=\mathcal G'(q)-\tau$ on $(0,\ell)$, and $q'$ extends continuously to $\ell$ with value zero.

Suppose that $h>0$ and $v<\rho$ on $\partial B_L(X)$, where $X=(x',h+L)$. For $x\in B_L(X)$, let $z=L-|x-X|$ and $Q=q(z)$. For $0<z<\ell$,
\[
 \Delta Q-\mathcal G'(Q)=-\tau-\frac{(n-1)\,q'}{L-z} \le-\tau+2(n-1)k_\rho/L\le-\tau/2 .
\]
For $z>\ell$, $Q=\delta$, so the left-hand side is at most $-2\tau$. Since the first derivatives agree at $z=\ell$, $\Delta Q-\mathcal G'(Q)\le-\tau/2$ in distributions throughout the ball.

By monotonicity, $v(x+b e_n)<\rho=Q$ on $\partial B_L(X)$ for all $b\ge0$. By local uniform convergence, $v(x+b e_n)<\delta$ on $\overline{B_L(X)}$ for large $b$. We now decrease $b$ as in the proof of Lemma~5 in~\cite[p.~32]{BerestyckiCaffarelliNirenberg1993}. If $v(\cdot+b e_n)\le Q$ with equality at an interior point, the strict inequality for $Q$ and continuity of $\mathcal G'$ imply $\Delta(Q-v(\cdot+b e_n))\le-\tau/4$ near that point, contradicting the minimum principle. Thus the set of $b\ge0$ such that $v(\cdot+b e_n)\le Q$ on $\overline{B_L(X)}$ is closed and, by strict inequality and compactness, relatively open in $[0,\infty)$. Hence it contains $0$. On the lower half of the vertical diameter, the height at which $Q=M-s$ is therefore an upper bound for $T_s(x')$, so
\begin{equation}\label{eq:radial-arrival}
 T_s(x')\le h+\int_{M-s}^\rho\frac{dr}{\sqrt{2H(r)}} \qquad (0<s<M,\ \delta<M-s\le\rho).
\end{equation}

For fixed $s\in(0,M)$ with $M-s\le\rho$, we may let $L\to\infty$ since $H\to\mathcal G>0$ uniformly on $[M-s,\rho]$. If $F(M)>0$, take $\rho>M$ and any $h>0$. The boundary inequality holds since $v\le M$. Letting $L\to\infty$ in~\eqref{eq:radial-arrival}, then $\rho\downarrow M$ and $h\downarrow0$, we obtain $d_s=0$. In general, let $m(h)=\inf_{x'}u(x',h)$. If $m(h)>0$, take $\rho=M-m(h)/2$. By monotonicity, $v\le M-m(h)<\rho$ on $\partial B_L(X)$. For $s>m(h)/2$, letting $L\to\infty$ yields $T_s\le h+\Phi(s)-\Phi(m(h)/2)$. For $s\le m(h)/2$, $T_s\le h$. Thus
\begin{equation}\label{eq:uniform-arrival}
 m(h)>0\quad\Longrightarrow\quad 0\le d_s(x')\le h\quad(0<s<M).
\end{equation}

If $F(M)=0$, then $G(0)=0$ and $G\ge0$, so $f(0)=-G'(0)\le0$. If $\kappa=-f(0)>0$, it follows from~\eqref{eq:modica} that $Du=0$ on $t=0$. Since $G(u)\le\|f\|_{L^\infty([0,M])}u$, for every $\epsilon>0$ we have
\[
0\le\partial_t\sqrt{u+\epsilon}=\frac{u_t}{2\sqrt{u+\epsilon}}\le\sqrt{\tfrac12\|f\|_{L^\infty([0,M])}}.
\]
Integrating from $0$ to $t$ and letting $\epsilon\downarrow0$ yields $u(x',t)\le\|f\|_{L^\infty([0,M])}t^2/2$. For arbitrary sequences $x'_j\in\mathbb R^{n-1}$ and $\lambda_j\downarrow0$, the functions $\lambda_j^{-2}u(x'_j+\lambda_j x',\lambda_j t)$ are thus locally uniformly bounded and their Laplacians converge locally uniformly to $\kappa$ by continuity of $f$. By boundary estimates for Poisson's equation, a subsequence converges in $C^1$ on compact sets up to $t=0$. Subtracting $\kappa t^2/2$ from the limit leaves a harmonic function with zero Cauchy data on $t=0$. Its extension by zero is weakly harmonic and hence identically zero. Evaluating at $(0,1)$, we deduce that $u(x',h)/h^2\to\kappa/2$ uniformly in $x'$ as $h\downarrow0$, since the sequences were arbitrary. Thus $m(h)>0$ for all small $h>0$. Letting $h\downarrow0$ in~\eqref{eq:uniform-arrival} gives $d_s=0$. In both cases, the formula for $u$ in terms of $T_s$ proves symmetry.

For $G>0$ on $(0,M)$, it remains to treat the case $F(M)=f(0)=0$. Then $u$ may vanish on an initial interval of a vertical line, as in Remark~\ref{rem:uniqueness}. Since $Du=0$ on $t=0$ and $f(0)=0$, extending $u$ by zero to $t<0$ gives a $C^1$ weak solution in $\mathbb R^n$ with local $W^{2,q}$ regularity. The extension remains nondecreasing in $t$ and satisfies~\eqref{eq:modica}.
\end{proof}

\subsection{Where late arrivals can occur}

\begin{proof}[Proof continued]
\renewcommand{\qedsymbol}{}
For the extension of $u$ by zero, write $a=u_t$, $b=\nabla_{x'}u$ and
\[
 \mathfrak e=\tfrac12|Du|^2+G(u),\qquad \mathcal S=\mathfrak e\,\mathrm{Id}-Du\otimes Du .
\]
The Sobolev product rule yields $\operatorname{div}\mathcal S=0$. In particular, $\partial_t\mathfrak e=\operatorname{div}(aDu)$. We use vertical translations as in~\cite[proof of Theorem~1.3]{AmbrosioCabre2000} and~\cite[Lemma~4.1]{Lee2026}. For any ball $B=B_r(X)$, the integral $\int_B\mathfrak e(x+h e_n)\,dx$ is locally absolutely continuous in $h$. By local $W^{1,q}$ regularity and the Gauss--Green formula, its derivative is $\int_{\partial B}(aDu)(x+h e_n)\cdot\nu(x)\,dS$ for a.e. $h$. By local Poisson estimates, $u(\cdot+h e_n)\to M$ in $C^1_{\rm loc}$ as $h\to\infty$. Thus $\int_B\mathfrak e(x+h e_n)\,dx\to0$ since $G(M)=0$. Integrating in $h$ and using $a\ge0$ and $\int_0^\infty a(x+h e_n)\,dh=M-u(x)$, we obtain
\begin{equation}\label{eq:sphere-energy}
 \int_B\mathfrak e\le \|Du\|_\infty\int_{\partial B}(M-u)\,dS\le Cr^{n-1} .
\end{equation}
Applying the Gauss--Green formula to $\mathcal S(x)(x-X)$ and using $\operatorname{tr}\mathcal S=(n-1)\mathfrak e+G-|Du|^2/2$, we obtain the monotonicity formula~\cite[Theorem~1.1]{Modica1989}
\begin{equation}\label{eq:stress-monotonicity}
 \frac{d}{dr}\left(r^{1-n}\int_{B_r(X)}\mathfrak e\right) =r^{-n}\int_{B_r(X)}(G(u)-|Du|^2/2) +r^{1-n}\int_{\partial B_r(X)}|\partial_r u|^2\,dS\ge0 .
\end{equation}
Here $\partial_r$ denotes the radial derivative about $X$. For fixed $s\in(0,M)$, if $u(X)=s$, the gradient bound and $G(s)>0$ yield a uniform positive lower bound for $G(u)$ on a ball of fixed radius about $X$. By~\eqref{eq:stress-monotonicity}, $\int_{B_r(X)}\mathfrak e\ge c_s r^{n-1}$ for $r\ge1$, with $c_s>0$ independent of $X$.

We claim that for every $s\in(0,M)$,
\begin{equation}\label{eq:sublinear-arrival}
 \sup_{|x'|\le R} T_s(x')=o(R)\qquad\text{as }R\to\infty.
\end{equation}
Take $X=0$. By~\eqref{eq:sphere-energy} and~\eqref{eq:stress-monotonicity}, the normalized energy has a finite limit as $r\to\infty$. Fix $C>0$ and let $\mathcal A_R=\{R/2<|x|<(C+2)R\}$. Integrating the monotonicity formula between these two radii yields $\int_{\mathcal A_R}|\partial_r u|^2=o(R^{n-1})$ since both radii are comparable to $R$. The flux of the divergence-free field $\mathcal S e_n$ across each sphere vanishes, and $(\mathcal S e_n)\cdot\nu=\mathfrak e\,t/|x|-a\partial_r u$. Integrating in $r$ and using the Cauchy--Schwarz inequality and~\eqref{eq:sphere-energy}, we obtain
\[
 0\le\int_{\mathcal A_R}\mathfrak e\,\frac{t}{|x|} =\int_{\mathcal A_R}a\,\partial_r u=o(R^{n-1}).
\]
The first integrand vanishes for $t<0$ since $u=0$ there and $G(0)=0$. If $T_s(x')=R$ and $|x'|\le CR$, then $B_{R/4}((x',R))\subseteq\mathcal A_R$ and $t/|x|$ is bounded away from zero on this ball. The energy lower bound at $(x',R)$ thus contradicts the preceding estimate for large $R$. If~\eqref{eq:sublinear-arrival} failed, we could choose $\epsilon>0$, $R_j\to\infty$ and $x'_j$ with $|x'_j|\le R_j$ such that $t_j:=T_s(x'_j)\ge\epsilon R_j$. Since $|x'_j|\le t_j/\epsilon$, taking $R=t_j$ and $C=1/\epsilon$ gives a contradiction.

Suppose $u(X)=s_*=M/2$ at $X=(x',t)$ with $t$ large. By the energy lower bound and~\eqref{eq:sphere-energy}, $\int_{\partial B_r(X)}(M-u)\,dS\ge c r^{n-1}$ for $t/8<r<t/4$. Integrating in $r$ and using monotonicity in $t$ yields
\[
 c t^n\le\int_{B_{t/4}(X)}(M-u) \le(t/2)\int_{B^{n-1}_{t/4}(x')}(M-u(z,t/2))\,dz .
\]
Since $0\le M-u\le M$, there are constants $0<\alpha<M/2$ and $\gamma>0$, independent of~$X$, such that
\begin{equation}\label{eq:late-columns}
 \big|\{z\in B^{n-1}_{t/4}(x'):u(z,t/2)\le M-\alpha\}\big|\ge\gamma t^{n-1} .
\end{equation}
For every $z$ in this set, we have $T_s(z)>t/2$ for all $s\in(M-\alpha,M)$.
\end{proof}

\subsection{Equality of the delays}

\begin{proof}[Proof continued]
\renewcommand{\qedsymbol}{}
If $m(h)>0$ for some $h>0$, then~\eqref{eq:uniform-arrival} bounds all the delays. Otherwise $T_{M/2}$ is unbounded. For large $t=T_{M/2}(x')$, \eqref{eq:late-columns} then yields $T_s>t/2$ on a fixed positive fraction of $B_{t/4}^{n-1}(x')$ for $M-\alpha<s<M$. In both cases we estimate quadratic moments of the delays.

Let $\sigma=\int_0^M p(s)\,ds$. All convolutions below are taken in the horizontal variables. For $\lambda>0$, we use the smooth probability kernel
\[
 \eta_\lambda(x')=c_{n-1}\lambda^{1-n}\exp(-\sqrt{1+|x'|^2/\lambda^2}), \qquad |\nabla\eta_\lambda|\le\eta_\lambda/\lambda.
\]

\smallskip
\noindent\textbf{A smoothed moment estimate.} Take either $S=M$ and $\beta=0$, or $0<S<M$ and $\beta\in C^1([0,S])$ with $\beta\le0$, $\beta=0$ near $0$, $G+\beta>0$ on $(0,S)$ and $(G+\beta)(S)=0$. Write
\[
 P=\sqrt{2(G+\beta)},\qquad \Psi(s)=\int_0^s\frac{dr}{P(r)},\qquad D_P=t-\Psi(u)\quad(0<u<S).
\]
Then $P\le p$, $\Psi(s)<\infty$ for $s<S$, and $D_p=D$. For $K(z)=(z-l)_+^2/2$ or $K(z)=(l-z)_+^2/2$, $l\in\mathbb R$, define
\[
 V(x')=\int_0^S P(s)K(T_s(x')-\Psi(s))\,ds,\qquad \omega=\int_0^S(\beta')_-\,ds .
\]
The second choice of $K$ is used only for $\beta=0$ and $S=M$. Let $\zeta\in C_c^\infty(\mathbb R^{n-1})$ with $0\le\zeta\le1$. We put $\zeta V=0$ outside $\operatorname{supp}\zeta$, where $V$ may be infinite. Assume that for some $B>0$ and every $x'\in\operatorname{supp}\zeta$, $|K'(D_P(x',t))|\le B$ when $0<u(x',t)<S$ and $|K'(T_s(x')-\Psi(s))|\le B$ for $0<s<S$. We claim that for $\lambda\ge2B$,
\begin{equation}\label{eq:smoothed-moment}
 \Delta_{x'}[\eta_\lambda*(\zeta V)] \ge -B\omega-CB\,\eta_\lambda*|\nabla\zeta|,
\end{equation}
where $C$ depends only on $M$ and $\|p\|_\infty$.

Insert a cutoff $\theta\in C_c^\infty(0,S)$, $0\le\theta\le1$, in the integral defining $V$ and denote the result by $V_\theta$. All integrals in $t$ below are over $(0,\infty)$, with integrands involving $\theta(u)$ or $\theta'(u)$ set to zero outside $\{0<u<S\}$. Let $j_\theta=-\int\theta(u)K'(D_P)ab\,dt$. Without differentiating $T_s$, we obtain
\[
 \nabla_{x'} V_\theta=-\int\theta(u)P(u)K'(D_P)b\,dt.
\]
Indeed, for each $s\in(0,S)$, we have
\[
 K(T_s-\Psi(s))=K(-\Psi(s))+ \int_0^\infty K'(t-\Psi(s))\mathbf1_{\{u(x',t)<s\}}\,dt .
\]
Since $u(x',t)\to M$ locally uniformly in $x'$, $T_s(x')$ is uniformly bounded for $s\in\operatorname{supp}\theta$ and $x'$ in any compact set. After interchanging the integrals and extending the weight by zero, we differentiate the inner integral in $x'$ using its lower limit $u(x',t)$. This remains valid if $u$ vanishes on an initial interval.

Let $Z=(\mathcal S+\beta(u)\mathrm{Id})e_n$. On $\{0<u<S\}$, we have $\operatorname{div}Z=\beta'(u)a$ and
\begin{equation}\label{eq:stress-square}
 Z\cdot\nabla D_P=\frac{P+a}{2P}\big(|b|^2+(a-P)^2\big)=:Q_P, \qquad Z\cdot Du=a(G+\beta-|Du|^2/2).
\end{equation}
We apply the product rule to $\theta(u)K'(D_P)Z$ and integrate in $t$. Since the horizontal component of $Z$ is $-ab$, we obtain in $\mathcal D'(\mathbb R^{n-1})$
\begin{align*}
\begin{aligned}
 \operatorname{div}_{x'} j_\theta &=E_\theta+\int\theta K'\beta'a\,dt +\int\theta'K'a(G+\beta-|Du|^2/2)\,dt,\\
 E_\theta&=\int\theta K''(D_P)Q_P\,dt .
\end{aligned}
\end{align*}
For fixed $\theta$, the multiplier is Lipschitz on compact sets and vanishes near $u=0$ and $u=S$. For $x'$ in a compact set, it also vanishes for small and large $t$. The terms on the right are locally integrable. Here $K'$ and $K''$ are evaluated at $D_P$, and $\theta,\theta',\beta,\beta',G$ at $u$. For the two choices of $K$, we take $K''(z)=\mathbf1_{\{z>l\}}$ and $K''(z)=\mathbf1_{\{z<l\}}$, respectively. Its value at $l$ is immaterial since $\nabla D_P=0$ and hence $Q_P=0$ a.e. on $\{D_P=l\}$. Since $a\ge0$, \eqref{eq:stress-square} implies $Q_P\ge|P-a||b|$. Thus on $\operatorname{supp}\zeta$,
\[
 |j_\theta-\nabla_{x'} V_\theta|\le B E_\theta,\qquad |j_\theta|\le B M\|p\|_\infty ,
\]
where we used $|K'(D_P)|\le BK''(D_P)$ and $\int_0^\infty a\,dt=M$.

Choose $\theta$ increasing from zero to one near $0$ and decreasing to zero near $S$, with both transition intervals shrinking to the endpoints. On each such interval $I$, $\int_I|\theta'|\,ds=1$. The substitution $s=u(x',t)$, $ds=a\,dt$, bounds the term involving $\beta'$ from below by $-B\omega$, since either $\beta=0$ or $0\le K'\le B$. Near $0$, and near $S$ if $S=M$, $\beta=0$ and $G$ vanishes at the endpoint. By~\eqref{eq:modica}, the corresponding part of the last term is bounded in absolute value by $B\int_I|\theta'|G\,ds=o(1)$. If $S<M$, then $\theta'\le0$ and $K'\ge0$ near $S$. The contribution of $-|Du|^2/2$ is nonnegative and need not tend to zero. The remaining part is bounded below by $-B\int_I|\theta'|(G+\beta)\,ds=o(1)$ since $(G+\beta)(S)=0$. Thus $\operatorname{div}_{x'} j_\theta\ge E_\theta-B\omega-o(1)$ a.e. on $\operatorname{supp}\zeta$, with the error uniform in $x'$ for fixed data.

Writing $\eta=\eta_\lambda$, we have
\[
\Delta_{x'}[\eta*(\zeta V_\theta)]=\eta*(\zeta\operatorname{div}_{x'} j_\theta) -\nabla\eta*[\zeta(j_\theta-\nabla_{x'} V_\theta)] +\eta*(j_\theta\cdot\nabla\zeta) +\nabla\eta*(V_\theta\nabla\zeta),
\]
where the convolutions of vector fields involve the scalar product. The sum of the first two terms is bounded below by $(1-B/\lambda)\eta*(\zeta E_\theta)-B\omega-o(1)$. On $\operatorname{supp}\zeta$, $|j_\theta|\le BM\|p\|_\infty$ and $V_\theta\le\sigma B^2/2$. Since $|\nabla\eta|\le\eta/\lambda$ and $B^2/\lambda\le B/2$, the last two terms are bounded in absolute value by $CB\,\eta*|\nabla\zeta|$. As $1-B/\lambda\ge1/2$, we may drop the nonnegative term. Letting $\theta\to1$ on $(0,S)$ and applying dominated convergence to $\Delta_{x'}\eta*(\zeta V_\theta)$ yields~\eqref{eq:smoothed-moment}. If the bounds on $K'$ hold globally, we may take $\zeta\equiv1$ by choosing cutoffs tending to one with $\|\nabla\zeta\|_\infty\to0$ and using $0\le V\le\sigma B^2/2$ and the integrability of the kernel derivatives.

\smallskip
\noindent\textbf{A positive horizontal infimum at some height.} Suppose $c=\inf\{h>0:m(h)>0\}<\infty$. Since $0\le u_t\le\|p\|_\infty$, $m$ is nondecreasing and Lipschitz. Hence $m(c)=0$ and $m(h)>0$ for $h>c$. Letting $h\downarrow c$ in~\eqref{eq:uniform-arrival} yields $0\le d_s\le c$, and thus $0\le D\le c$ on $\{0<u<M\}$ by letting $s\downarrow u(x',t)$. If $c=0$, symmetry follows. Assume $c>0$ and for $0<h<c$ define
\[
 U_h^+=\frac12\int_0^M p(s)\left(\frac{(d_s-c+h)_+}{h}\right)^2ds, \qquad U_c^-=\frac12\int_0^M p(s)\left(\frac{c-d_s}{c}\right)^2ds .
\]
Since $(d_s-c+h)_+/h\le d_s/c$ and $(d_s/c)^2+(1-d_s/c)^2\le1$, we have $U_h^++U_c^-\le\sigma/2$. As $0\le D,d_s\le c$, the bound on $K'$ holds with $B=h$ for $K(z)=(z-c+h)_+^2/2$ and with $B=c$ for $K(z)=(c-z)_+^2/2$. We apply the global version of~\eqref{eq:smoothed-moment} with $S=M$ and $\beta=0$ to $h^2U_h^+$ and $c^2U_c^-$, taking $\lambda=2h$ and $\lambda=2c$, respectively. It follows that $w_h^+=\eta_{2h}*U_h^+$ and $w_c^-=\eta_{2c}*U_c^-$ are subharmonic. We claim that for all $x',z\in\mathbb R^{n-1}$,
\begin{equation}\label{eq:paired-means}
 w_h^+(x')+w_c^-(z)\le\sigma/2 .
\end{equation}
Indeed, fix $h,x',z$ and apply the mean value inequality on $B_R^{n-1}(x')$ and $B_R^{n-1}(z)$. As $R\to\infty$, the relative measure of the symmetric difference of a ball and any fixed translate tends to zero. Since the moments are bounded, Fubini's theorem and dominated convergence allow us to replace the two averages by those of $U_h^+,U_c^-$ on $B_R^{n-1}(0)$ up to $o(1)$. The sum of the latter averages is at most $\sigma/2$.

Since $m(c)=0$ and $\Phi$ is continuous at zero, we can choose $x'_h$ such that $\Phi(u(x'_h,c))\le h^2$. Fix $Y\in\mathbb R^{n-1}$ and $s\in(0,M)$. For all sufficiently small $h>0$, the $1$-Lipschitz bound for $\Phi(u)$ yields
\[
\Phi(u(x'_h+hY,c))\le h^2+h|Y|<\Phi(s).
\]
Thus $T=T_s(x'_h+hY)>c$. Comparing $(x'_h,c)$ and $(x'_h+hY,T)$, we obtain
\[
 \Phi(s)-h^2\le \sqrt{(T-c)^2+h^2|Y|^2}, \qquad d_s(x'_h+hY)\ge c-O_{s,Y}(h^2).
\]
The second inequality follows by squaring the first, since $\Phi(s)>0$ is fixed. Hence the quotient $(d_s(x'_h+hY)-c+h)_+/h$ tends to one and is bounded by one. Changing variables $x'=x'_h+hY$ and applying dominated convergence, we obtain $w_h^+(x'_h)\to\sigma/2$ as $h\downarrow0$. By~\eqref{eq:paired-means}, $w_c^-\equiv0$. Since the kernel is strictly positive and $p>0$ on $(0,M)$, we obtain $d_s(x')=c$ for a.e. $(x',s)$. By Fubini's theorem and the integral representation of $u$, the profiles $u(x',\cdot)$ coincide for a.e. $x'$ and hence for every $x'$ by continuity. Since $\Phi$ is continuous and strictly increasing, $T_s(x')=c+\Phi(s)$ for all $x'$ and $s\in(0,M)$. The profile vanishes on $[0,c]$ and equals $M$ for $t\ge c+\Phi(M)$ if $\Phi(M)<\infty$.

\smallskip
\noindent\textbf{Exclusion of unbounded delays.} Suppose that $m(h)=0$ for every $h>0$. Then
\[
N(r)=1+\sup_{|x'|\le r}T_{s_*}(x')
\]
is unbounded. Otherwise $m(h)\ge s_*$ for some $h>0$. By~\eqref{eq:sublinear-arrival}, $N(r)=o(r)$. Choose $R=R_i\ge i$ such that $N(R)/R\ge\frac12\sup_{r\ge i}\frac{N(r)}{r}$. Omitting the index $i$ when convenient, we write
\[
 A=N(R)\to\infty,\qquad \epsilon=A/R\to0,\qquad L=R^2/A .
\]
For $|z|\le R$, we have $T_{s_*}(z)\le A-1$ by definition. For $|z|>R$, the choice of $R$ implies that $N(|z|)\le2\epsilon|z|$. Hence $T_{s_*}(z)\le A+2\epsilon|z|$ for all $z$. Choose $x'_i$ with $|x'_i|\le R$ and $t_i=T_{s_*}(x'_i)\ge A-2$. Then $t_i/A\to1$.

We now apply~\eqref{eq:radial-arrival} with $\rho=3M/4$ to the ball of radius $L$ centered at $(x',h(x')+L)$, where $h(x')=3A+2\epsilon |x'|$. For every point $(z,t)$ in this ball, $t\ge h(x')+L-\sqrt{L^2-|z-x'|^2}$, which is bounded below by
\[
 h(x')+\frac{|z-x'|^2}{2L}\ge A+2\epsilon|z|,
\]
where we used $|z|\le|x'|+|z-x'|$ and $2L\epsilon^2=2A$ to complete the square. Thus $v\le M/2<\rho$ on the ball. With $\tau,\delta,H$ as in the radial comparison, let $S=M-\delta$ and choose a fixed smooth nondecreasing $\chi$ equal to zero on $[0,M/8]$ and one on $[M/4,M]$. Define
\[
 \beta(s)=-\tau(M-s+\delta)\chi(s),\qquad P=\sqrt{2(G+\beta)},\qquad \Psi(s)=\int_0^s P^{-1}.
\]
On $[M/4,S]$, $G(s)+\beta(s)=H(M-s)$ is positive for $s<S$ and has a simple zero at $S$, since $H(r)\ge\tau(r-\delta)$ and $H'(\delta)\ge\tau>0$. On $[M/8,M/4]$, positivity follows for large $i$ from uniform convergence to $G$, and on $[0,M/8]$ we have $\beta=0$. Thus $\beta$ satisfies the hypotheses of the moment estimate and $\Psi(S)<\infty$. Since $\beta'=\tau\chi-\tau(M-s+\delta)\chi'$ and $\chi'\ge0$, we have $\omega\le(M+\delta)\tau=O(A/R^2)$. Moreover, $P\to p$ and $\Psi\to\Phi$ uniformly on compact subintervals of $(0,M)$ since $\beta\to0$ uniformly and $\beta=0$ on $[0,M/8]$. For $M/4\le s<S$, the integral in~\eqref{eq:radial-arrival} equals $\Psi(s)-\Psi(M/4)$. For $s<M/4$, use $T_s\le T_{s_*}$. Thus
\begin{equation}\label{eq:arrival-bound}
 T_s(x')-\Psi(s)\le 3A+2\epsilon |x'|\qquad(0<s<S).
\end{equation}
Letting $s\downarrow u(x',t)$ as above yields $D_P(x',t)\le3A+2\epsilon|x'|$ on $\{0<u<S\}$. We do not need $D_P$ to be bounded below or monotone.

Consider the normalized moments
\[
 U^+=\frac1{2A^2}\int_0^S P(s)(T_s-\Psi(s))_+^2\,ds,\qquad U^-=\frac1{2A^2}\int_0^M p(s)(A-d_s)_+^2\,ds.
\]
On $B^{n-1}_{5R}(0)$, \eqref{eq:arrival-bound} and the estimate for $D_P$ give $T_s-\Psi(s)\le13A$ and $D_P\le13A$. Since $d_s,D\ge0$, $K(z)=z_+^2/2$ and $K(z)=(A-z)_+^2/2$ satisfy the bound on $K'$ required for~\eqref{eq:smoothed-moment} with $B=13A$ before normalization. On this ball, $0\le U^-\le\sigma/2$ and
\[
 U^+\le 13^2(\sigma/2-U^-).
\]
Indeed, since $P\le p$ and $\Psi\ge\Phi$, we have $(T_s-\Psi(s))_+/A\le\min(13,d_s/A)$ for $s<S$. Now use $\min(13,q)^2\le13^2[1-(1-q)_+^2]$ with $q=d_s/A\ge0$.

Choose a smooth cutoff $\zeta$ supported in $B^{n-1}_{5R}(0)$ and equal to one on $B^{n-1}_{4R}(0)$, with $0\le\zeta\le1$ and $|\nabla\zeta|\le C/R$. Then $w^\pm=\eta_{26A}*(\zeta U^\pm)$ satisfy $w^+\le13^2(\sigma/2-w^-)$ everywhere. By~\eqref{eq:smoothed-moment}, we have on $B^{n-1}_{3R}(0)$
\begin{equation}\label{eq:two-errors}
 \Delta_{x'} w^-\ge-o(R^{-2}),\qquad \Delta_{x'} w^+\ge-C R^{-2}.
\end{equation}
Indeed, after normalization the cutoff error is at most $C(AR)^{-1}\exp(-c_0R/A)=o(R^{-2})$ owing to the exponential decay of~$\eta_{26A}$. The perturbation of the potential contributes $B\omega/A^2=O(R^{-2})$ only to the estimate for $w^+$.

For fixed $Y\in\mathbb R^{n-1}$ and $s\in(0,M)$, \eqref{eq:sublinear-arrival} gives $d_s(AY)/A\to0$, and $\zeta(AY)\to1$ since $A/R\to0$. Changing variables $x'=AY$ in the integral for $w^-(0)$ and applying dominated convergence yields $w^-(0)\to\sigma/2$. We make $w^-$ subharmonic on $B^{n-1}_{2R}(0)$ by adding a nonnegative multiple of $|x'|^2$ with Laplacian $o(R^{-2})$. The mean value inequality then yields
\[
 \fint_{B^{n-1}_{2R}(0)} w^+ \le13^2\fint_{B^{n-1}_{2R}(0)}(\sigma/2-w^-)=o(1).
\]
For fixed $0<r<1$, the second estimate in~\eqref{eq:two-errors} and the mean value inequality on $B^{n-1}_{rR}(x'_i)\subseteq B^{n-1}_{2R}(0)$ yield
\[
 0\le w^+(x'_i)\le (2/r)^{n-1}\fint_{B^{n-1}_{2R}(0)}w^+ + C r^2 .
\]
Letting $i\to\infty$ and then $r\downarrow0$, we deduce that $w^+(x'_i)\to0$.

On the other hand, for every $z$ in the set defined in~\eqref{eq:late-columns} with $(x',t)=(x'_i,t_i)$, we have
\[
T_s(z)\ge t_i/2\quad\text{for every }s\in J=[M-\alpha/2,M-\alpha/4].
\]
For large $i$, $J\subseteq(0,S)$, $\Psi$ is uniformly bounded on $J$ and $P$ is bounded away from zero there. It follows that $U^+(z)$ is bounded away from zero uniformly in $i$ on the above set of measure at least $\gamma t_i^{n-1}$. Since $|z-x'_i|\le t_i/4$ on this set and $t_i/A\to1$, we have $|z|<4R$ and $\eta_{26A}(x'_i-z)\ge c_1A^{1-n}$ for large $i$. As $\zeta=1$ there, we obtain $w^+(x'_i)\ge c_2(t_i/A)^{n-1}$ for some $c_2>0$ independent of $i$, contradicting $w^+(x'_i)\to0$. This proves symmetry when $G>0$ on $(0,M)$.
\end{proof}

\subsection{Truncation at equal-energy states}

\begin{proof}[Conclusion of the proof]
It remains to consider the case where $G$ vanishes at some $s\in(0,M)$. At any such $s$, we have $G'(s)=-f(s)=0$ and $G(s+r)=o(|r|)$. If $u(x)=s$, then~\eqref{eq:modica} implies that $Du(x)=0$, so $u(x+h)-s=O(|h|^2)$. Hence $G(u(x+h))=o(|h|^2)$ and, by~\eqref{eq:modica}, $Du(x+h)=o(|h|)$. In particular, $D^2u(x)=0$.

For each component $(a,b)$ of $\{s\in(0,M):G(s)>0\}$, let $v=\min\{(u-a)_+,b-a\}$ and $g(r)=f(a+r)$ for $r\ge0$. If $a=0$ or $b=M$, the corresponding truncation is redundant. At any $x$ with $u(x)\in\{a,b\}\cap(0,M)$, the truncation is $1$-Lipschitz and $Du(x)=0$, so $Dv(x)=0$. Since $|Dv|\le|Du|$, we have $Dv(x+h)=o(|h|)$ and hence $D^2v(x)=0$. Elsewhere $D^2v$ equals $D^2u$ or zero. Since $D^2u$ is continuous and vanishes at the interior truncation levels, $v\in C^2$. Where no truncation occurs, $v=u-a$ and $-\Delta v=g(v)$. Since $f(s)=0$ for $s\in\{a,b\}\cap(0,M)$, the equation holds also where $u$ is truncated, including at the truncation levels themselves. Moreover, $v$ is bounded, vanishes on $t=0$, satisfies $v_t\ge0$ and tends to $b-a$ as $t\to\infty$. Since $G(b)=0$, the primitive $F_g(r)=F(a+r)-F(a)$ satisfies
\[
 F_g(b-a)-F_g(r)=G(a+r)>0\qquad(0<r<b-a).
\]
Applying the preceding result to $v$, we obtain $\nabla_{x'}u=0$ on $\{a<u<b\}$ and hence wherever $0<u<M$ and $G(u)>0$. At the remaining points, either $u$ attains its minimum $0$ or $G(u)=0$ and~\eqref{eq:modica} applies. Thus $u(x)=U(x_n)$ throughout $\mathbb R^n_+$. Integrating $U''=-f(U)$ up to $x_n=0$ yields $U\in C^2([0,\infty))$. Since $U(t)\to M$ and $U'(t)\to0$ along a sequence tending to infinity, the energy identity yields $\tfrac12(U')^2+F(U)=F(M)$. We have already shown that $f(M)=0$.
\end{proof}

\section{Prescribed suprema and order}\label{sec:amplitude}

We first prove Corollary~\ref{cor:continuous-amplitude}. For a nondecreasing profile, the energy determines the speed, and the measure in~\eqref{eq:arrival-measure} describes the time spent at levels where the speed vanishes. To prove Corollary~\ref{cor:amplitude}, we classify the profiles with a prescribed supremum using the energy identity, the inverse of the travel time function and uniqueness for the Cauchy problem. We then compare first arrival times to order solutions with different suprema.

\subsection{Continuous reactions}

\begin{proof}[Proof of Corollary~\ref{cor:continuous-amplitude}]
Let $f\in C([0,\infty))$ and fix $M>0$. To prove necessity in part~\textup{(i)}, suppose that $u$ is a nonnegative classical solution of~\eqref{prob:dirichlet} with $\sup u=M$ and $u_{x_n}\ge0$. By Theorem~\ref{thm:comparison}\textup{(ii)}, $u(x)=U(x_n)$ and $f(M)=0$. Since $-U''=f(U)$, the energy $\tfrac12(U')^2+F(U)$ is constant. As $U$ is bounded and nondecreasing, there exists a sequence of heights tending to infinity along which $U'\to0$ and $U\to M$. Hence the energy is $F(M)$. Since $U$ attains every value in $[0,M)$, it follows that $F\le F(M)$ on $[0,M]$. Writing $p(s)=\sqrt{2(F(M)-F(s))}$ for $0\le s\le M$, we have $U'=p(U)$.

For $0<b<M$, let $T(b)$ be the first height at which $U=b$, and set $T(0)=0$. Define the time measure $\mu$ by $\mu(A)=|\{x_n\ge0:U(x_n)\in A\}|$ for Borel sets $A\subseteq[0,M)$. This is the restriction to $[0,M)$ of the pushforward of Lebesgue measure under $U$. It is locally finite since $\mu([0,b])\le T(b')<\infty$ whenever $0\le b<b'<M$. For strictly increasing trajectories, Bressan, Mazzola and Nguyen~\cite[Lemma~3.1, equations~(3.15)--(3.16)]{BressanMazzolaNguyen2023} express the travel time as the integral of the reciprocal speed plus the mass of an atomless measure supported on the zeros of the speed. Here $U$ may be constant on an interval. Since $U$ is nondecreasing, $\{x_n\ge0:U(x_n)<b\}=[0,T(b))$. Hence $T(b)=\mu([0,b))$, which excludes any atom at $b$.

Let $\varphi$ be a continuous function with compact support in $[0,M)$ and extend it by zero at $M$. Using $U'=p(U)$ and applying the chain rule to a primitive of $\varphi$, we obtain
\[
\int_{[0,M)}\varphi(s)p(s)\,d\mu(s) =\int_0^\infty\varphi(U)U'\,dx_n =\int_0^M\varphi(s)\,ds .
\]
Thus $p\,d\mu=ds$ on $[0,M)$. In particular, $Z=\{s\in[0,M):p(s)=0\}$ has Lebesgue measure zero. On $[0,M)\setminus Z$, we have $d\mu=p^{-1}\,ds$. Hence $\int_0^b p(s)^{-1}\,ds\le\mu([0,b))=T(b)$ for $0<b<M$. This proves the integrability condition in~\eqref{eq:continuous-amplitude} with the stated convention at the zeros of $p$.

For the parametrization in part~\textup{(ii)}, let $\nu=\mu|_Z$. Then $d\mu=p^{-1}\,ds+d\nu$ on $[0,M)$. At each interior zero of $p$, $F$ attains its maximum on $[0,M]$, so $f$ vanishes there. If $\mu(\{0\})>0$, then $U$ vanishes on a nontrivial initial interval and hence $f(0)=0$. Thus $\nu$ is concentrated on $Z_M$. Since $Z_M$ is relatively closed in $[0,M)$, we have $\operatorname{supp}\nu\subseteq Z_M$. Evaluating the decomposition of $\mu$ on $[0,b)$ yields~\eqref{eq:arrival-measure}. For $0\le b<M$, the mass $\nu(\{b\})=\mu(\{b\})$ is the length of the interval on which $U=b$. The atomless part of $\nu$ accounts for the remaining time spent at zero speed below~$M$.

Conversely, assume~\eqref{eq:continuous-amplitude} and let $\nu$ be any nonnegative locally finite Borel measure on $[0,M)$ supported on~$Z_M$. Taking $\nu=0$ in the following construction proves sufficiency in part~\textup{(i)}. Let $\mu=p^{-1}\,ds+\nu$ and $T(b)=\mu([0,b))$ for $0\le b<M$. By~\eqref{eq:continuous-amplitude}, $p^{-1}\,ds$ is locally finite and $\{p=0\}\cap[0,M)$ has Lebesgue measure zero. Thus $\mu$ is locally finite. The function $T$ is left-continuous, with $T(0)=0$, and is strictly increasing since the integral of $1/p$ over any nontrivial interval is positive. Moreover, $T(b+)=\mu([0,b])$ for $0\le b<M$. We now define the generalized inverse $U=U_\nu$ of $T$ by
\[
U(x_n)=\sup\{b\in[0,M):T(b)\le x_n\}\qquad(x_n\ge0).
\]
Then $U(0)=0$ and $U$ is nondecreasing with supremum~$M$. For $0\le b<M$, we have $U(x_n)=b$ if and only if $T(b)\le x_n\le T(b+)$. Indeed, if $x_n<T(b)$, then $U(x_n)<b$ by left continuity of $T$. If $x_n>T(b+)$, then $U(x_n)>b$ by the definition of the right limit. Conversely, if $T(b)\le x_n\le T(b+)$, then $b$ belongs to the set defining $U(x_n)$, while for every $a\in(b,M)$ we have $T(a)-T(b+)=\mu((b,a))>0$ and hence $T(a)>x_n$. Thus $T(b)$ is the first arrival time at $b$ and $T(b+)-T(b)=\nu(\{b\})$. By continuity from below of $\mu$,
\[
\lim_{b\uparrow M}T(b)=\mu([0,M))=\int_0^M\frac{ds}{p(s)}+\nu([0,M))=T_\nu(M).
\]
If $T_\nu(M)<\infty$, the profile first attains $M$ at $x_n=T_\nu(M)$ and is constant thereafter. Otherwise, $U(x_n)<M$ for all $x_n\ge0$ and $U(x_n)\to M$ as $x_n\to\infty$.

If $x_n<z_n$ and $U(x_n)<U(z_n)$, then $x_n\le T(U(x_n)+)$ and $z_n\ge T(U(z_n))$, with the convention $T(M)=T_\nu(M)$ when $U(z_n)=M$. Hence
\[
z_n-x_n\ge T(U(z_n))-T(U(x_n)+)\ge\int_{U(x_n)}^{U(z_n)}\frac{ds}{p(s)} .
\]
In particular, $U$ is Lipschitz with constant $\max_{[0,M]}p$. If $p(U(x_n))>0$, then $\nu$ vanishes in a relative neighborhood of $U(x_n)$, where $d\mu=p^{-1}\,ds$. Thus $T'=1/p>0$ there, and the inverse function theorem yields $U'=p(U)$, with a right derivative at $x_n=0$ if $p(0)>0$. If $p(U(x_n))=0$, the preceding inequality bounds the absolute value of each difference quotient of $U$ at $x_n$ by the maximum of $p$ between the corresponding values of $U$. By continuity of $p$ and $U$, we obtain $U'(x_n)=0$. Hence $U'=p(U)$ on $[0,\infty)$, with the right derivative at zero, and $U\in C^1([0,\infty))$.

To verify the second-order equation, we first show that $f(U(x_n))=0$ whenever $x_n>0$ and $U'(x_n)=0$. If $0<U(x_n)<M$, this follows from $F(U(x_n))=F(M)$ and $F\le F(M)$ on $[0,M]$. If $U(x_n)=M$, we use~\eqref{eq:continuous-amplitude}. Finally, if $U(x_n)=0$, then $\nu(\{0\})=T(0+)\ge x_n>0$, so $f(0)=0$. For $\delta>0$, the chain rule and $U'=p(U)$ yield
\[
\frac{d}{dx_n}\sqrt{p(U)^2+\delta}=-f(U)\frac{p(U)}{\sqrt{p(U)^2+\delta}},
\]
where we used $p(s)^2=2(F(M)-F(s))$. We integrate from $0$ to $x_n$ and let $\delta\downarrow0$. Since the right-hand side is bounded in absolute value by $\|f\|_{L^\infty([0,M])}$ and $f(U)$ vanishes at positive heights where $p(U)=0$, dominated convergence yields $U'(x_n)=U'(0)-\int_0^{x_n}f(U(t))\,dt$. Thus $U'$ is globally Lipschitz with constant $\|f\|_{L^\infty([0,M])}$. Since $f(U)$ is continuous, $U\in C^2([0,\infty))$ with right second derivative $U''(0)=-f(0)$. If $T_\nu(M)<\infty$, the equation also holds at $x_n=T_\nu(M)$.

A locally finite Borel measure on $[0,M)$ is determined by its values on $[0,b)$ for $0<b<M$. Thus~\eqref{eq:arrival-measure} determines $\nu$, and the time measure of the constructed profile is precisely $\mu$. Conversely, since $T(b)\le x_n$ if and only if $b\le U(x_n)$ for $0\le b<M$, the generalized inverse recovers the original profile. This proves the bijection. By~\eqref{eq:arrival-measure}, the zero measure minimizes every first arrival time. Hence $U_\nu(x_n)\le U_0(x_n)$ for all $x_n\ge0$. If $Z_M\ne\varnothing$, a point mass at any $b\in Z_M$ yields a second solution. If $Z_M=\varnothing$, only the zero measure is admissible.
\end{proof}

\subsection{Locally Lipschitz reactions}

\begin{proof}[Proof of Corollary~\ref{cor:amplitude}]
Once one-dimensionality is established, the increasing and periodic profiles correspond to the case $p=2$ in Le's scalar classification~\cite[Theorem~2 and Section~3]{Le2026}. For $p=2$, the growth condition at the zeros of $f$ follows from local Lipschitz continuity. As in Le's proof, we use the scalar energy identity and consider the first interval on which the profile is increasing. We then compare first arrival times for different suprema.

Let $u$ be a nonnegative classical solution of~\eqref{prob:dirichlet} with finite supremum $M>0$. By Theorem~\ref{thm:classification}\textup{(ii)--(iii)}, $u(x)=U(x_n)$, where $U$ is either strictly increasing or periodic. The energy identity gives $\tfrac12(U')^2+F(U)=U'(0)^2/2$. In the increasing case, $U\to M$ and, by boundedness and monotonicity, $U'\to0$ along a sequence tending to infinity. In the periodic case, $U'=0$ at a maximum point. In either case, $F(M)=U'(0)^2/2\ge0$. Since $U$ attains every value in $(0,M)$, we have $F(s)\le F(M)$ on $[0,M]$ by continuity. If equality held at some $s\in(0,M)$, then $f(s)=0$ and $U'=0$ wherever $U=s$. Uniqueness for the Cauchy problem at the equilibrium $(s,0)$ would force $U$ to be constant. Hence $F(s)<F(M)$ for $0<s<M$. At the first height where $U=s$, we have $U'\ge0$ and hence $U'>0$ by the energy identity.

If $U$ is periodic, Theorem~\ref{thm:classification} yields $U'(0)=0$ and $f(0)<0$, so $F(M)=0$. If $U$ is increasing, then $f(M)=0$ by the same theorem. If in addition $F(M)=0$, then $U'(0)=0$ and nonnegativity implies $U''(0)=-f(0)\ge0$. Uniqueness for the Cauchy problem rules out $f(0)=0$, so $f(0)<0$. This proves necessity in part~\textup{(i)}.

Conversely, suppose that the conditions in part~\textup{(i)} hold. Since $F(t)<F(M)$ for $0<t<M$, we have $f(M)=\lim_{t\uparrow M}(F(M)-F(t))/(M-t)\ge0$. Define the travel time
\[
H(s)=\int_0^s\frac{dr}{\sqrt{2(F(M)-F(r))}}\quad(0\le s<M), \qquad H(M)=\lim_{s\uparrow M}H(s)\in(0,\infty].
\]
If $F(M)>0$, the denominator has a positive limit at zero. If $F(M)=0$, then
\[
F(M)-F(t)\sim-f(0)t\quad\text{with }f(0)<0.
\]
Thus the integral converges at zero in either case. Since $F(t)<F(M)$ for $0<t<M$, we have $H(s)<\infty$ for every $0\le s<M$.

In case~\textup{(ii)(a)}, $f(M)=0$, so~\eqref{eq:continuous-amplitude} holds. Since $F(t)<F(M)$ for $0<t<M$ and either $F(0)<F(M)$ or $f(0)<0$, we have $Z_M=\varnothing$. Corollary~\ref{cor:continuous-amplitude} therefore yields a unique nondecreasing solution satisfying~\eqref{eq:flight}. Let $L$ be a Lipschitz constant of $f$ on $[0,M]$. Since $f(M)=0$, we have $0<F(M)-F(t)\le L(M-t)^2/2$ for $0<t<M$. Hence the integrand in $H$ is bounded below by a positive multiple of $(M-t)^{-1}$ near $M$, so $H(M)=+\infty$. It follows that $U(x_n)\to M$ as $x_n\to\infty$, with $0<U(x_n)<M$ and $U'(x_n)>0$ for every $x_n>0$.

In case~\textup{(ii)(b)}, $f(M)>0$, so part~\textup{(i)} implies $F(M)=0$ and $f(0)<0$. Since $F(M)-F(t)\sim f(M)(M-t)$ as $t\uparrow M$, we have $H(M)<\infty$. Let $U=H^{-1}$ on $[0,H(M)]$. Then $U'=\sqrt{2(F(M)-F(U))}$ and $U''=-f(U)$ on $(0,H(M))$. At the two endpoints, $U'$ tends to zero and $U''$ tends to $-f(0)$ and $-f(M)$, respectively. By the mean value theorem, these limits are the corresponding one-sided derivatives, so $U\in C^2([0,H(M)])$. Reflecting $U$ about $x_n=H(M)$ and extending it periodically with period $2H(M)$ yields a $C^2$ solution, since the first derivatives vanish and the second derivatives agree at the junctions. As $U>0$ on $(0,2H(M))$, its least positive period is $T=2H(M)=2\int_0^M(-2F(t))^{-1/2}\,dt$. Moreover, $U(T/2)=M$ and $U(x_n)=U(T-x_n)$ for $T/2\le x_n\le T$. Since $U=H^{-1}$ on $[0,T/2]$, \eqref{eq:flight} holds on this interval.

Since $U\ge0$ and $U(0)=0$, we have $U'(0)\ge0$. Thus all profiles with supremum $M$ have the same initial data $U(0)=0$ and $U'(0)=\sqrt{2F(M)}$. Uniqueness for the Cauchy problem follows from the local Lipschitz continuity of $f$. This proves parts~\textup{(i)} and~\textup{(ii)}.

To prove part~\textup{(iii)}, suppose first that $\sup u=\sup v$. If the common supremum is positive, then $u=v$ by part~\textup{(ii)}. If it is zero, then $u=v=0$ by nonnegativity. Suppose now that $\sup u<\sup v$ and write $u(x)=U_1(x_n)$ and $v(x)=U_2(x_n)$, with suprema $M_1<M_2$, respectively. If $M_1=0$, then $U_1\equiv0$ and $f(0)=0$, so $v>0$ in the half-space by Theorem~\ref{thm:classification}. If $M_1>0$, part~\textup{(i)} gives $F(M_2)>F(M_1)\ge0$. Since periodic profiles have zero energy, $U_2$ is strictly increasing. For $0<s<M_1$, the first arrival times satisfy
\[
T_2(s)=\int_0^s\frac{dr}{\sqrt{2(F(M_2)-F(r))}} <\int_0^s\frac{dr}{\sqrt{2(F(M_1)-F(r))}}=T_1(s).
\]
If $U_1$ reaches $M_1$ in finite time, both integrals are finite at $s=M_1$, and the strict inequality still holds. For any $t>0$ with $s=U_1(t)>0$, we have $t\ge T_1(s)>T_2(s)$, so $U_2(t)>s$ by strict monotonicity. If $U_1(t)=0$ for some $t>0$, then $U_2(t)>0$. Hence $u<v$ throughout $\mathbb R^n_+$ whenever $\sup u\le\sup v$ and $u\not\equiv v$.

For part~\textup{(iv)}, let $u$ be a nonconstant nonnegative classical solution periodic in $x_n$ with period $T>0$. By periodicity, $u(x',T)=u(x',0)=0$, and by nonnegativity, $Du(x',T)=0$. For $n\ge2$, we apply the unique continuation argument of Section~\ref{sec:reflection} across $x_n=T$. Indeed, the difference between $u$ and any of its horizontal translates has zero Cauchy data on this plane. Since $f$ is locally Lipschitz, this difference satisfies a linear equation with locally bounded potential. Thus $u$ is one-dimensional, which is automatic for $n=1$. By continuity on $[0,T]$ and periodicity, the resulting profile is bounded. Hence part~\textup{(iii)} applies without an a priori bound on~$u$. Let $v$ be any bounded nonnegative solution distinct from $u$. If $\sup v\le\sup u$, then part~\textup{(iii)} would give $v(x',T)<u(x',T)=0$, a contradiction. Hence $\sup u<\sup v$ and $u<v$ in the half-space by part~\textup{(iii)}. In particular, $u$ is the least bounded nonnegative classical solution in the pointwise order. Any other nonconstant nonnegative periodic solution would also be least and hence equal to~$u$.
\end{proof}

\appendix
\section{A power infimum convolution}\label{app:power}

In the globally bounded increasing case of Theorem~\ref{thm:classification}\textup{(ii)}, the vertical limit~$W$ is positive and satisfies $u(x',x_n)\le W(x')$. For locally Lipschitz~$f$, we give another proof that $W$ is constant. We use this bound and convergence along each vertical line, without assuming monotonicity of the solution.

\begin{lemma}\label{lem:power-limit}
Let $n\ge2$ and $f\in C_{\mathrm{loc}}^{0,1}([0,\infty))$. Suppose that $v$ is a bounded nonnegative classical solution of~\eqref{prob:dirichlet} and $W$ is a bounded positive $C^2$ solution of $-\Delta_{x'}W=f(W)$ in $\mathbb R^{n-1}$. If $v(x',x_n)\le W(x')$ in $\mathbb R^n_+$ and $v(x',x_n)\to W(x')$ as $x_n\to\infty$ for every $x'$, then $W$ is constant.
\end{lemma}

\begin{proof}
Let $L$ be a Lipschitz constant of $f$ on $[0,\sup W]$ and set $A=\max(1,\|D_{x'}W\|_\infty)$, which is finite by local estimates for Poisson's equation. For $0<\epsilon<1$, let $p=1+\epsilon$ and $q=p/(p-1)$. For $r>0$, define
\[
B_r(x')=\min_z\left\{W(z)+\frac{r}{q}\left(\frac{|x'-z|}{r}\right)^q\right\},\qquad B_0=W .
\]
The minimum is attained since the expression in braces is continuous and coercive in $z\in\mathbb R^{n-1}$. As $W>0$, we have $B_r>0$, and taking $z=x'$ yields $B_r\le W$. Using $W(z)\ge W(x')-A|x'-z|$ and minimizing the resulting lower bound, we obtain $0\le W(x')-B_r(x')\le rA^p/p$. This proves continuity at $r=0$. For $r>0$, continuity follows since the minimizers remain in a common compact set as $(x',r)$ ranges over a compact set.

We seek a positive function $r\in C^2((0,T))$ such that $B_{r(x_n)}(x')$ is a supersolution in the strip $0<x_n<T$. The choice of the trial point below is inspired by Caffarelli's variable-radius construction~\cite[Lemma~9, pp.~146--147]{Caffarelli1987}.

Fix $x=(x',x_n)$ with $0<x_n<T$ and choose a minimizer $z$. Write $r=r(x_n)$ and $a=|D_{x'}W(z)|$. The first-order optimality condition is
\[
D_{x'}W(z)=r^{1-q}|x'-z|^{q-2}(x'-z).
\]
If $a=0$, then $z=x'$ and $B_{r(x_n)}(x')=W(x')$. Since $B_{r(x_n)}\le W$ throughout the strip, any $C^2$ test function $\psi$ touching the infimum convolution from below at $x$ also touches the function $x\mapsto W(x')$ from below at $x$. Hence $-\Delta\psi(x)\ge-\Delta_{x'}W(x')=f(B_r(x'))$. Suppose now that $a>0$ and let $e=D_{x'}W(z)/a$. It follows that $x'-z=ra^{p-1}e$ and the cost at the minimum is $ra^p/q$.

In the following affine map, we keep $r=r(x_n)$ and $r'=r'(x_n)$ fixed. Write $\beta=r'a^{p-1}$ and $\theta=(1+\beta^2)^{-1/2}$. For a small increment $\zeta=(\zeta',\zeta_n)$, define
\[
Z(\zeta)=z+\zeta'+(\theta-1)(\zeta'\cdot e)e-\theta\beta\zeta_n e .
\]
The derivatives of $Z$ in the directions $e$ and $e_n$ are $\theta e$ and $-\theta\beta e$, respectively. In horizontal directions orthogonal to $e$, $DZ$ acts as the identity. Hence $DZ\,DZ^{\mathsf T}=\mathrm{Id}_{n-1}$ and $\Delta_\zeta W(Z)=\Delta_{x'}W(Z)$. Moreover, $x'+\zeta'-Z(\zeta)=\ell(\zeta)e$, where
\[
\ell(\zeta)=ra^{p-1}+(1-\theta)(\zeta'\cdot e)+\theta\beta\zeta_n>0
\]
for $\zeta$ near zero. Writing $C(\ell,r)=\ell^q/(q r^{q-1})$, we have
\[
C_\ell=(\ell/r)^{q-1}\quad\text{and}\quad C_r=-(q-1)(\ell/r)^q/q.
\]
Differentiating once more and using $\ell/r=a^{p-1}$ at $\zeta=0$, we obtain
\[
C_r=-a^p/p,\qquad D^2C[(\xi,\tau),(\xi,\tau)] =\frac{(\xi-a^{p-1}\tau)^2}{r(p-1)a^{p-2}} .
\]
At $\zeta=0$, we have $D_\zeta\ell-a^{p-1}D_\zeta r(x_n+\zeta_n)=(1-\theta)(e-\beta e_n)$, where we identify $e$ with the horizontal vector $(e,0)$. The squared norm of this difference is $(\sqrt{1+\beta^2}-1)^2$. Since $\Delta_\zeta\ell=0$ and $\Delta_\zeta r(x_n+\zeta_n)=r''(x_n)$ at $\zeta=0$, the Laplacian of the cost at this point is
\[
\frac{(\sqrt{1+\beta^2}-1)^2}{r(p-1)a^{p-2}}-\frac{r''a^p}{p}.
\]
At $x+\zeta$, we use $Z(\zeta)$ as a competitor in the definition of $B_{r(x_n+\zeta_n)}(x'+\zeta')$. Thus $W(Z(\zeta))+C(\ell(\zeta),r(x_n+\zeta_n))$ is an upper bound for the infimum convolution, with equality at $\zeta=0$. If a $C^2$ function $\psi$ touches the infimum convolution from below at $x$, then $\Delta\psi(x)$ is at most the Laplacian of this trial function at $\zeta=0$. Combining this with $-\Delta_{x'}W(z)=f(W(z))$ and $f(W(z))-f(B_r)\ge -Lra^p/q$, we obtain
\[
-\Delta\psi-f(B_r)\ge \frac{a^p}{p}\left[r''-L(p-1)r -\frac{p(\sqrt{1+r'^2a^{2p-2}}-1)^2}{r(p-1)a^{2p-2}}\right].
\]
Let $R_0=(1+L+8A^2)^{-1}$ and $T=T_\epsilon=\sqrt{R_0/\epsilon}$. Take $r(x_n)=\epsilon(T-x_n)^2$ for $0\le x_n\le T$. Since $r'^2=4\epsilon r$, $a^{2p-2}\le A^2$ and $\sqrt{1+\beta^2}-1\le\beta^2/2$, the fraction in brackets is at most $4p\epsilon rA^2$. As $1<p<2$ and $r\le R_0$, the expression in brackets is bounded below by $\epsilon[2-(L+8A^2)R_0]>\epsilon$. The case $a=0$ was treated above. Thus $b_T(x',x_n)=B_{r(x_n)}(x')$ satisfies $-\Delta b_T\ge f(b_T)$ in the viscosity sense on $\mathbb R^{n-1}\times(0,T)$. By continuity at $r=0$, $b_T(x',T)=W(x')$.

We now compare $b_T$ with vertical translates of $v$. We first show that $f(0)=0$ if $\inf W=0$. Indeed, choose $x'_j$ such that $W(x'_j)\to0$. Translating $W$ and $v$ by $x'_j$ and using local compactness up to $x_n=0$, we obtain subsequential limits $W_\infty$ and $v_\infty$ satisfying the original equations, with $0\le v_\infty(x',x_n)\le W_\infty(x')$ and $W_\infty(0)=0$. The difference $W_\infty-v_\infty$ is nonnegative, satisfies a linear equation with bounded potential and vanishes at $(0,1)$. By the strong maximum principle, $v_\infty=W_\infty$ in the half-space. Since $v_\infty=0$ on $x_n=0$, we have $W_\infty\equiv0$ and hence $f(0)=0$.

It follows that $|f(s)|\le KW(x')$ for $0\le s\le W(x')$, where $K=L$ if $f(0)=0$ and $K=L+|f(0)|/\inf W$ otherwise. Since $|f(W)/W|\le K$, Harnack's inequality for $W$ and interior estimates for Poisson's equation yield $|D_{x'}W(x')|\le C_0W(x')$. For $x\in\mathbb R^n_+$ and $y\in B_1(x)\cap\mathbb R^n_+$, we have $v(y)+|f(v(y))|\le(1+K)W(y')\le CW(x')$ by Harnack's inequality. Interior and boundary estimates for Poisson's equation then give $|v_{x_n}(x',x_n)|\le C_1W(x')$, with constants independent of $x',x_n,\epsilon,T$.

For any minimizer $z$, we have $|x'-z|=ra^{p-1}\le R_0A$. Integrating $|D_{x'}\log W|\le C_0$ along the segment joining $x'$ to $z$, we obtain $W(z)\ge e^{-C_0R_0A}W(x')$. Since the cost is nonnegative, $b_T\ge c_0W$ with $c_0=e^{-C_0R_0A}>0$.

Let $\Lambda=L+1$. We use the comparison principle for $-\Delta+\Lambda$ in the half-space and in strips of finite width. Indeed, let $w$ be a bounded continuous viscosity supersolution of $(-\Delta+\Lambda)w=0$ with nonnegative boundary values. For $\eta>0$ and $\Lambda C_*>2n$, the function $w+\eta(C_*+|x'|^2+x_n^2)$ is also a supersolution and tends to $+\infty$ as $|x|\to\infty$. If it attained a negative minimum $m$, the minimum point would be interior. Testing there with the constant $m$ would give $\Lambda m\ge0$, a contradiction. Letting $\eta\downarrow0$ yields $w\ge0$.

Since $W\ge v$ and $f$ is Lipschitz on $[0,\sup W]$, we have $(-\Delta+\Lambda)(W-v)\ge0$. Choose $C>0$ such that $C^2\ge\Lambda+K$. Since $f(W)\le KW$, the function $e^{-Cx_n}W$ is a bounded subsolution for $-\Delta+\Lambda$ and agrees with $W-v$ on $x_n=0$. By comparison, $W-v\ge e^{-Cx_n}W$.

For $0\le h<T$, let $v_h(x',x_n)=v(x',x_n-h)$ on $h\le x_n\le T$. We start with $h=h_0:=\max\{0,T-c_0/(C_1+1)\}$, so $T-h\le c_0/(C_1+1)$. Since $v_h(x',h)=0$, integrating the bound on $v_{x_n}$ yields $v_h\le C_1(T-h)W\le b_T$ for $h\le x_n\le T$. Suppose now that $v_h\le b_T$ on $h\le x_n\le T$ for some $h\in[0,T)$. Since $v_h$ is a classical solution and $f(b_T)-f(v_h)\ge-L(b_T-v_h)$, we have $(-\Delta+\Lambda)(b_T-v_h)\ge0$ in the viscosity sense. At $x_n=h$, $b_T-v_h=b_T\ge c_0W$. At $x_n=T$, $b_T-v_h=W-v(x',T-h)\ge e^{-C(T-h)}W\ge e^{-CT}W$. Comparing $b_T-v_h$ with the subsolution $\min(c_0,e^{-CT})e^{-C(x_n-h)}W$, we obtain $b_T-v_h\ge\gamma_T W$ for $h\le x_n\le T$, where $\gamma_T=\min(c_0,e^{-CT})e^{-CT}$.

We now replace $h$ by $h-\rho$, where $\rho=\min\{h,\gamma_T/[2(C_1+1)]\}$. For $h\le x_n\le T$, the bound on $v_{x_n}$ yields $|v_{h-\rho}-v_h|\le C_1\rho W\le\gamma_T W/2$. It follows that $v_{h-\rho}\le b_T$ on this interval. For $h-\rho\le x_n\le h$, the zero boundary condition and the same derivative bound give $v_{h-\rho}\le C_1\rho W\le c_0W\le b_T$. Thus the comparison holds with $h-\rho$ in place of $h$. For fixed $T$, each step except possibly the last decreases $h$ by $\gamma_T/[2(C_1+1)]>0$. Hence we reach $h=0$ after finitely many steps.

At $x_n=T_\epsilon/2$, the radius is $r_*=R_0/4$, independent of $\epsilon$. For $|x'-z|<r_*$, the comparison with $h=0$ yields $v(x',T_\epsilon/2)\le W(z)+(r_*/q)(|x'-z|/r_*)^q$. As $\epsilon\downarrow0$, we have $T_\epsilon\to\infty$ and $q\to\infty$. The left-hand side tends to $W(x')$ by assumption, and the last term on the right tends to zero. Hence $W(x')\le W(z)$. Interchanging $x'$ and $z$, we obtain $W(x')=W(z)$ whenever $|x'-z|<r_*$. For arbitrary $x'$ and $z$, we subdivide the segment joining them into finitely many segments of length less than $r_*$. It follows that $W$ is constant.
\end{proof}

\section*{Declarations}

\noindent\textbf{Conflict of interest.} The authors declare that they have no conflicts of interest.

\medskip

\noindent\textbf{Data availability.} Data sharing is not applicable to this article, as no datasets were generated or analyzed during the current study.

\medskip

\noindent\textbf{Generative AI disclosure.} Through a series of discussions with ChatGPT, the authors explored possible proof strategies, worked through calculations, and checked their mathematical arguments. These discussions also contributed to the literature review and the preparation and revision of the manuscript. As indicated at the beginning of this paper, the authors hope to make a clearer, more readable version available soon.

\bibliographystyle{abbrvurl}
\bibliography{references}

\end{document}